\documentclass[11pt,reqno]{amsart}

\usepackage[T1]{fontenc} \usepackage[a4paper,left=25mm,right=25mm,top=24mm,bottom=24mm]{geometry}
\usepackage{amsmath,amssymb,mathtools,amsthm,mathrsfs} \usepackage{enumitem} \usepackage[hidelinks]{hyperref}
\numberwithin{equation}{section} \newtheorem{theorem}{Theorem}[section]
\newtheorem{proposition}[theorem]{Proposition} \newtheorem{lemma}[theorem]{Lemma}
\newtheorem{corollary}[theorem]{Corollary} \theoremstyle{remark} \newtheorem{remark}[theorem]{Remark}
\newcommand{\D}{\mathbb D} \newcommand{\T}{\mathbb T} \newcommand{\C}{\mathbb C}
\newcommand{\norm}[1]{\left\lVert #1\right\rVert}

\begin{document}

\title[Difference Carleson Measures]{Difference Carleson Measures on Hardy Spaces}

\author{Songxiao Li} \address{Department of Mathematics, Shantou University, Guangdong 515063, China}
\email{jyulsx@163.com}

\author{Yecheng Shi} \address{School of Mathematics and Statistics, Lingnan Normal University, Zhanjiang
524048, Guangdong, China} \email{09ycshi@sina.cn}


\begin{abstract}
Let $\mu$ be a finite positive Borel measure on $\overline{\mathbb D}^{2}$. We study the difference embedding $\Delta_\mu:H^p\to L^p(\mu)$,
initially defined on analytic polynomials by $\Delta_\mu f(z,w)=f(z)-f(w)$. For $2<p<\infty$, a local integral test and a normalized Hardy kernel
test each characterize boundedness and compactness, with two-sided estimates for the operator and essential norms. This range is sharp:
for each $0<p\le2$, both tests may vanish at the boundary while the embedding is unbounded. Given $\varepsilon>0$, we construct on $H^2$
a difference embedding with essential norm $1$ and norm at most $1+\varepsilon$ whose normalized kernel tests vanish at the boundary.
A single measure yields unboundedness for every $0<p<2$ and compactness for every $2\le p<\infty$, although both scalar tests
vanish at the boundary for every $p>0$. For $1<p<\infty$, local differences of harmonic measures
and joint area tests for Cauchy potentials give boundedness and compactness criteria with norm estimates. At $p=1$, analogous results
are obtained from Carleson box integrals of the derivatives of Cauchy potentials, uniformly over Borel sets of point pairs.
\end{abstract} \maketitle
\section{Introduction}\label{sec:intro}

Let $\D$ denote the open unit disk in $\C$ and let $\T=\partial\D$. Let $dm=d\theta/(2\pi)$ and $dA=dxdy/\pi$ denote the normalized
arc length measure on $\T$ and the normalized area measure on $\C$, respectively. For $0<p<\infty$, the Hardy space $H^p$ consists of
all analytic functions $f$ on $\D$ such that
\[
    \norm f_{H^p}^p    =\sup_{0<r<1}\int_\T |f(r\zeta)|^p\,dm(\zeta)<\infty.
\]

For an analytic self-map $\varphi$ of $\D$, write $C_\varphi f=f\circ\varphi$. The problem of characterizing compact differences
$C_\varphi-C_\psi$ on $H^2$ was raised by Shapiro and Sundberg \cite[Section~5.3]{ShapiroSundberg1990}, who suggested the use
of a joint Nevanlinna counting function. Nieminen and Saksman \cite[Theorem~2.1]{NieminenSaksman2004} showed that compactness of
$C_\varphi-C_\psi$ on $H^p$ is independent of $p$ for $1\le p<\infty$. For $1<p\le q<\infty$, Saukko \cite[Theorem~C]{Saukko2011} proved that boundedness (compactness,
respectively) of the two weighted composition operators from $H^p$ to $L^q(m)$, with weight given by the pseudohyperbolic distance
between $\varphi$ and $\psi$, implies boundedness (compactness, respectively) of $C_\varphi-C_\psi:H^p\to H^q$. For $1<p<q<\infty$,
Shi and Li \cite[Theorems~1.1 and~1.2]{ShiLi2018} proved the converse and obtained two-sided estimates for the norm and essential norm of $C_\varphi-C_\psi:H^p\to H^q$.
Choe, Choi, Koo and Yang \cite[Theorem~1.2]{ChoeChoiKooYang2020} obtained a Bergman--Carleson measure characterization of
compact differences of composition operators on $H^2$.  Koo and Wang \cite[Theorem~1.1 and Example~4.7]{KooWang2014}
introduced joint Carleson measures to study differences of composition operators on
weighted Bergman spaces over the unit ball and showed that boundedness and compactness may depend on $p$ in dimension
at least two.

Let $\mu$ be a finite positive Borel measure on $\overline\D^2$. We introduce the \emph{difference embedding operator} $\Delta_\mu$
defined on analytic polynomials by
\begin{equation}
    \Delta_\mu f(z,w)=f(z)-f(w),     \qquad (z,w)\in\overline\D^2.     \label{eq:difference-embedding}
\end{equation}
For $0<p<\infty$, we call $\mu$ a \emph{difference Carleson measure} for $H^p$ if $\Delta_\mu$ extends to a bounded
operator from $H^p$ to $L^p(\mu)$.  The operators $\Delta_\mu$ are closely related to differences
of composition operators and classical Carleson embeddings. Let $\varphi^*$ and $\psi^*$ denote the radial boundary values
of the analytic self-maps $\varphi$ and $\psi$ of $\D$, respectively, and define the joint pullback measure by
\[
    \mu_{\varphi,\psi}(E)    =m\{\zeta\in\T:(\varphi^*(\zeta),\psi^*(\zeta))\in E\},    \qquad E\subseteq\overline\D^2\text{ Borel}.
\]
For every analytic polynomial $f$ and $0<p<\infty$, we have
\begin{equation}
    \norm{(C_\varphi-C_\psi)f}_{H^p}^p    =\int_{\overline\D^2}|f(z)-f(w)|^p      \,d\mu_{\varphi,\psi}(z,w).
    \label{eq:joint-pullback-identity}
\end{equation}
Since $C_\varphi-C_\psi$ is bounded on $H^p$, $\Delta_{\mu_{\varphi,\psi}}$ extends boundedly to $H^p$
and \eqref{eq:joint-pullback-identity} holds for all $f\in H^p$, with the integral understood as
$\norm{\Delta_{\mu_{\varphi,\psi}}f}_{L^p(\mu_{\varphi,\psi})}^p$. In particular,
$\norm{\Delta_{\mu_{\varphi,\psi}}}=\norm{C_\varphi-C_\psi}$, and $\Delta_{\mu_{\varphi,\psi}}$ is compact if and only if
$C_\varphi-C_\psi$ is compact on $H^p$.

On the other hand, let $\sigma$ be a finite positive Borel measure on $\overline\D$ and put $\mu=\sigma\otimes\delta_a$,
where $\delta_a$ is the unit point mass at $a\in\D$. Identifying $L^p(\mu)$ with $L^p(\sigma)$, we have
$\Delta_\mu f=I_\sigma f-f(a)\mathbf1$ for analytic polynomials $f$, where $I_\sigma f=f$.
Since $f\mapsto f(a)\mathbf1$ is a bounded operator of rank at most one, $\Delta_\mu$ is bounded (respectively, compact)
if and only if $I_\sigma$ is bounded (respectively, compact). For $p\ge1$, if the embeddings are bounded, we also have
$\norm{\Delta_\mu}_e=\norm{I_\sigma}_e$, where $\norm{\cdot}_e$ denotes the essential norm.

For an arc $I\subseteq\T$ of normalized length $|I|>0$, let
\[
    S(I)=\{r\zeta:\zeta\in I,\ 1-|I|\le r\le1\}.
\]
Recall that $\sigma$ is a \emph{Hardy--Carleson measure} if $\sup_I\sigma(S(I))/|I|<\infty$.
For $0<p<\infty$, the embedding $I_\sigma:H^p\to L^p(\sigma)$ is bounded if and only if $\sigma$ is a Hardy--Carleson measure,
and is compact if and only if $\lim_{|I|\to0}\sigma(S(I))/|I|=0$\cite[Theorems~2.6 and~3.4]{BlascoJarchow2005}.
In particular, boundedness implies $\sigma|_\T\le C_\sigma m$, while compactness implies $\sigma(\T)=0$.
Thus neither the boundedness nor the compactness of $I_\sigma$ depends on $p$. Likewise, $C_\varphi-C_\psi$ is bounded on
every $H^p$, and its compactness is independent of $p$ \cite[Corollary~1.2]{DoubtsovRutsky2025}.

We extend the local integrals introduced in \cite[p.~734]{ChoeChoiKooPark2022} to finite positive Borel
measures on $\overline\D^2$. For $s\ge0$ and $a\in\D$, put $Q_s(a)=\{z\in\overline\D:|z-a|<2^{s+1}(1-|a|)\}$.
For $0<p<\infty$, define
\begin{equation}
\begin{aligned}
 \lambda_{p,s}^{\mu}(a)  &=\int_{Q_s(a)\times\overline\D} \left|\frac{z-w}{1-\overline aw}\right|^p\,d\mu(z,w)\\
 &\quad+\int_{\overline\D\times Q_s(a)} \left|\frac{z-w}{1-\overline az}\right|^p\,d\mu(z,w).
\end{aligned}
\label{eq:Hp-general-pair-lambda}
\end{equation}
For the joint pullback measure $\mu_{\varphi,\psi}$, we have
$\lambda_{p,s}^{\mu_{\varphi,\psi}}(a)=\lambda_{p,s}^{\varphi,\psi}(a)$, where $\lambda_{p,s}^{\varphi,\psi}$ is defined in
\cite[p.~734]{ChoeChoiKooPark2022}.
For $p>0$ and fixed $s\ge0$, $C_\varphi-C_\psi$ is compact on $H^p$ if and only if $\lambda_{p,s}^{\mu_{\varphi,\psi}}(a)/(1-|a|)\to0$
as $|a|\to1^-$. The criterion for $1\le p<\infty$ is due to Choe, Choi, Koo and Park \cite[Corollary~4.1]{ChoeChoiKooPark2022},
and its extension to $0<p<1$ is given in \cite[Corollary~4.1]{DoubtsovRutsky2025}.

For $u\in\D$, let $k_u(z)=\sqrt{1-|u|^2}/(1-\overline uz)$ be the normalized reproducing kernel of $H^2$.
By \cite[Lemma~3.3 and Theorem~3.4]{BlascoJarchow2005}, $I_\sigma:H^2\to L^2(\sigma)$ is compact if and only if
$\norm{I_\sigma k_u}_{L^2(\sigma)}\to0$ as $|u|\to1^-$. On $H^2$, compactness of $C_\varphi-C_\psi$ is equivalent to
$\norm{(C_\varphi-C_\psi)k_u}_{H^2}\to0$ as $|u|\to1^-$ \cite[Theorem~1.1]{ChoeChoiKooPark2022}.
The criteria for $I_\sigma$ and $C_\varphi-C_\psi$ lead to the following questions about $\Delta_\mu$ for a general measure
$\mu$ on $\overline\D^2$.

\medskip
\noindent\textbf{Question 1.} For $1\le p<\infty$, which conditions on $\mu$ characterize boundedness and compactness of $\Delta_\mu:H^p\to L^p(\mu)$
and give two-sided estimates for its operator and essential norms?
Fix $s\ge0$. For which $p>0$ do boundedness on $\D$ and vanishing as $|a|\to1^-$ of the function
$a\mapsto\lambda_{p,s}^{\mu}(a)/(1-|a|)$ characterize boundedness and compactness of $\Delta_\mu$, respectively?

\medskip
\noindent\textbf{Question 2.} Can a fixed $\mu$ give a bounded difference embedding on one Hardy
space $H^p$, $p>0$, and an unbounded embedding on another? If the embeddings are bounded on both spaces, can one be compact
and the other noncompact?

\medskip
\noindent\textbf{Question 3.} If $\Delta_\mu:H^2\to L^2(\mu)$ is bounded and $\norm{\Delta_\mu k_u}_{L^2(\mu)}\to0$ as $|u|\to1^-$,
must $\Delta_\mu$ be compact?

\medskip
The following theorem shows that the local integral criteria
in Question~1 hold for $2<p<\infty$.

\begin{theorem}\label{thm:pair-embedding} Let $2<p<\infty$, $s_0\ge0$, and let $\mu$ be a finite positive Borel
measure on $\overline\D^2$. Put
\[
 L=\sup_{a\in\D}\frac{\lambda_{p,s_0}^{\mu}(a)}{1-|a|},\qquad  L_\partial=\limsup_{|a|\to1^-}\frac{\lambda_{p,s_0}^{\mu}(a)}{1-|a|}.
\]
The map $\Delta_\mu$ extends boundedly from $H^p$ to $L^p(\mu)$ if and only if $L<\infty$. For the bounded extension,
\begin{equation}
 \norm{\Delta_\mu}^p\asymp_{p,s_0} L
 \label{eq:Hp-pair-operator-norm}
\end{equation}
and
\begin{equation}
 \norm{\Delta_\mu}_e^p\asymp_{p,s_0} L_\partial.
 \label{eq:Hp-pair-essential-norm}
\end{equation}
Moreover, $\Delta_\mu$ admits a compact extension if and only if $L_\partial=0$.
\end{theorem}

For $0<p<\infty$ and $a\in\D$, let $k_{a,p}(z)=\frac{(1-|a|^2)^{1/p}}{(1-\overline az)^{2/p}}$. Then $\norm{k_{a,p}}_{H^p}=1$.
For $p>2$, Corollary~\ref{cor:Hp-normalized-kernel-tests} gives
$\norm{\Delta_\mu}\asymp_p \sup_{a\in\D}\norm{\Delta_\mu k_{a,p}}_{L^p(\mu)}$ and, when $\Delta_\mu$ is bounded,
$\norm{\Delta_\mu}_e\asymp_p \limsup_{|a|\to1^-}\norm{\Delta_\mu k_{a,p}}_{L^p(\mu)}$.
The following theorem shows that both criteria fail for $0<p\le2$.

\begin{theorem}\label{thm:pair-test-failure} For each $0<p\le2$, there exists a finite positive Borel measure
$\mu$ on $\D^2$ such that, for every $s\ge0$,
\[
 \lim_{|a|\to1^-}\frac{\lambda_{p,s}^{\mu}(a)}{1-|a|}=0,  \qquad \lim_{|a|\to1^-}\norm{\Delta_\mu k_{a,p}}_{L^p(\mu)}=0,
\]
but $\Delta_\mu$ has no bounded extension from $H^p$ to $L^p(\mu)$.
\end{theorem}

The following theorem gives a negative answer to Question~3.

\begin{theorem}\label{thm:pair-H2-kernel-failure} Given $\varepsilon>0$ and an arc $J_0\subseteq\T$ of positive length,
there exists a finite positive Borel measure $\mu$ on $\D^2$, carried
by $S(J_0)\times S(J_0)$, such that $\Delta_\mu:H^2\to L^2(\mu)$ is
bounded and
\[
    \norm{\Delta_\mu}_e=1,\qquad \norm{\Delta_\mu}\le1+\varepsilon.
\]
Moreover,
\begin{equation}
    \lim_{|u|\to1^-}\norm{\Delta_\mu k_u}_{L^2(\mu)}=0.    \label{eq:H2-single-kernel-vanishing}
\end{equation}
For the same measure, $\lambda_{2,s}^{\mu}(a)/(1-|a|)\to0$ as $|a|\to1^-$ for every $s\ge0$, and $\Delta_\mu:H^q\to L^q(\mu)$
is compact for every $q>2$.
\end{theorem}
The boundedness and compactness of $\Delta_\mu$ may depend on $p$. The measure in Theorem~\ref{thm:pair-H2-kernel-failure} gives a
bounded but noncompact embedding on $H^2$ and a compact embedding on $H^q$ for every $q>2$. In
Proposition~\ref{prop:subcritical-single-measure}, we construct a single finite positive Borel measure $\mu$ on $\D^2$ for which
$\Delta_\mu$ is unbounded for $0<p<2$ and compact for
$2\le p<\infty$, although $\lambda_{p,s}^{\mu}(a)/(1-|a|)\to0$ as $|a|\to1^-$ for every $p>0$ and $s\ge0$.
In Lemma~\ref{lem:Hp-kernel-window-upper}, we show that
\[
    \limsup_{|a|\to1^-}    \norm{\Delta_\mu k_{a,p}}_{L^p(\mu)}^p    \lesssim_p    \limsup_{|a|\to1^-}
    \frac{\lambda_{p,0}^{\mu}(a)}{1-|a|},    \qquad 0<p<\infty.
\]
Thus the latter measure also satisfies $\norm{\Delta_\mu k_{a,p}}_{L^p(\mu)}\to0$ as $|a|\to1^-$
for every $p>0$. This answers both parts of Question~2 affirmatively. Neither measure can be of the form $\mu_{\varphi,\psi}$,
since $C_\varphi-C_\psi$ is bounded on every $H^p$ and its compactness is independent of $p$.

For differences of composition operators, Choe, Choi, Koo and Park \cite[Corollary~3.7 and Theorem~1.2]{ChoeChoiKooPark2022}
compare the boundary local integral and kernel tests for $0<p<\infty$ and obtain two-sided essential norm estimates
on $H^2$, with constants in the upper estimates allowed to depend on the symbols.
For the corresponding reproducing kernel thesis on the Hardy--Hilbert space over the unit ball, see \cite{ChoeChoiKooPark2026}.
For $p>2$ and $s_0\ge0$, we obtain
\[
    \norm{C_\varphi-C_\psi}_{e,H^p}^p    \asymp_{p,s_0}    \limsup_{|a|\to1^-}    \frac{\lambda_{p,s_0}^{\mu_{\varphi,\psi}}(a)}{1-|a|}.
\]
Put $S=C_\varphi-C_\psi$. By the identity  $\norm{Sf}_{H^p}=\norm{\Delta_{\mu_{\varphi,\psi}}f}_{L^p(\mu_{\varphi,\psi})}$,
the lower estimate follows from \eqref{eq:Hp-pair-single-kernel-lower} by testing on the functions
$f_a(z)=(1-|a|)^{1-1/p}/(1-\overline az)$, which converge weakly to zero in $H^p$ as $|a|\to1^-$.
The upper estimate follows from \eqref{eq:Hp-pair-dilation-bound}
and the compactness of $SD_r$, where $D_rf(z)=f(rz)$. In the companion paper \cite[Theorems~1.1 and~1.2]{ShiLiUniformNevanlinna2026},
we give two-sided essential norm estimates for $2\le p<\infty$ in terms of weighted Nevanlinna counting integrals of
$\sigma_a\circ\varphi-\sigma_a\circ\psi$, where $\sigma_a(z)=(a-z)/(1-\overline az)$. The constants depend only on
$p$. For $p>2$, the proof uses the comparison with $\lambda_{p,s_0}^{\mu_{\varphi,\psi}}$. For $1<p<2$, the uniform
upper estimate fails.

For each $0<p\le2$, Theorem~\ref{thm:pair-test-failure} gives an unbounded difference embedding for which the local integral
and normalized kernel tests both vanish at the boundary. For $1<p<\infty$, we give two characterizations of boundedness
and compactness. The first uses differences of Poisson extensions of dyadic step functions.
Let $P$ denote the Poisson extension and, for a dyadic arc $I$,
put
\[
    F_I=(S(3I)\times\overline\D)     \cup(\overline\D\times S(3I)),
\]
where $3I$ is the union of $I$ and its two neighboring arcs of the same length. For $0<\delta\le1/32$, let
\[
    \mathcal C_p(\mu;\delta)    =\sup_{I,u}    \frac{\displaystyle\int_{F_I}    |Pu(z)-Pu(w)|^p\,d\mu(z,w)}    {\norm{u}_{L^p(m)}^p},
\]
where the supremum is taken over dyadic arcs $I$ with $|I|\le\delta$ and nonzero dyadic step functions $u$
supported in $I$. Here the dyadic arcs are taken half-open and $Pu=u$ on $\T$.
In Theorem~\ref{thm:source-harmonic-tests}, we show that $\Delta_\mu$ is bounded if and only if
$\mathcal C_p(\mu;1/32)<\infty$, and in this case
\[
\begin{aligned}
    \norm{\Delta_\mu}^p     &\asymp_p \mathcal C_p(\mu;1/32)    +\int_{\overline\D^2}|z-w|^p\,d\mu(z,w),\\
    \norm{\Delta_\mu}_e^p    &\asymp_p\lim_{\delta\to0^+}\mathcal C_p(\mu;\delta).
\end{aligned}
\]
Moreover, $\Delta_\mu$ is compact if and only if $\mathcal C_p(\mu;\delta)\to0$ as $\delta\to0^+$.

Hardy space duality gives a second characterization for $1<p<\infty$, in terms of the area functions of finite linear
combinations of Cauchy potentials. For a Borel set $E\subseteq\overline\D^2$, define
\begin{equation}
    G_E(a)=\int_E    \left(\frac1{1-\overline za}          -\frac1{1-\overline wa}\right)\,d\mu(z,w),
    \qquad a\in\D.
    \label{eq:joint-set-potential}
\end{equation}
Then $G_E(0)=0$ and
$\langle f,G_E\rangle=\int_E(f(z)-f(w))\,d\mu(z,w)$
for analytic polynomials $f$, where $\langle\cdot,\cdot\rangle$
denotes the coefficient pairing.
For a related use of Cauchy potentials in the study of Hankel
forms, see \cite[Theorem, parts~\textup{(b)}--\textup{(d)}, p.~137]{Xiao2000}.

For an analytic function $G$ on $\D$ and $0\le R<1$, put
\[
    \mathcal A_RG(\zeta)=    \left(\int_{\Gamma(\zeta)\cap\{|a|>R\}}    |G'(a)|^2\,dA(a)\right)^{1/2},    \qquad \zeta\in\T,
\]
where $\Gamma(\zeta)=\{a\in\D:|a-\zeta|<2(1-|a|)\}$. For $1<p<\infty$ and $p'=p/(p-1)$, let $T_{p'}(\mu;R)$
be the least nonnegative constant such that
\[
    \left\|\mathcal A_R     \left(\sum_{j=1}^n c_jG_{E_j}\right)    \right\|_{L^{p'}(m)}^{p'}
    \le T_{p'}(\mu;R)    \sum_{j=1}^n |c_j|^{p'}\mu(E_j)
\]
for all finite families of pairwise disjoint Borel sets $E_j\subseteq\overline\D^2$ and scalars $c_j\in\C$.
If no finite constant works, put $T_{p'}(\mu;R)=\infty$.

\begin{theorem}\label{thm:joint-family-tests}  Let $1<p<\infty$ and let $\mu$ be a finite positive Borel
measure on $\overline\D^2$. Then $\Delta_\mu$ extends boundedly from $H^p$ to $L^p(\mu)$ if and only if
$T_{p'}(\mu;0)<\infty$. For the bounded extension,
\[
    \norm{\Delta_\mu}^{p'}\asymp_p T_{p'}(\mu;0),     \qquad
    \norm{\Delta_\mu}_e^{p'}    \asymp_p\lim_{R\to1^-}T_{p'}(\mu;R).
\]
Moreover, $\Delta_\mu$ admits a compact extension if and only if $T_{p'}(\mu;R)\to0$ as $R\to1^-$.
\end{theorem}

At $p=1$, it suffices to test individual potentials $G_E$. For $0<\delta\le1$, put
\[
    \mathfrak C_1(\mu;\delta)    =\sup_{E,I}\frac1{|I|}    \int_{S(I)}|G_E'(a)|^2(1-|a|^2)\,dA(a),
\]
where the supremum is taken over all Borel sets $E\subseteq\overline\D^2$ and arcs $I$ with $0<|I|\le\delta$.
In Theorem~\ref{thm:H1-pair-endpoint}, we show that $\Delta_\mu:H^1\to L^1(\mu)$ is bounded if and only if
$\mathfrak C_1(\mu;1)<\infty$. In this case, $\norm{\Delta_\mu}^2\asymp\mathfrak C_1(\mu;1)$ and
$\norm{\Delta_\mu}_e^2\asymp \lim_{\delta\to0^+}\mathfrak C_1(\mu;\delta)$.
Moreover, $\Delta_\mu$ admits a compact extension if and only if $\mathfrak C_1(\mu;\delta)\to0$ as $\delta\to0^+$.
However, the harmonic measure criteria do not extend to $p=1$. In Proposition~\ref{prop:source-H1-failure}, we construct a
compact difference embedding for which $\mathcal C_1(\mu;\delta)=\infty$ for every $0<\delta\le1/32$.

For the upper bounds in Theorem~\ref{thm:pair-embedding}, we integrate $f'$ along $[z,w]$ when
$0<|z-w|\le\frac14\min\{1-|z|,1-|w|\}$. For the remaining off-diagonal pairs, we use two dyadic grids
to choose an arc $I$ and subarcs $J_z,J_w\subseteq I$ for the endpoints. Local derivative estimates control the differences
between the endpoint values and the corresponding center values. This leaves a weighted sum of $|f(c_J)-f(c_I)|^p$ over
$J\subsetneq I$. We show that the paths crossing the edge from each nonroot arc $K$ to its parent have total weight at most
$C_p\lambda_{p,5}^{\mu}(c_K)$. By Lemma~\ref{lem:dyadic-paths}, it remains to estimate the
$p$-variation of the center values along dyadic chains in $L^p(m)$. For $\zeta\in J$, we estimate $f(c_J)-f(|c_J|\zeta)$ by integrating
$f'$ and use the Poisson semigroup variation inequality \cite[Corollary~6.1]{LeMerdyXu2012} for the radial values
$f(|c_J|\zeta)$. For the essential norm upper bound, we apply the dyadic estimates
to $f-f_r$, where $f_r(z)=f(rz)$, and split the arcs at length $2^{-m}$. With $m$ fixed, the terms from arcs of length at least
$2^{-m}$ tend to zero uniformly for $\norm{f}_{H^p}\le1$ as $r\to1^-$. The terms from smaller arcs are bounded by $C_p$ times the supremum
of $\lambda_{p,5}^{\mu}(a)/(1-|a|)$ over $|a|>1-2^{-m}$. We then let $m\to\infty$.

For $0<p<2$, we start with blocks of pairs over $N$ successive dyadic generations, assigning mass $|I|$ to the pair indexed by $I$.
The local integral tests are bounded independently of $N$, and random sums of localized kernels give a lower bound
$c_pN^{1-p/2}$ for the $p$th power of the embedding norm. At $p=2$, the lower bound for the $2$-variation of partial sums
of uniformly bounded orthonormal systems \cite[Theorem~6]{LewkoLewko2012} yields radial blocks with
arbitrarily large embedding norms. For each block measure $\nu$, integrating the radial derivatives of the normalized kernels gives
$\sup_{u\in\D}\norm{\Delta_\nu k_{u,2}}_{L^2(\nu)}^2\le2$. For Theorem~\ref{thm:pair-H2-kernel-failure}, we choose the blocks
over pairwise disjoint arcs and rescale each measure so that its embedding has norm one.
Orthogonality in $L^2(m)$ gives the boundedness of the localized operator. Estimates for the Cauchy kernel and
compactness of the individual block embeddings yield the compactness of the remainder. The normalization of the
blocks gives the essential norm lower bound.

For the harmonic measure criteria, the boundedness of the Riesz projections on $L^p(m)$, $1<p<\infty$, reduces the
operator and essential norm estimates for $\Delta_\mu$ to those for the Poisson difference operator
$Tu(z,w)=Pu(z)-Pu(w)$.
Using the bounded overlap of the enlarged Carleson boxes, we estimate the local part of $T$ by the harmonic measure
tests. The separation of both endpoints from the input arc allows us to approximate the remainder in operator norm
by finite-rank operators. For $1<p<\infty$, we obtain the joint tests for Cauchy potentials
by combining $H^p$--$H^{p'}$ duality with the area function
characterization of $H^{p'}$ \cite[(1.1), with $n=1$]{Pelaez2016}.
At $p=1$, we use $H^1$--$\mathrm{BMOA}$ duality and the derivative
characterization of $\mathrm{BMOA}$ by Carleson measures \cite[Theorems~6.5 and~7.1]{Girela2001}.
For the essential norm upper bound on $H^1$, we estimate $\norm{G_E-D_rG_E}_{\mathrm{BMOA}}$ uniformly in $E$ as $r\to1^-$.
For the lower bound, we show that the sum of the boundary marginals of $\mu|_{\{z\ne w\}}$ is dominated by $2\norm{\Delta_\mu-K}m$
for each compact operator $K$. We then restrict the interior evaluations to $\{|z|\le\rho\}$, where $0<\rho<1$.

In Sections~\ref{sec:source-harmonic-tests} and \ref{sec:joint-tests}, we establish the harmonic measure
and Cauchy potential criteria, respectively. In Section~\ref{sec:super-Hilbert}, we prove the local
integral and normalized kernel criteria for $p>2$. For every $p>0$, we also give upper bounds for the supremum and
the boundary limit superior of $\norm{\Delta_\mu k_{a,p}}_{L^p(\mu)}^p$
in terms of the corresponding quantities for $\lambda_{p,0}^{\mu}(a)/(1-|a|)$.
Section~\ref{sec:low-pair-measures} contains the counterexamples.

We use $\lesssim$ and $\gtrsim$ for inequalities up to multiplicative constants and $\asymp$ when both inequalities
hold. Subscripts on these symbols and on constants indicate the parameters on which the constants may depend.
Unless otherwise specified, $C$ and $c$ denote positive absolute constants that may change from line to line.

\section{Local harmonic measure criteria} \label{sec:source-harmonic-tests}

For $1<p<\infty$, we test differences of Poisson extensions of step functions supported on a dyadic arc $I$, with at least one endpoint
of the pair in an enlarged Carleson box over $I$. For $z\in\D$ and $\zeta\in\T$, let $P_z(\zeta)=(1-|z|^2)/|\zeta-z|^2$ be the Poisson kernel.
For a Borel set $E\subseteq\T$, put
\[
 \omega_z(E)=\int_E P_z(\zeta)\,dm(\zeta)\quad(z\in\D),\qquad \omega_\zeta(E)=\mathbf1_E(\zeta)\quad(\zeta\in\T).
\]
For $n\ge0$, let $\mathcal D_n=\{I_{n,k}:0\le k<2^n\}$ be the dyadic partition of $\T$ into half-open arcs
$I_{n,k}=\{e^{2\pi it}:k2^{-n}\le t<(k+1)2^{-n}\}$. For $I\in\mathcal D_n$ with $n\ge5$, let $3I$ be the union of $I$
and its two neighbors in $\mathcal D_n$ and put
\[
 A_I=\{r\zeta:\zeta\in3I,\ 1-3|I|\le r\le1\},\qquad  F_I=\{(z,w)\in\overline\D^2:z\in A_I\text{ or }w\in A_I\}.
\]
For $I\in\mathcal D_n$ and an integer $m\ge0$, put $\mathcal D_m(I)=\{J\in\mathcal D_{n+m}:J\subseteq I\}$.
For $p>0$ and $0<\delta\le1/32$, define
\begin{equation}
 \mathcal C_p(\mu;\delta) =\sup_{\substack{I\text{ dyadic}\\|I|\le\delta}}\sup_{m\ge0}  \sup_{\substack{(c_J)_{J\in\mathcal D_m(I)}\\c\ne0}}
  \frac{\displaystyle\int_{F_I}   \left|\sum_{J\in\mathcal D_m(I)}c_J\bigl(\omega_z(J)-\omega_w(J)\bigr)\right|^p\,d\mu}
       {\displaystyle\sum_{J\in\mathcal D_m(I)}|c_J|^p|J|}.
 \label{eq:source-local-harmonic-test}
\end{equation}
For $u=\sum_{J\in\mathcal D_m(I)}c_J\mathbf1_J$ with $c_J\in\C$, the numerator is $\int_{F_I}|Pu(z)-Pu(w)|^p\,d\mu$ and the denominator
is $\norm{u}_{L^p(m)}^p$, where $P$ denotes Poisson extension with $Pu=u$ on $\T$.
Since $\mathcal C_p(\mu;\delta)$ is nondecreasing in $\delta$, its limit as $\delta\to0^+$ exists in $[0,\infty]$. Put
\[
 J_p(\mu)=\int_{\overline\D^2}|z-w|^p\,d\mu(z,w).
\]
\begin{theorem}\label{thm:source-harmonic-tests} Let $1<p<\infty$ and let $\mu$ be a finite positive Borel measure
on $\overline\D^2$. The map $\Delta_\mu$ extends boundedly from $H^p$ to $L^p(\mu)$ if and only if $\mathcal C_p(\mu;1/32)<\infty$.
For the bounded extension,
\begin{equation}
 \norm{\Delta_\mu}^p \asymp_p J_p(\mu)+\mathcal C_p(\mu;1/32) \label{eq:source-operator-norm}
\end{equation}
and
\begin{equation}
 \norm{\Delta_\mu}_e^p \asymp_p\lim_{\delta\to0^+}\mathcal C_p(\mu;\delta). \label{eq:source-essential-norm}
\end{equation}
Moreover, $\Delta_\mu$ admits a compact extension if and only if $\mathcal C_p(\mu;\delta)\to0$ as $\delta\to0^+$.
\end{theorem}

All differences vanish on the diagonal, so discarding the diagonal mass leaves the tests unchanged. It also preserves the operator and
essential norms, since restriction and extension by zero are contractions and preserve compactness under composition. We use the
following lemma here and in the essential norm estimate on $H^1$.

\begin{lemma}\label{lem:loc-boundary-marginal} Let $1\le p<\infty$ and let $\mu$ be a finite positive
Borel measure on $\overline\D^2$ with $\mu(\{z=w\})=0$. Define
\[
 \eta_\partial(E)= \mu(E\times\overline\D)+\mu(\overline\D\times E), \qquad E\subseteq\T\text{ Borel}.
\]
Suppose that for some $A\ge0$,
\[
 \limsup_{k\to\infty} \norm{\Delta_\mu(z^kf)}_{L^p(\mu)}^p \le A\norm{f}_{H^p}^p
\]
for every analytic polynomial $f$. Then $\eta_\partial\le2Am$. If $\Delta_\mu:H^p\to L^p(\mu)$ is bounded,
we may take $A=\norm{\Delta_\mu}^p$.
\end{lemma}

\begin{proof} Fix an analytic polynomial $f$. We first show that $\int_\T|f|^p\,d\eta_\partial\le2A\norm{f}_{H^p}^p$.
For an integer $M\ge1$, put
\[
 A_M(z,w)=\frac1M\sum_{k=1}^M |z^kf(z)-w^kf(w)|^p.
\]
For $z\in\T$ and $w\in\overline\D$ with $z\ne w$, write $\tau=w/z$. Since $|\tau|\le1$ and $\tau\ne1$,
the Ces\`aro means $M^{-1}\sum_{k=1}^M\tau^k$ tend to zero. By Jensen's inequality,
\[
 A_M(z,w)=\frac1M\sum_{k=1}^M|f(z)-\tau^kf(w)|^p \ge\left|f(z)-\frac{f(w)}M\sum_{k=1}^M\tau^k\right|^p.
\]
It follows that $\liminf_{M\to\infty}A_M(z,w)\ge|f(z)|^p$. By symmetry, $\liminf_{M\to\infty}A_M(z,w)\ge|f(w)|^p$
if $w\in\T$ and $z\ne w$. Hence
\[
 \frac12\bigl( \mathbf1_\T(z)|f(z)|^p+\mathbf1_\T(w)|f(w)|^p \bigr) \le\liminf_{M\to\infty}A_M(z,w)
\]
for every $(z,w)\in\overline\D^2$ with $z\ne w$. Since $\mu(\{z=w\})=0$, Fatou's lemma and the assumed bound for
$\norm{\Delta_\mu(z^kf)}_{L^p(\mu)}^p$ give
\begin{equation}
 \begin{aligned}
 \int_\T|f|^p\,d\eta_\partial  &\le2\int_{\overline\D^2} \liminf_{M\to\infty}A_M(z,w)\,d\mu(z,w)\\
 &\le2\liminf_{M\to\infty}\frac1M \sum_{k=1}^M\norm{\Delta_\mu(z^kf)}_{L^p(\mu)}^p\\
 &\le2\limsup_{k\to\infty} \norm{\Delta_\mu(z^kf)}_{L^p(\mu)}^p\le2A\norm{f}_{H^p}^p.
 \end{aligned}
 \label{eq:loc-boundary-marginal}
\end{equation}

By uniform polynomial approximation on $\overline\D$, \eqref{eq:loc-boundary-marginal} holds for the normalized kernels
$k_{a,p}$ defined in Section~\ref{sec:intro}. Since $|k_{a,p}|^p=P_a$ on $\T$ and $\norm{k_{a,p}}_{H^p}=1$, we obtain
\[
 \int_\T P_a(\zeta) d\eta_\partial(\zeta)\le2A, \qquad a\in\D.
\]
For any nonnegative $h\in C(\T)$ and $0<r<1$, the symmetry $P_{r\xi}(\zeta)=P_{r\zeta}(\xi)$ and Tonelli's theorem give
\[
 \begin{aligned}
 \int_\T Ph(r\zeta)\,d\eta_\partial(\zeta) &=\int_\T h(\xi) \left(\int_\T P_{r\xi}(\zeta)\,d\eta_\partial(\zeta)\right) dm(\xi)\le2A\int_\T h\,dm.
 \end{aligned}
\]
Letting $r\to1^-$ and using the uniform convergence of $Ph(r\cdot)$ to $h$ on $\T$, we get $\int_\T h d\eta_\partial\le2A\int_\T h\,dm$.
Thus $\eta_\partial\le2Am$. If $\Delta_\mu$ is bounded, we may take $A=\norm{\Delta_\mu}^p$ since $\norm{z^kf}_{H^p}=\norm{f}_{H^p}$ for every $k$.
\end{proof}

We use the Poisson difference operator on $L^p(m)$ to estimate $\Delta_\mu$. Let $\mathscr D$ be the space of dyadic step functions
on the half-open arcs of the partitions $\mathcal D_n$. For $u\in\mathscr D$ or a trigonometric polynomial, put 
\[
 Tu(z,w)=Pu(z)-Pu(w),
\]
where $P$ denotes Poisson extension and we set $Pu=u$ on $\T$. For functions on $\T$, write $\norm{u}_q=\norm{u}_{L^q(m)}$.

\begin{lemma}
\label{lem:source-Poisson-reduction} Let $1<p<\infty$ and let $\mu$ be a finite positive Borel measure on $\overline{\D}^{2}$. The map $T$ on $\mathscr D$ admits a bounded extension from $L^p(m)$ to $L^p(\mu)$ if and only if $\Delta_\mu$ admits a bounded extension from $H^p$ to $L^p(\mu)$.
For the bounded extensions,
\begin{equation}
 \norm{\Delta_\mu}\le\norm{T}\lesssim_p\norm{\Delta_\mu},  \qquad \norm{\Delta_\mu}_e\le\norm{T}_e \lesssim_p\norm{\Delta_\mu}_e.
 \label{eq:source-Poisson-comparison}
\end{equation}
\end{lemma}

\begin{proof} We may discard the diagonal mass and assume $\mu(\{z=w\})=0$.
Let $P_+$ and $P_-$ be the projections onto the strictly positive and strictly negative Fourier
frequencies, respectively. Both are bounded on $L^p(m)$ by the M. Riesz theorem
\cite[Theorem~4.1 and Chapter~4, Exercise~1]{Duren1970}.
For a trigonometric polynomial $u$, write $u=\widehat u(0)+f+\overline g$, where $f=P_+u$
and $g=\overline{P_-u}$. Then
\[
 Tu=\Delta_\mu f+\overline{\Delta_\mu g}, \qquad \norm{f}_{H^p}+\norm{g}_{H^p}\lesssim_p\norm{u}_p.
\]
Thus, if $\Delta_\mu$ is bounded, $\norm{Tu}_{L^p(\mu)}\lesssim_p\norm{\Delta_\mu}\norm{u}_p$. By density, $T$ extends boundedly
from the trigonometric polynomials to $L^p(m)$.

For $u\in\mathscr D$, let $u_M$ be its Fej\'er means. Then $u_M\to u$ in $L^p(m)$ and at every continuity
point of $u$, with $\norm{u_M}_\infty\le\norm{u}_\infty$. By Lemma~\ref{lem:loc-boundary-marginal}, $\eta_\partial\ll m$,
so neither coordinate lies at a discontinuity of $u$ on $\T$ for $\mu$-almost every pair. Since $Pu_M\to Pu$ pointwise on $\D$,
we obtain $Tu_M(z,w)\to Pu(z)-Pu(w)$ for $\mu$-almost every $(z,w)$. The bound $|Tu_M(z,w)|\le2\norm{u}_\infty$ gives convergence in
$L^p(\mu)$ by dominated convergence. Since $Tu_M\to Tu$ in $L^p(\mu)$ by boundedness of $T$, the extension agrees with the
Poisson difference on $\mathscr D$.

Conversely, suppose that $T$ on $\mathscr D$ extends to a bounded operator from $L^p(m)$ to $L^p(\mu)$. Given a trigonometric polynomial $v$, choose
$u_j\in\mathscr D$ converging uniformly to $v$ on $\T$. Since $\sup_{\overline\D}|P(u_j-v)|\le\norm{u_j-v}_\infty$
and $\mu$ is finite, $Tu_j\to Pv(z)-Pv(w)$ in $L^p(\mu)$. Boundedness of $T$ also gives $Tu_j\to Tv$ in $L^p(\mu)$.
In particular, $Tf=\Delta_\mu f$ for analytic polynomials $f$. Restricting $T$ to $H^p$ gives the bounded extension of
$\Delta_\mu$ with $\norm{\Delta_\mu}\le\norm{T}$.

For a compact operator $K:H^p\to L^p(\mu)$, define
\[
 \widetilde Ku=K(P_+u)+\overline{K(\overline{P_-u})}.
\]
The boundedness of $P_+$ and $P_-$ and compactness of $K$ give compactness of $\widetilde K:L^p(m)\to L^p(\mu)$.
Since $Tu=\Delta_\mu(P_+u)+\overline{\Delta_\mu(\overline{P_-u})}$, we have $\norm{T-\widetilde K}\lesssim_p\norm{\Delta_\mu-K}$.
Conversely, for every compact operator $S:L^p(m)\to L^p(\mu)$, its restriction to $H^p$ is compact and
$\norm{\Delta_\mu-S|_{H^p}}\le\norm{T-S}$. Taking the infima over compact operators proves
the essential norm estimates in \eqref{eq:source-Poisson-comparison}.
\end{proof}

\begin{proof}[Proof of Theorem~\ref{thm:source-harmonic-tests}] By Lemma~\ref{lem:source-Poisson-reduction}, it suffices to prove
the boundedness criterion and the two norm estimates for $T$. For $n\ge5$, put $h=2^{-n}$ and define on $\mathscr D$
\begin{equation}
 V_nu=\sum_{I\in\mathcal D_n} \mathbf1_{F_I}T(\mathbf1_Iu), \qquad
 R_nu=\sum_{I\in\mathcal D_n} \mathbf1_{F_I^c}T(\mathbf1_Iu).
 \label{eq:source-decomposition}
\end{equation}
The partition $\mathcal D_n$ gives $T=V_n+R_n$ on $\mathscr D$. The local part satisfies
\begin{equation}
 \norm{V_nu}_{L^p(\mu)}^p  \le6^{p-1}\mathcal C_p(\mu;h)\norm{u}_p^p
 \label{eq:source-assembly}
\end{equation}
whenever $\mathcal C_p(\mu;h)<\infty$. The remainder $R_n$ extends to a compact operator from $L^p(m)$
to $L^p(\mu)$ with
\begin{equation}
 \norm{R_n}\le2h^{-2}J_p(\mu)^{1/p}.
 \label{eq:source-remainder}
\end{equation}

For $I\in\mathcal D_n$, write $\mathbf1_Iu=\sum_{J\in\mathcal D_m(I)} c_J\mathbf1_J$ for some $m\ge0$. Since $P\mathbf1_J(z)=\omega_z(J)$,
\eqref{eq:source-local-harmonic-test} gives
\[
 \int_{F_I}|T(\mathbf1_Iu)|^p\,d\mu \le\mathcal C_p(\mu;h)\norm{\mathbf1_Iu}_p^p.
\]
Each point of $\T$ belongs to at most three arcs $3I$, since $3I$ is the union of $I$ and its two neighbors in the half-open
partition $\mathcal D_n$. Each endpoint therefore belongs to at most three boxes $A_I$, so $\sum_{I\in\mathcal D_n}\mathbf1_{F_I}(z,w)\le6$.
By H\"older's inequality and disjointness of the arcs in $\mathcal D_n$,
\[
 \begin{aligned}
 \norm{V_nu}_{L^p(\mu)}^p  &\le6^{p-1}\sum_{I\in\mathcal D_n} \int_{F_I}|T(\mathbf1_Iu)|^p\,d\mu\le6^{p-1}\mathcal C_p(\mu;h)\norm{u}_p^p,
 \end{aligned}
\]
which proves \eqref{eq:source-assembly}.

To prove \eqref{eq:source-remainder}, fix $I\in\mathcal D_n$. If $\zeta\in I$ and $z\notin A_I$, then
$|\zeta-z|\ge3h$ when $1-|z|\ge3h$. Otherwise, writing $z=r\eta$ with $\eta\in\T$, we
have $\eta\notin3I$. The normalized circular distance from $\zeta$ to $\eta$ is at least $h$, so $|\zeta-\eta|\ge4h$ and
$|\zeta-z|\ge|\zeta-\eta|-(1-r)\ge h$.
Consequently,
\[
 |\zeta-z|,|\zeta-w|\ge h,  \qquad (z,w)\notin F_I,\quad\zeta\in I.
\]
For $(z,w)\notin F_I$ and $\zeta\in I$, put
\[
 r_I(z,w;\zeta)=\operatorname{Re} \frac{2\zeta(z-w)}{(\zeta-z)(\zeta-w)},
\]
and set $r_I=0$ on $F_I$. For $z\in\D$, the Poisson kernel $P_z(\zeta)$ is the real part of
$(\zeta+z)/(\zeta-z)$. For $z\in\T\setminus A_I$, this real part vanishes on $I$, and $P(\mathbf1_Iu)(z)=0$ since $z\notin I$.
Applying the identity
\[
 \frac{\zeta+z}{\zeta-z}-\frac{\zeta+w}{\zeta-w} =\frac{2\zeta(z-w)}{(\zeta-z)(\zeta-w)}
\]
to the two endpoints gives
\[
 R_nu(z,w) =\sum_{I\in\mathcal D_n} \int_I r_I(z,w;\zeta)u(\zeta)\,dm(\zeta).
\]
The bound $|r_I(z,w;\zeta)|\le2h^{-2}|z-w|$ gives $|R_nu(z,w)|\le2h^{-2}|z-w|\norm{u}_1$. Taking the $L^p(\mu)$
norm gives \eqref{eq:source-remainder}, since $\norm{u}_1\le\norm{u}_p$.

For $(z,w)\notin F_I$ and $\zeta,\xi\in I$, the denominators $\zeta-z,\zeta-w,\xi-z,\xi-w$ have modulus at least $h$.
Taking the difference of the factors in $\zeta(\zeta-z)^{-1}(\zeta-w)^{-1}$ one at a time gives
\[
 |r_I(z,w;\zeta)-r_I(z,w;\xi)| \lesssim h^{-3}|z-w||\zeta-\xi|.
\]
The estimate also holds on $F_I$, where $r_I=0$. Let $\mathbb E_k$ be the conditional expectation with respect
to $\mathcal D_k$, where $k\ge n$. On each $Q\in\mathcal D_k$ contained in $I\in\mathcal D_n$, the oscillation of
$r_I(z,w;\cdot)$ is at most $Ch^{-3}2^{-k}|z-w|$. Writing $(r_I)_Q$ for the average of $r_I(z,w;\cdot)$ on $Q$,
we have $\int_Q r_I(u-\mathbb E_k u)\,dm =\int_Q(r_I-(r_I)_Q)u\,dm$. Summing over $Q\in\mathcal D_k$ gives
\[
 |(R_n-R_n\mathbb E_k)u(z,w)| \lesssim h^{-3}2^{-k}|z-w|\norm{u}_1.
\]
Hence
\[
 \norm{R_n-R_n\mathbb E_k} \lesssim h^{-3}2^{-k}J_p(\mu)^{1/p}\to0 \qquad(k\to\infty).
\]
Since $\mathbb E_k$ has rank $2^k$, the operators $R_n\mathbb E_k$ have finite rank. Their norm limit $R_n$ is compact.

Suppose that $\mathcal C_p(\mu;2^{-n})<\infty$ for some $n\ge5$. By \eqref{eq:source-assembly} and
\eqref{eq:source-remainder}, $T$ extends boundedly to $L^p(m)$ and satisfies
\begin{equation}
 \norm{T} \le6^{1-1/p}\mathcal C_p(\mu;2^{-n})^{1/p} +2^{2n+1}J_p(\mu)^{1/p}.
 \label{eq:source-fixed-generation-bound}
\end{equation}
If $\mathcal C_p(\mu;1/32)<\infty$, taking $n=5$ gives, by \eqref{eq:source-Poisson-comparison},
\[
 \norm{\Delta_\mu}^p \lesssim_p J_p(\mu)+\mathcal C_p(\mu;1/32).
\]

Conversely, if $\Delta_\mu$ is bounded, then $T$ is bounded by Lemma~\ref{lem:source-Poisson-reduction}. Let $M_I$ denote
multiplication by $\mathbf1_I$. By density of the dyadic step functions supported
on $I$ in $L^p(I,m)$,
\begin{equation}
 \mathcal C_p(\mu;\delta)^{1/p} =\sup_{\substack{I\text{ dyadic}\\|I|\le\delta}} \norm{\mathbf1_{F_I}TM_I}, \qquad 0<\delta\le1/32.
 \label{eq:source-local-operator-test}
\end{equation}
Thus $\mathcal C_p(\mu;1/32)\le\norm{T}^p\lesssim_p\norm{\Delta_\mu}^p$.
Testing on $f(z)=z$ gives $J_p(\mu)\le\norm{\Delta_\mu}^p$. This proves \eqref{eq:source-operator-norm} and the boundedness
criterion.

For the essential norm upper bound, use the compactness of $R_n$ and \eqref{eq:source-assembly} to obtain
\[
 \norm{T}_e^p  \le\norm{T-R_n}^p =\norm{V_n}^p \le6^{p-1}\mathcal C_p(\mu;2^{-n}).
\]
Letting $n\to\infty$, we obtain
\[
 \norm{T}_e^p \le6^{p-1}\lim_{\delta\to0^+}\mathcal C_p(\mu;\delta).
\]

For the reverse estimate, let $K:L^p(m)\to L^p(\mu)$ be compact. By \eqref{eq:source-local-operator-test},
\[
 \mathcal C_p(\mu;\delta)^{1/p} \le\norm{T-K} +\sup_{\substack{I\text{ dyadic}\\|I|\le\delta}} \norm{KM_I}.
\]
If $\norm{u_k}_p\le1$ and $u_k$ is supported on $I_k$ with $|I_k|\to0$, then, for $v\in L^{p'}(m)$,
\[
 \left|\int_\T u_k\overline v\,dm\right|  \le\left(\int_{I_k}|v|^{p'}dm\right)^{1/p'} \to0.
\]
Thus $u_k\rightharpoonup0$ in $L^p(m)$, and compactness of $K$  gives $\norm{Ku_k}_{L^p(\mu)}\to0$. Choosing $u_k$ in the unit ball
of $L^p(I_k,m)$ with $\norm{Ku_k}_{L^p(\mu)}\ge\norm{KM_{I_k}}-1/k$ shows that $\sup_{|I|\le\delta}\norm{KM_I}\to0$ as $\delta\to0^+$.
Letting $\delta\to0^+$ and taking the infimum over compact operators $K$, we obtain
\[
 \lim_{\delta\to0^+}\mathcal C_p(\mu;\delta) \le\norm{T}_e^p.
\]
Together with the upper bound for $\norm{T}_e^p$ and \eqref{eq:source-Poisson-comparison}, this proves
\eqref{eq:source-essential-norm}.

If $\mathcal C_p(\mu;\delta)\to0$ as $\delta\to0^+$, then $\mathcal C_p(\mu;2^{-n})<\infty$ for some $n\ge5$.
By \eqref{eq:source-fixed-generation-bound}, $T$ is bounded, so $\Delta_\mu$ is bounded as well. The compactness criterion
follows from \eqref{eq:source-essential-norm}.
\end{proof}

For $p=2$, we can express $\mathcal C_2(\mu;\delta)$ in terms of Gram matrices of harmonic measure differences.

\begin{corollary}\label{cor:source-H2-matrix} Let $\mu$ be a finite positive Borel measure on $\overline\D^2$.
For a dyadic arc $I$ with $|I|\le1/32$ and an integer $m\ge0$, let $A_{I,m}$ be the $2^m\times2^m$ matrix indexed by the
arcs in $\mathcal D_m(I)$, with entries
\[ A_{I,m}(J,K) =\int_{F_I} \bigl(\omega_z(J)-\omega_w(J)\bigr)\bigl(\omega_z(K)-\omega_w(K)\bigr)\,d\mu, \qquad J,K\in\mathcal D_m(I). \]
Then $A_{I,m}$ is real symmetric and positive semidefinite, and
  \begin{equation} \mathcal C_2(\mu;\delta) =\sup_{\substack{I\text{
dyadic}\\|I|\le\delta}} \sup_{m\ge0} \frac{2^m}{|I|}\lambda_{\max}(A_{I,m}), \qquad 0<\delta\le1/32,
\label{eq:source-H2-matrix-test} \end{equation}
Here $\lambda_{\max}(A_{I,m})$ denotes the largest eigenvalue of $A_{I,m}$.
\end{corollary}

\begin{proof} Fix $I$ and $m\ge0$, and write $u=\sum_{J\in\mathcal D_m(I)}c_J\mathbf1_J$,
with coefficient vector $c=(c_J)_{J\in\mathcal D_m(I)}$. Since $|J|=2^{-m}|I|$ and $P\mathbf1_J(z)=\omega_z(J)$,
we have
\[
 \norm{u}_2^2=2^{-m}|I|c^*c,\qquad \int_{F_I}|Tu|^2\,d\mu=c^*A_{I,m}c.
\]
The matrix $A_{I,m}$ is real symmetric and positive semidefinite. By the Rayleigh--Ritz formula,
\[
 \sup_{c\ne0}\frac{c^*A_{I,m}c}{2^{-m}|I|c^*c}  =\frac{2^m}{|I|}\lambda_{\max}(A_{I,m}).
\]
Taking the suprema over $I$ and $m$ proves \eqref{eq:source-H2-matrix-test}.
\end{proof}

The local tests in Theorem~\ref{thm:source-harmonic-tests} are not necessary at $p=1$, even when $\Delta_\mu$ is compact
and $\mu$ is supported on $\D\times\{0\}$.

\begin{proposition}\label{prop:source-H1-failure} Let $r_j=1-2^{-j}$ and put $\mu=\sum_{j\ge1}(2^{-j}/j)\delta_{(r_j,0)}$.
Then $\Delta_\mu:H^1\to L^1(\mu)$ is compact, whereas $\mathcal C_1(\mu;\delta)=\infty$ for every
$0<\delta\le1/32$.
\end{proposition}

\begin{proof} For each integer $J\ge1$, put $\nu^{(J)}=\sum_{j\ge J}(2^{-j}/j)\delta_{r_j}$.
Since $r_j\in S(K)$ implies $2^{-j}\le|K|$, we have
\[
 \nu^{(J)}(S(K)) \le\frac1J\sum_{\substack{j\ge J\\2^{-j}\le|K|}}2^{-j} \le\frac{2|K|}{J}
\]
for every arc $K$. Define the finite-rank operator $K_J:H^1\to L^1(\mu)$ by
\[
 K_Jf(r_j,0)=\mathbf1_{\{j<J\}}(f(r_j)-f(0)).
\]
By the Hardy--Carleson embedding theorem \cite[Theorem~9.3]{Duren1970},
\[
 \begin{aligned}
 \norm{\Delta_\mu f-K_Jf}_{L^1(\mu)} &=\int_\D|f-f(0)|\,d\nu^{(J)}\lesssim J^{-1}\norm{f-f(0)}_{H^1}
 \lesssim J^{-1}\norm{f}_{H^1}.
 \end{aligned}
\]
Taking $J=1$ gives boundedness, and letting $J\to\infty$ shows that $\Delta_\mu$ is compact.

To show that $\mathcal C_1(\mu;\delta)=\infty$, fix $0<\delta\le1/32$ and choose $n\ge5$ with $2^{-n}\le\delta$.
Let $I\in\mathcal D_n$ be the arc containing $1$. For $N\ge n$, let $E_N\in\mathcal D_{N-n}(I)$ be the descendant arc
containing $1$. If $n\le j\le N$ and $\zeta\in E_N$, then $|\zeta-1|\le2\pi2^{-N}\le2\pi2^{-j}$, so
\[
 P_{r_j}(\zeta) =\frac{1-r_j^2}{(1-r_j)^2+r_j|1-\zeta|^2} \ge c2^j,
\]
where $c=(1+4\pi^2)^{-1}$. Since $\omega_0(E_N)=|E_N|$, we have
\[
 |\omega_{r_j}(E_N)-\omega_0(E_N)|  \ge(c2^j-1)|E_N|.
\]
Since $1\in I$ and $1-r_j=2^{-j}\le|I|$ for $j\ge n$, we have $r_j\in A_I$ and $(r_j,0)\in F_I$.
Testing \eqref{eq:source-local-harmonic-test} with $\mathbf1_{E_N}$ gives
\[
 \begin{aligned}
 \mathcal C_1(\mu;\delta) &\ge\frac1{|E_N|} \int_{F_I}|\omega_z(E_N)-\omega_w(E_N)|d\mu\\
 &\ge c\sum_{j=n}^N\frac1j -\sum_{j=n}^N\frac{2^{-j}}j \longrightarrow\infty \qquad(N\to\infty).
 \end{aligned}
\]
\end{proof}

\section{Cauchy potential criteria for \texorpdfstring{$1\le p<\infty$}{1 <= p < infinity}}
\label{sec:joint-tests}

Throughout this section, $\mu$ is a finite positive Borel measure on $\overline\D^2$. For a Borel set $E\subseteq\overline\D^2$, the
potential $G_E$ in \eqref{eq:joint-set-potential} satisfies $G_E(0)=0$. 
Differentiation under the integral gives
\[
 G_E'(a)=\int_E \left( \frac{\overline z}{(1-\overline za)^2} - \frac{\overline w}{(1-\overline wa)^2} \right) d\mu(z,w).
\]
All area integrals over $S(I)$ are taken over $S(I)\cap\D$.

\subsection{The endpoint \texorpdfstring{$p=1$}{p = 1}}
\label{subsec:H1-pair-endpoint}

For $0<\delta\le1$, set
\[
 \mathfrak C_1(\mu;\delta) = \sup_{\substack{E\subseteq\overline\D^2\\ E\text{ Borel}}}
 \sup_{\substack{I\subseteq\T\\0<|I|\le\delta}} \frac1{|I|} \int_{S(I)}|G_E'(a)|^2(1-|a|^2)\,dA(a).
\]

\begin{theorem}\label{thm:H1-pair-endpoint} The map $\Delta_\mu$ extends boundedly from $H^1$ to $L^1(\mu)$ if and only if
$\mathfrak C_1(\mu;1)<\infty$. For the bounded extension,
\begin{equation}
 \norm{\Delta_\mu}^2\asymp\mathfrak C_1(\mu;1),  \qquad \norm{\Delta_\mu}_e^2 \asymp\lim_{\delta\to0^+}\mathfrak C_1(\mu;\delta).
 \label{eq:H1-joint-norms}
\end{equation}
Moreover, $\Delta_\mu$ admits a compact extension if and only if $\mathfrak C_1(\mu;\delta)\to0$ as $\delta\to0^+$.
\end{theorem}

\begin{proof} Discarding the diagonal mass preserves the operator and essential norms
of $\Delta_\mu$ as in Section~\ref{sec:source-harmonic-tests}, and leaves the potentials $G_E$ unchanged.
We may thus assume that $\mu(\{z=w\})=0$. Put $M=\mu(\overline\D^2)$ and, for $0<\delta\le1$, write
\[
 \gamma_\delta(g) = \sup_{0<|I|\le\delta} \left( \frac1{|I|} \int_{S(I)}|g'(a)|^2(1-|a|^2) dA(a) \right)^{1/2}.
\]
Set
\[
 \beta(\delta)=\sup_E\gamma_\delta(G_E) =\mathfrak C_1(\mu;\delta)^{1/2},
\]
where, throughout the proof, the supremum over $E$ is taken over all Borel subsets of $\overline\D^2$.
Since $\beta(\delta)$ is nondecreasing in $\delta$, $\lim_{\delta\to0^+}\beta(\delta)$ exists in $[0,\infty]$.

\noindent\emph{Boundedness.} For every analytic polynomial $f$, the coefficient pairing gives
\begin{equation}
 \langle f,G_E\rangle  = \sum_{k\ge0}\widehat f(k)\overline{\widehat G_E(k)} = \int_E\Delta_\mu f d\mu. \label{eq:H1-indicator-pairing}
\end{equation}
We also have
\begin{equation}
 \norm u_{L^1(\mu)}  \le4\sup_E\left|\int_Eu\,d\mu\right|, \qquad u\in L^1(\mu).
 \label{eq:H1-L1-set-test}
\end{equation}
Indeed, taking a Borel representative of $u$ and integrating over the sets where its real part is positive and negative gives
$\int|\Re u|\,d\mu\le2\sup_E|\int_Eu\,d\mu|$.
The same estimate holds for $\Im u$, and \eqref{eq:H1-L1-set-test} follows from $|u|\le|\Re u|+|\Im u|$.

Recall that
\[
 \norm g_{\mathrm{BMOA}}\asymp |g(0)|+\gamma_1(g), \qquad g\in\mathrm{BMOA}.
\]
Since $G_E(0)=0$, $H^1$--$\mathrm{BMOA}$ duality and the derivative characterization of $\mathrm{BMOA}$
\cite[Theorems~6.5 and~7.1]{Girela2001} give
\[
 \gamma_1(G_E)  \asymp \sup_{\substack{f\text{ polynomial}\\\norm f_{H^1}\le1}} |\langle f,G_E\rangle|.
\]
If the supremum is finite, the coefficient pairing extends to a bounded functional on $H^1$. Testing on the monomials shows that its
$\mathrm{BMOA}$ representative is $G_E$. Thus the comparison also holds when the quantities are infinite.
Taking the supremum over $E$ and using \eqref{eq:H1-indicator-pairing} and \eqref{eq:H1-L1-set-test}, we obtain
\[
 \begin{aligned}  \beta(1) 
 &\asymp \sup_{\substack{f\text{ polynomial}\\\norm f_{H^1}\le1}} \sup_E\left|\int_E\Delta_\mu f\,d\mu\right|\asymp
 \sup_{\substack{f\text{ polynomial}\\\norm f_{H^1}\le1}} \norm{\Delta_\mu f}_{L^1(\mu)}.
 \end{aligned}
\]
The boundedness criterion and the first comparison in \eqref{eq:H1-joint-norms} follow by polynomial density.

\medskip
\noindent\emph{Upper estimate for the essential norm.} Assume that $\beta(1)<\infty$. We first establish the uniform radial approximation estimate
\begin{equation}
 \limsup_{r\to1^-}\sup_E  \norm{G_E-D_rG_E}_{\mathrm{BMOA}} \lesssim\lim_{\delta\to0^+}\beta(\delta), \label{eq:H1-uniform-radial-approximation}
\end{equation}
where $D_rg(a)=g(ra)$.

Fix $0<t<1/4$ and $1-t<r<1$, and put $d=1-r$. Let $I$ be an arc of length $h\le2t$, and let $L$ be
the concentric arc of length $h+d<3t$. The identity
\[
 1-|ra|=d+r(1-|a|)
\]
implies that $r(S(I)\cap\D)\subseteq S(L)\cap\D$. Moreover, since $r>3/4$ and $1-|a|\le h$ on $S(I)$,
\[
 \frac{1-|a|^2}{1-|ra|^2} \le \frac{2(1-|a|)}{d+r(1-|a|)} \le\frac{4h}{h+d}.
\]
Using $(D_rG_E)'(a)=rG_E'(ra)$ and changing variables $b=ra$, we obtain
\[
 \begin{aligned}
 &\frac1h\int_{S(I)}  |(D_rG_E)'(a)|^2(1-|a|^2)\,dA(a)\\
  \le& \frac4{h+d}\int_{S(L)} |G_E'(b)|^2(1-|b|^2)\,dA(b)\le4\beta(3t)^2.
 \end{aligned}
\]
Since $h\le2t$ and $|L|\le3t$, the triangle inequality gives
\begin{equation}
 \gamma_{2t}(G_E-D_rG_E) \le\beta(2t)+2\beta(3t) \le3\beta(3t).
 \label{eq:H1-short-box-dilation}
\end{equation}

For an arc $I$ with $|I|>2t$, partition $I$ into subarcs $I_\ell$ with $t\le|I_\ell|\le2t$. Then
\[
 S(I)\cap\{|a|>1-t\}\subseteq\bigcup_\ell S(I_\ell),  \qquad \sum_\ell|I_\ell|=|I|.
\]
By \eqref{eq:H1-short-box-dilation},
\[
 \begin{aligned}
 &\frac1{|I|}\int_{S(I)\cap\{|a|>1-t\}} |(G_E-D_rG_E)'(a)|^2(1-|a|^2)\,dA(a)\\
  \le& \frac{9\beta(3t)^2}{|I|}\sum_\ell|I_\ell| =9\beta(3t)^2.
 \end{aligned}
\]

For $|a|\le1-t$, both $|1-\overline za|$ and $|1-\overline wa|$ are at least $t$, so differentiation gives
\[
 |G_E'(a)|\le2Mt^{-2},  \qquad |G_E''(a)|\le4Mt^{-3}, \qquad |a|\le1-t.
\]
Since the segment from $ra$ to $a$ lies in $\{|b|\le1-t\}$,
\[
 \begin{aligned}
 |G_E'(a)-rG_E'(ra)| &\le |G_E'(a)-G_E'(ra)|+(1-r)|G_E'(ra)|\\
 &\lesssim Mt^{-3}(1-r), \qquad |a|\le1-t.
 \end{aligned}
\]
For every arc $I$, integration in polar coordinates gives
\[
 \frac1{|I|}\int_{S(I)}(1-|a|^2)dA(a) =\bigl(1-(1-|I|)^2\bigr)^2/2\le2|I|^2.
\]
Using \eqref{eq:H1-short-box-dilation} for $|I|\le2t$ and splitting the boxes with $|I|>2t$ at radius $1-t$, we obtain
\[
 \sup_E\gamma_1(G_E-D_rG_E)^2  \le9\beta(3t)^2+CM^2t^{-6}(1-r)^2.
\]
Since $(G_E-D_rG_E)(0)=0$, the $\mathrm{BMOA}$ norm is comparable to $\gamma_1(G_E-D_rG_E)$, and hence
\[
 \limsup_{r\to1^-}\sup_E  \norm{G_E-D_rG_E}_{\mathrm{BMOA}} \lesssim\beta(3t).
\]
Letting $t\to0^+$ proves \eqref{eq:H1-uniform-radial-approximation}.

For each fixed $0<r<1$, the dilation $D_r$ is compact on $H^1$. Indeed, Montel's theorem gives local uniform
convergence along a subsequence of any bounded sequence in $H^1$, and dilation then gives uniform convergence
on $\overline\D$. Thus $\Delta_\mu D_r$ is compact. For every analytic polynomial $f$, we have
\[
 \int_E\Delta_\mu(I-D_r)fd\mu =\langle f,G_E-D_rG_E\rangle.
\]
By \eqref{eq:H1-L1-set-test}, duality and polynomial density,
\[
 \norm{\Delta_\mu}_e \le\norm{\Delta_\mu(I-D_r)} \lesssim\sup_E\norm{G_E-D_rG_E}_{\mathrm{BMOA}}.
\]
Taking the limit superior as $r\to1^-$ and applying \eqref{eq:H1-uniform-radial-approximation}, we obtain
\[
 \norm{\Delta_\mu}_e \lesssim\lim_{\delta\to0^+}\beta(\delta).
\]

\medskip
\noindent\emph{Lower estimate for the essential norm.} Fix a compact operator $K:H^1\to L^1(\mu)$ and put $c=\norm{\Delta_\mu-K}$. For every analytic polynomial
$f$, the sequence $(z^nf)_{n\ge0}$ is bounded and converges weakly to zero in $H^2$. Since the inclusion $H^2\hookrightarrow H^1$
is bounded, $K|_{H^2}:H^2\to L^1(\mu)$ is compact, and hence
$\norm{K(z^nf)}_{L^1(\mu)}\to0$. Using $\norm{z^nf}_{H^1}=\norm f_{H^1}$, we get
\begin{equation}
 \limsup_{n\to\infty}\norm{\Delta_\mu(z^nf)}_{L^1(\mu)} \le c\norm f_{H^1}.
 \label{eq:H1-shift-bound}
\end{equation}
Lemma~\ref{lem:loc-boundary-marginal} therefore gives $\eta_\partial\le2c\,m$.

For $0<\rho<1$, let
\[
 E_\rho=\{(z,w)\in\overline\D^2:  \rho<|z|<1\text{ or }\rho<|w|<1\}.
\]
On analytic polynomials, define
\[
 \begin{aligned}
 Bf(z,w) &=\mathbf1_\T(z)f(z)-\mathbf1_\T(w)f(w),\\
 H_\rho f(z,w) &=\mathbf1_{E_\rho^c}(z,w) \bigl( \mathbf1_{\{|z|\le\rho\}}f(z) - \mathbf1_{\{|w|\le\rho\}}f(w) \bigr).
 \end{aligned}
\]
By the boundary marginal estimate,
\[
 \norm{Bf}_{L^1(\mu)} \le\int_\T|f|d\eta_\partial \le2c\norm f_{H^1}.
\]
Also, $\sup_{|z|\le\rho}|f(z)|\lesssim_\rho\norm f_{H^1}$, so $H_\rho$ is bounded since $\mu$ is finite. Both operators
extend to $H^1$ by density.

On polynomials, and hence on $H^1$, we have
\[
 \Delta_\mu-H_\rho  =\mathbf1_{E_\rho}\Delta_\mu+\mathbf1_{E_\rho^c}B.
\]
Using $\norm{B}\le2c$ and $\norm{\Delta_\mu-K}=c$, we obtain
\[
 \norm{\Delta_\mu-H_\rho} \le c+\norm{\mathbf1_{E_\rho}K}+\norm B \le3c+\norm{\mathbf1_{E_\rho}K}.
\]
As $\rho\to1^-$, the sets $E_\rho$ decrease to the empty set, so $\norm{\mathbf1_{E_\rho}u}_{L^1(\mu)}\to0$ for every $u\in L^1(\mu)$.
Since multiplication by $\mathbf1_{E_\rho}$ is contractive, this convergence is uniform on the compact closure of
$\{Kf:\norm{f}_{H^1}\le1\}$. It follows that $\norm{\mathbf1_{E_\rho}K}\to0$ and
\begin{equation}
 \limsup_{\rho\to1^-}\norm{\Delta_\mu-H_\rho}  \le3c.
 \label{eq:H1-spatial-remainder}
\end{equation}

For each Borel set $E$ and $a\in\D$, define
\[
 h_{E,\rho}(a) = \int_{E\cap E_\rho^c} \left( \frac{\mathbf1_{\{|z|\le\rho\}}}{1-\overline za} -
 \frac{\mathbf1_{\{|w|\le\rho\}}}{1-\overline wa} \right)d\mu(z,w).
\]
For every analytic polynomial $f$, the coefficient pairing gives
\[
 \langle f,h_{E,\rho}\rangle =\int_EH_\rho fd\mu.
\]
Differentiating under the integral, we obtain
\[
 |h_{E,\rho}'(a)|\le\frac{2M}{(1-\rho)^2}, \qquad a\in\D.
\]
Since $|I|^{-1}\int_{S(I)}(1-|a|^2)dA(a)\le2|I|^2$, we have $h_{E,\rho}\in\mathrm{BMOA}$ and
\[
 \sup_E\gamma_\delta(h_{E,\rho})  \lesssim\frac{M\delta}{(1-\rho)^2}.
\]
By \eqref{eq:H1-indicator-pairing}, for every analytic polynomial $f$,
\[
 \langle f,G_E-h_{E,\rho}\rangle =\int_E(\Delta_\mu-H_\rho)fd\mu.
\]
The right side is bounded in modulus by $\norm{\Delta_\mu-H_\rho}\norm{f}_{H^1}$, so polynomial density
and $H^1$--$\mathrm{BMOA}$ duality give
\[
 \sup_E\norm{G_E-h_{E,\rho}}_{\mathrm{BMOA}} \lesssim\norm{\Delta_\mu-H_\rho}.
\]
The triangle inequality for $\gamma_\delta$ now yields
\[
 \begin{aligned}
 \beta(\delta) &\le\sup_E\gamma_\delta(G_E-h_{E,\rho}) +\sup_E\gamma_\delta(h_{E,\rho})\lesssim\norm{\Delta_\mu-H_\rho}
 +\frac{M\delta}{(1-\rho)^2}.
 \end{aligned}
\]
First let $\delta\to0^+$ with $\rho$ fixed, and then let $\rho\to1^-$. By \eqref{eq:H1-spatial-remainder},
\[
 \lim_{\delta\to0^+}\beta(\delta)\lesssim c.
\]
Taking the infimum over all compact operators $K:H^1\to L^1(\mu)$ gives the required lower estimate.
Together with the upper estimate, this proves the second comparison in \eqref{eq:H1-joint-norms}.

\medskip
\noindent\emph{Compactness.} Suppose that $\beta(\delta)\to0$ as $\delta\to0^+$. We first prove
that $\beta(1)<\infty$. Choose a dyadic length $0<h\le1/2$ such that $\beta(h)<\infty$. The Carleson boxes over the dyadic arcs
of length $h$ cover the annulus $\{1-h<|a|<1\}$. Summing the corresponding box estimates gives
\[
 \int_{\{1-h<|a|<1\}}  |G_E'(a)|^2(1-|a|^2)dA(a) \le\beta(h)^2.
\]
On $\{|a|\le1-h\}$, we have $|G_E'(a)|\le2Mh^{-2}$.
Since
\[
 \int_\D(1-|a|^2)\,dA(a)=\frac12,
\]
we obtain
\[
 \sup_E\int_\D|G_E'(a)|^2(1-|a|^2)dA(a) \le\beta(h)^2+2M^2h^{-4}<\infty.
\]
For arcs with $|I|\le h$, the normalized box integrals are bounded by $\beta(h)^2$. For arcs with $|I|>h$, they are
bounded by
\[
 \frac1h\left(\beta(h)^2+2M^2h^{-4}\right).
\]
Thus $\beta(1)<\infty$, and the boundedness criterion applies. The second comparison in \eqref{eq:H1-joint-norms} then gives
$\norm{\Delta_\mu}_e=0$, so $\Delta_\mu$ is compact. Conversely, compactness implies boundedness and
$\norm{\Delta_\mu}_e=0$, and hence $\beta(\delta)\to0$ by the same comparison.
\end{proof}

\subsection{Joint tests for \texorpdfstring{$1<p<\infty$}{1 < p < infinity}} \label{subsec:joint-family-tests}

\begin{proof}[Proof of Theorem~\ref{thm:joint-family-tests}] Put $M=\mu(\overline{\D}^{2})$. For
$g\in L^{p'}(\mu)$, define
\[
 G_g(a)=\int_{\overline{\D}^{2}} \left(\frac1{1-\overline za} -\frac1{1-\overline wa}\right)g(z,w)d\mu(z,w).
\]
By H\"older's inequality, $\norm{g}_{L^1(\mu)}\le M^{1/p}\norm{g}_{L^{p'}(\mu)}$.
Thus $G_g$ is analytic in $\D$, with $G_g(0)=0$, and for each $0<s<1$,
\begin{equation}
 \sup_{|a|\le s}|G_g'(a)| \le\frac{2M^{1/p}}{(1-s)^2} \norm{g}_{L^{p'}(\mu)}.
 \label{eq:joint-potential-derivative-bound}
\end{equation}

For $0\le R<1$, put
\[
 F(R)=\sup_{\norm{g}_{L^{p'}(\mu)}\le1} \norm{\mathcal A_RG_g}_{p'}.
\]
We first prove that
\begin{equation}
 F(R)^{p'}=T_{p'}(\mu;R). \label{eq:joint-full-family-identity}
\end{equation}
If $g=\sum_{j=1}^m c_j\mathbf1_{E_j}$ with pairwise disjoint Borel sets $E_j$, then
\[
 G_g=\sum_{j=1}^m c_jG_{E_j},  \qquad \norm{g}_{L^{p'}(\mu)}^{p'} =\sum_{j=1}^m|c_j|^{p'}\mu(E_j).
\]
By the definition of $T_{p'}(\mu;R)$, we have $T_{p'}(\mu;R)\le F(R)^{p'}$. For the reverse inequality,
assume that $T_{p'}(\mu;R)<\infty$. Given $g\in L^{p'}(\mu)$, choose
Borel simple functions $g_n\to g$ in $L^{p'}(\mu)$. By \eqref{eq:joint-potential-derivative-bound},
$G_{g_n}'\to G_g'$ uniformly on compact subsets of $\D$. Applying Fatou's lemma first on $\Gamma(\zeta)\cap\{|a|>R\}$
and then on $\T$, we obtain
\[
 \begin{aligned}
 \norm{\mathcal A_RG_g}_{p'}^{p'} &\le\liminf_{n\to\infty} \norm{\mathcal A_RG_{g_n}}_{p'}^{p'}\le T_{p'}(\mu;R)\norm{g}_{L^{p'}(\mu)}^{p'}
 \end{aligned}
\]
where the last inequality uses $\norm{g_n}_{L^{p'}(\mu)}\to\norm{g}_{L^{p'}(\mu)}$.
Taking the supremum over the unit ball proves \eqref{eq:joint-full-family-identity}.
Since $\mathcal A_{R_2}G\le\mathcal A_{R_1}G$ for $R_1\le R_2$, $F(R)$ is nonincreasing and has a limit as $R\to1^-$.

\medskip
\noindent\emph{Boundedness.} The area characterization of Hardy spaces \cite[(1.1), with $n=1$]{Pelaez2016}, with the fixed
approach region $\Gamma(\zeta)$ in place of the angular Stolz region, gives
\begin{equation}
 \norm{G}_{H^{p'}} \asymp_p\norm{\mathcal A_0G}_{p'}, \qquad G(0)=0,
 \label{eq:joint-classical-Hardy-input}
\end{equation}
Indeed, for $a=r\xi\ne0$ and $\zeta\in\T$, $|a-\zeta|^2=(1-r)^2+r|\xi-\zeta|^2$; the fixed Euclidean approach regions lie between angular
Stolz regions of two fixed positive apertures. By Hardy space duality
\cite[Theorem~7.3]{Duren1970}, we also have
\[
 \norm{G}_{H^{p'}} \asymp_p \sup_{\substack{f\text{ polynomial}\\
 \norm{f}_{H^p}\le1}}|\langle f,G\rangle|.
\]
The comparisons hold also for infinite values (with $G(0)=0$ in \eqref{eq:joint-classical-Hardy-input}). If the supremum in the
duality comparison is finite, the pairing defines a bounded functional on $H^p$. Testing on monomials identifies its $H^{p'}$
representative with $G$.

For every analytic polynomial $f$, the coefficient pairing gives
\[
 \langle f,G_g\rangle  =\int_{\overline{\D}^{\,2}} (f(z)-f(w))\overline g\,d\mu(z,w).
\]
Consequently,
\[
 \begin{aligned}
 F(0) &\asymp_p \sup_{\norm{g}_{L^{p'}(\mu)}\le1} \norm{G_g}_{H^{p'}}\\
 &\asymp_p \sup_{\substack{f\text{ polynomial}\\
 \norm{f}_{H^p}\le1}} \sup_{\norm{g}_{L^{p'}(\mu)}\le1} |\langle f,G_g\rangle|=\sup_{\substack{f\text{ polynomial}\\
 \norm{f}_{H^p}\le1}} \norm{\Delta_\mu f}_{L^p(\mu)}.
 \end{aligned}
\]
Polynomial density and \eqref{eq:joint-full-family-identity} now give the
boundedness criterion and $\norm{\Delta_\mu}^{p'}\asymp_p T_{p'}(\mu;0)$.

\medskip
\noindent\emph{Essential norm.} Assume henceforth that $\Delta_\mu$ is bounded, and define
$A:L^{p'}(\mu)\to H^{p'}$ by $Ag=G_g$. Let $J_Lg(u)=\int u\overline g\,d\mu$ and
$J_HG(f)=\langle f,G\rangle$ denote the conjugate-linear duality identifications of $L^{p'}(\mu)$ and $H^{p'}$ with the respective
duals. The pairing identity gives $J_H A=\Delta_\mu^*J_L$, where $J_L$ is isometric and the bounds for $J_H$ and $J_H^{-1}$
depend only on $p$. By Schauder's theorem, taking adjoints preserves compactness, so $\norm{\Delta_\mu^*}_e\le\norm{\Delta_\mu}_e$.
For the reverse inequality, take a compact operator $C:(L^p(\mu))^*\to(H^p)^*$. By reflexivity of $H^p$ and $L^p(\mu)$,
its adjoint is a compact operator $C^*:H^p\to L^p(\mu)$ with $\norm{\Delta_\mu-C^*}=\norm{\Delta_\mu^*-C}$. Thus
$\norm{\Delta_\mu^*}_e=\norm{\Delta_\mu}_e$ and
\[
 \norm{\Delta_\mu}_e\asymp_p\norm{A}_e.
\]
It remains to prove that
\[
 \norm{A}_e\asymp_p\lim_{R\to1^-}F(R).
\]

For $G\in H^{p'}$, we have $\mathcal A_0G\in L^{p'}(m)$. The integral defining $\mathcal A_RG(\zeta)$ tends to zero wherever
$\mathcal A_0G(\zeta)<\infty$. Since $\mathcal A_RG\le\mathcal A_0G$, dominated convergence yields $\norm{\mathcal A_RG}_{p'}\to0$
as $R\to1^-$. Applying \eqref{eq:joint-classical-Hardy-input} to $G-G(0)$ also gives $\norm{\mathcal A_RG}_{p'}\lesssim_p\norm{G}_{H^{p'}}$.
Using this bound for $G-H$ and the triangle inequality gives
\[
 \bigl|\norm{\mathcal A_RG}_{p'}   -\norm{\mathcal A_RH}_{p'}\bigr| \lesssim_p\norm{G-H}_{H^{p'}}.
\]
Covering the compact closure of the image of the unit ball under a compact operator
$K:L^{p'}(\mu)\to H^{p'}$ by finitely many balls of arbitrarily small radius gives
\[
 \sup_{\norm{g}_{L^{p'}(\mu)}\le1} \norm{\mathcal A_R(Kg)}_{p'}\to0 \qquad(R\to1^-).
\]
Since
\[
 F(R)\lesssim_p\norm{A-K} +\sup_{\norm{g}_{L^{p'}(\mu)}\le1} \norm{\mathcal A_R(Kg)}_{p'},
\]
letting $R\to1^-$ and taking the infimum over compact operators $K$ yields
\begin{equation}
 \lim_{R\to1^-}F(R)\lesssim_p\norm{A}_e.
 \label{eq:joint-essential-tail-lower}
\end{equation}

For the reverse inequality, let $D_sG(a)=G(sa)$, where $0<s<1$. Since $D_s$ is compact on $H^{p'}$,
so is $D_sA$. Fix $R_0\in(0,1)$ and choose $R\in(R_0,1)$.
Keep $R_0$ and $R$ fixed and take $s$ such that $sR>R_0$. For $g\in L^{p'}(\mu)$, put
$H_g=G_g-D_sG_g$.

For $|a|\le R$, differentiation and H\"older's inequality give
\[
 |G_g'(a)|\lesssim \frac{M^{1/p}}{(1-R)^2}\norm{g}_{L^{p'}(\mu)},
 \qquad |G_g''(a)|\lesssim \frac{M^{1/p}}{(1-R)^3}\norm{g}_{L^{p'}(\mu)}.
\]
Since $[sa,a]\subseteq\{|b|\le R\}$, we can estimate
\[
 |H_g'(a)| \le |G_g'(a)-G_g'(sa)|+(1-s)|G_g'(sa)|.
\]
Consequently,
\[
 \sup_{|a|\le R}|H_g'(a)| \lesssim\frac{M^{1/p}(1-s)}{(1-R)^3} \norm{g}_{L^{p'}(\mu)}.
\]

To estimate $\mathcal A_RH_g$, note that $s\Gamma(\zeta)\subseteq\Gamma(\zeta)$, since
\[
 |sa-\zeta|  \le s|a-\zeta|+1-s <2(1-s|a|),\qquad a\in\Gamma(\zeta).
\]
The identity $(D_sG)'(a)=sG'(sa)$ and the change of variables $b=sa$ therefore give
$\mathcal A_R(D_sG)\le\mathcal A_{sR}G$ pointwise on $\T$. Since $R>sR>R_0$,
\[
 \begin{aligned}
 \norm{\mathcal A_RH_g}_{p'} &\le\norm{\mathcal A_RG_g}_{p'} +\norm{\mathcal A_{sR}G_g}_{p'}\\
 &\le2F(R_0)\norm{g}_{L^{p'}(\mu)}.
 \end{aligned}
\]
Since $H_g(0)=0$ and the normalized area of $\D$ is one, splitting the area integral at radius $R$ and applying
\eqref{eq:joint-classical-Hardy-input} gives
\[
 \begin{aligned}
 \norm{H_g}_{H^{p'}}  &\lesssim_p \sup_{|a|\le R}|H_g'(a)| +\norm{\mathcal A_RH_g}_{p'}\\
 &\lesssim_p \left(\frac{M^{1/p}(1-s)}{(1-R)^3} +F(R_0)\right)\norm{g}_{L^{p'}(\mu)}.
 \end{aligned}
\]
Since $D_sA$ is compact, it follows that
\[
 \norm{A}_e\le\norm{A-D_sA} \lesssim_p\frac{M^{1/p}(1-s)}{(1-R)^3}+F(R_0).
\]
Letting $s\to1^-$ with $R_0$ and $R$ fixed, and then letting $R_0\to1^-$, gives $\norm{A}_e\lesssim_p\lim_{R\to1^-}F(R)$. 
Together with \eqref{eq:joint-essential-tail-lower} and \eqref{eq:joint-full-family-identity}, this proves
\[
 \norm{\Delta_\mu}_e^{p'}  \asymp_p\lim_{R\to1^-}T_{p'}(\mu;R).
\]

\medskip
\noindent\emph{Compactness.}Suppose that $T_{p'}(\mu;R)\to0$ as $R\to1^-$. By \eqref{eq:joint-full-family-identity}, choose $0<R<1$ with
$F(R)<\infty$. Split the area integral at $|a|=R$. The derivative estimate \eqref{eq:joint-potential-derivative-bound} bounds the
part on $|a|\le R$, and $\norm{\mathcal A_RG_g}_{p'}\le F(R)$ for $\norm{g}_{L^{p'}(\mu)}\le1$. The triangle inequality gives
\[
 F(0)\le\frac{2M^{1/p}}{(1-R)^2}+F(R)<\infty.
\]
Hence $\Delta_\mu$ has a bounded extension, and the essential norm formula gives its compactness. The converse follows from the same
formula.
\end{proof}

\section{Local integral criteria for \texorpdfstring{$p>2$}{p > 2}} \label{sec:super-Hilbert}

For the upper estimates in Theorem~\ref{thm:pair-embedding}, we integrate $f'$ along $[z,w]$ when $z,w\in\D$ and
$|z-w|\le\frac14\min\{1-|z|,1-|w|\}$. For the remaining off-diagonal pairs, we assign a common dyadic arc $I$ and a subarc $J_\xi\subseteq I$
to each endpoint $\xi\in\{z,w\}$. Local integrals of $|f'|^p$ control $f(\xi)-f(c_{J_\xi})$. A path inequality reduces the weighted
sum of $|f(c_{J_\xi})-f(c_I)|^p$ to an $L^p(m)$ estimate for the $p$-variation of the center values along dyadic chains.

\begin{proposition}\label{prop:Hp-pair-embedding} Let $2<p<\infty$, $s_0\ge0$, and let $\mu$ be a finite
positive Borel measure on $\overline\D^2$, with $L$ and $L_\partial$ as in Theorem~\ref{thm:pair-embedding}.
If $L<\infty$, then
\begin{equation}
 \int_{\overline\D^2}|f(z)-f(w)|^p\,d\mu(z,w) \lesssim_p L\norm{f}_{H^p}^p \label{eq:Hp-pair-global}
\end{equation}
for every analytic polynomial $f$. Moreover, writing $f_r(z)=f(rz)$, we have
\begin{equation}
 \limsup_{r\to1^-}  \sup_{\substack{f\text{ polynomial}\\\norm{f}_{H^p}\le1}} \int_{\overline\D^2}
 |(f-f_r)(z)-(f-f_r)(w)|^p\,d\mu(z,w) \lesssim_p L_\partial.
 \label{eq:Hp-pair-boundary}
\end{equation}
\end{proposition}

We may take $s_0=5$ in proving the proposition: the following lemma with $s=5$, together with $\lambda_{p,0}^{\mu}\le\lambda_{p,s_0}^{\mu}$,
bounds the supremum and boundary limit superior for $s=5$ by $C_p$ times the corresponding quantities for $s=s_0$.

\begin{lemma}\label{lem:Hp-window-comparison} Let $0<p<\infty$, $s\ge0$, and let $\mu$ be a finite
positive Borel measure on $\overline\D^2$. Then
\[
 \begin{aligned}
 \sup_{a\in\D}\frac{\lambda_{p,s}^{\mu}(a)}{1-|a|}  &\asymp_{p,s} \sup_{a\in\D}\frac{\lambda_{p,0}^{\mu}(a)}{1-|a|},\\
 \limsup_{|a|\to1^-}\frac{\lambda_{p,s}^{\mu}(a)}{1-|a|} &\asymp_{p,s} \limsup_{|a|\to1^-}\frac{\lambda_{p,0}^{\mu}(a)}{1-|a|}.
 \end{aligned}
\]
\end{lemma}

\begin{proof} Fix $a\in\D$ and put $A=2^{s+1}$ and $h=1-|a|$. We choose $b\in\D$ such that $Q_s(a)\subseteq Q_0(b)$ and
$|1-\overline b\xi|\le A|1-\overline a\xi|$ for $\xi\in\overline\D$.
If $Ah<1$, take
$b=(1-Ah)a/|a|$. Then $1-|b|=Ah$ and $|a-b|=(A-1)h$. For $z\in Q_s(a)$, we have
\[
 |z-b|\le|z-a|+|a-b|  <(2A-1)h<2(1-|b|),
\]
so $Q_s(a)\subseteq Q_0(b)$. Moreover, since $|1-\overline a\xi|\ge h$ for $\xi\in\overline\D$,
\[
 |1-\overline b\xi|  \le|1-\overline a\xi|+(A-1)h \le A|1-\overline a\xi|.
\]

If $Ah\ge1$, take $b=0$. Then $Q_s(a)\subseteq Q_0(b)=\overline\D$ and
\[
 |1-\overline b\xi|=1\le Ah  \le A|1-\overline a\xi|.
\]
Since $1-|b|\le Ah$ in both cases, it follows from \eqref{eq:Hp-general-pair-lambda} that
\[
 \frac{\lambda_{p,s}^{\mu}(a)}{1-|a|}  \le A^p\frac{\lambda_{p,0}^{\mu}(b)}{1-|a|} \le A^{p+1}\frac{\lambda_{p,0}^{\mu}(b)}{1-|b|}.
\]

Taking the supremum over $a\in\D$ gives the first upper estimate. For the second, note that $1-|b|=A(1-|a|)\to0$ as $|a|\to1^-$.
The reverse inequalities follow from $Q_0(a)\subseteq Q_s(a)$.
\end{proof}

\subsection{Dyadic grids and local estimates}\label{subsec:Hp-local-estimates}

We identify $\T$ with $\mathbb R/\mathbb Z$ via the map $t\mapsto e^{2\pi it}$. For $\theta\in\{0,1/3\}$, let
$\mathcal G^\theta$ be the dyadic grid consisting of the arcs
\[
 J_{n,k}^\theta=\theta+2^{-n}[k,k+1)\pmod1, \qquad n\ge0,\quad 0\le k<2^n.
\]
The half-open arcs of each generation partition $\T$. Any two arcs in the same grid are either disjoint or nested.
Each arc has two children, and each arc of generation $n\ge1$ has a unique parent.
We use the following covering lemma, which is the case $\delta=1/3$ of \cite[Proposition~2.1]{Mei2003}; see also
\cite[Lemma~2.1]{AlemanPottReguera2017}.

\begin{lemma}\label{lem:Hp-two-grid-covering} For every arc $H\subseteq\T$ of positive length, there exists $I\in\mathcal G^0\cup\mathcal G^{1/3}$
such that $H\subseteq I$ and $|I|\le6|H|$.
\end{lemma}

\begin{proof} If $|H|\ge1/6$, take $I=\T$. For $|H|<1/6$, choose $h=2^{-n}$ with $3|H|<h\le6|H|$. At generation $n$ the
endpoint sets are $h\mathbb Z$ and $1/3+h\mathbb Z$ modulo $1$. Their circular distance is $\operatorname{dist}(1/3,h\mathbb Z)
=h\operatorname{dist}(2^n/3,\mathbb Z)=h/3$, since $2^n/3$ has fractional part $1/3$ or $2/3$.
As $|H|<h/3$, at least one endpoint set is disjoint from $H$.
In that grid, $H$ lies in an arc of length $h\le6|H|$.
\end{proof}

For $J=J_{n,k}^\theta$, let $|J|=2^{-n}$ and denote its midpoint by
\[
 \zeta_J=\exp\bigl(2\pi i(\theta+(k+1/2)2^{-n})\bigr).
\]
For each $\zeta\in\T$, let $J_n^\theta(\zeta)$ be the unique arc of generation $n$ containing $\zeta$.
We suppress $\theta$ when the grid is fixed. The two roots $J_{0,0}^0$ and $J_{0,0}^{1/3}$
both represent $\T$, but are treated as distinct indexed arcs.

Fix $\kappa=1/8$ and $c=\kappa/8$, and for each dyadic arc $J$ put $c_J=(1-\kappa|J|)\zeta_J$, so that
$1-|c_J|=\kappa|J|$.
For $\xi\in\overline\D$, write $\delta(\xi)=1-|\xi|$ and $\zeta_\xi=\xi/|\xi|$ if $\xi\ne0$, with $\zeta_0=1$.
If $\zeta_\xi\in J$ and $\delta(\xi)\le|J|$, then $|\zeta_\xi-\zeta_J|\le\pi|J|$. With
$C_0=1+\pi+\kappa$, we obtain
\begin{equation}
 |\xi-c_J|\le\delta(\xi)+|\zeta_\xi-\zeta_J|+\kappa|J| \le C_0|J|<8|J|=2^6(1-|c_J|).
 \label{eq:Hp-pair-center-bound}
\end{equation}
In particular, $\xi\in Q_5(c_J)$.

For each dyadic arc $J$, define the Whitney region
\[
 R_J=\left\{z\in\D:\zeta_z\in J,\quad \frac{|J|}{2}<\delta(z)\le|J|\right\}.
\]
In particular, $R_{J_{0,0}^\theta}=D(0,1/2)$. Since the intervals $(2^{-n-1},2^{-n}]$, $n\ge0$,
partition $(0,1]$ and the arcs of each generation partition $\T$, we have
\begin{equation}
 \D=\bigsqcup_{J\in\mathcal G^\theta}R_J, \qquad \theta\in\{0,1/3\}.
 \label{eq:Hp-Whitney-partition}
\end{equation}

For a dyadic arc $J$, write $h=|J|$ and set
\[
 \begin{aligned}
 \Gamma_J^* &=\bigcup_{z\in R_J}[z,c_J], ~~~~\Gamma_J^{\mathrm{near}} =\bigcup_{\substack{z\in R_J,\ w\in\D\\
 |z-w|\le\delta(z)/4}}[z,w],\\
 \Gamma_J^{\mathrm{ang}} &=\{(1-\kappa h)\zeta:\zeta\in J\}.
 \end{aligned}
\]
For $E\subseteq\D$, write $E_{ch}=\bigcup_{\xi\in E}D(\xi,ch)$ and define
\[
 R_J^*=(\Gamma_J^*)_{ch},\qquad  R_J^{**} =(\Gamma_J^*\cup\Gamma_J^{\mathrm{near}} \cup\Gamma_J^{\mathrm{ang}})_{ch}.
\]

\begin{lemma}\label{lem:Hp-Whitney-regions} Let $J$ be an arc in either grid and write $h=|J|$.
For $\xi\in\Gamma_J^*\cup\Gamma_J^{\mathrm{near}}\cup \Gamma_J^{\mathrm{ang}}$,
\begin{equation}
 \kappa h\le1-|\xi|\lesssim h,\qquad |\xi-c_J|\lesssim h. \label{eq:Hp-path-geometry}
\end{equation}
Moreover, $R_J^*\subseteq R_J^{**}\subseteq\D$, and for $u\in R_J^{**}$,
\begin{equation}
 (\kappa-c)h<1-|u|\lesssim h,\qquad |u-c_J|\lesssim h.
 \label{eq:Hp-Whitney-scale}
\end{equation}
For $0<p<\infty$, $f$ analytic on $\D$ and $\xi\in\Gamma_J^*\cup\Gamma_J^{\mathrm{near}}\cup\Gamma_J^{\mathrm{ang}}$, we have
\begin{equation}
 |f'(\xi)|^p\le c^{-2}h^{-2}\int_{R_J^{**}}|f'(u)|^p\,dA(u).
 \label{eq:Hp-Whitney-submean}
\end{equation}
If $\xi\in\Gamma_J^*$, the integral may be taken over $R_J^*$. The regions $R_J^{**}$ satisfy
\begin{equation}
 \sum_{\theta\in\{0,1/3\}}\sum_{J\in\mathcal G^\theta} \mathbf1_{R_J^{**}}(u)\lesssim1,\qquad u\in\D,
 \label{eq:Hp-Whitney-overlap}
\end{equation}
and, for every $0<p<\infty$,
\begin{equation}
 \sum_{\theta\in\{0,1/3\}}\sum_{J\in\mathcal G^\theta} |J|^{p-1}\mathbf1_{R_J^{**}}(u)\lesssim_p(1-|u|)^{p-1},
 \qquad u\in\D.  \label{eq:Hp-Whitney-weighted-overlap}
\end{equation}
Both overlap estimates also hold for $R_J^*$.
\end{lemma}

\begin{proof} For $z\in R_J$, we have $\delta(z)>h/2$ and, by \eqref{eq:Hp-pair-center-bound}, $|z-c_J|\le C_0h$.
If $\xi\in[z,c_J]$, convexity of the closed disk of radius $1-\kappa h$ gives $1-|\xi|\ge\kappa h$, and
$|\xi-c_J|\le C_0h$. If $\xi\in[z,w]$ with $z\in R_J$ and $|z-w|\le\delta(z)/4$, then
\[
 1-|\xi|\ge\delta(z)-|z-w|\ge3\delta(z)/4>3h/8,  \qquad |\xi-c_J|\le(C_0+1/4)h.
\]
For $\xi=(1-\kappa h)\zeta$ with $\zeta\in J$, we have $1-|\xi|=\kappa h$ and $|\xi-c_J|\le\pi h$.
The upper bound for $1-|\xi|$ in \eqref{eq:Hp-path-geometry}
follows from $1-|\xi|\le\kappa h+|\xi-c_J|\lesssim h$.

For $u\in R_J^{**}$, choose $\xi\in\Gamma_J^*\cup \Gamma_J^{\mathrm{near}}\cup\Gamma_J^{\mathrm{ang}}$ with
$|u-\xi|<ch$. Then $1-|u|>(\kappa-c)h>0$, $1-|u|\le1-|\xi|+ch\lesssim h$, and
$|u-c_J|\le ch+|\xi-c_J|\lesssim h$. Thus \eqref{eq:Hp-Whitney-scale} holds and $R_J^{**}\subseteq\D$.
The submean inequality for $|f'|^p$ on $D(\xi,ch)\subseteq R_J^{**}$ gives
\[
 |f'(\xi)|^p\le\frac{1}{c^2h^2}  \int_{D(\xi,ch)}|f'(u)|^p\,dA(u).
\]
For $\xi\in\Gamma_J^*$, we have $D(\xi,ch)\subseteq R_J^*\subseteq R_J^{**}$.

Fix $u\in\D$. By \eqref{eq:Hp-Whitney-scale} and $|c_J-\zeta_J|=\kappa|J|$, there are absolute constants
$0<A\le B$, with $B\ge1$, such that $u\in R_J^{**}$ implies $A|J|\le\delta(u)\le B|J|$ and $|u-\zeta_J|\le B|J|$.
For $|J|=2^{-n}$, the inequalities $\delta(u)/B\le2^{-n}\le\delta(u)/A$
allow at most $1+\lfloor\log_2(B/A)\rfloor$ values of $n$. For each such $n\ge1$ and each grid, distinct midpoints at scale
$h=2^{-n}$ have distance at least $2\sin(\pi h)\ge4h$. Consequently, the arcs $J$ with $u\in R_J^{**}$ give disjoint disks
$D(\zeta_J,h)$ contained in $D(u,(B+1)h)$, and there are at most $(B+1)^2$ of them. At generation zero there is one arc per grid.
This proves \eqref{eq:Hp-Whitney-overlap}. On the same arcs, $\delta(u)/B\le|J|\le\delta(u)/A$ gives
$|J|^{p-1}\lesssim_p\delta(u)^{p-1}$ for every $p>0$. Combining this pointwise bound with \eqref{eq:Hp-Whitney-overlap}
proves \eqref{eq:Hp-Whitney-weighted-overlap}. The inclusion $R_J^*\subseteq R_J^{**}$ gives both bounds for $R_J^*$.
\end{proof}

For $2\le p<\infty$, we use the Hardy space derivative estimate
\begin{equation}
 \int_\D|f'(u)|^p(1-|u|)^{p-1}dA(u) \lesssim_p\norm{f}_{H^p}^p,\qquad f\in H^p.  \label{eq:Hp-LP-derivative}
\end{equation}
For $p>2$, this is \cite[Theorem~C, (3.1)]{Luecking1988} with $s=p$. For $p=2$, Parseval's identity gives
\[
 \int_\D|f'(u)|^2(1-|u|)dA(u) =\sum_{n=1}^\infty\frac{n}{2n+1}|\widehat f(n)|^2 \le\frac12\norm{f}_{H^2}^2.
\]
By Tonelli's theorem, \eqref{eq:Hp-Whitney-weighted-overlap} and \eqref{eq:Hp-LP-derivative},
\begin{equation}
 \begin{aligned}
 \sum_{\theta\in\{0,1/3\}}\sum_{J\in\mathcal G^\theta}  |J|^{p-1}\int_{R_J^{**}}|f'(u)|^pdA(u)
 &\lesssim_p\int_\D|f'(u)|^p(1-|u|)^{p-1}dA(u)\\
 &\lesssim_p\norm{f}_{H^p}^p.
 \end{aligned}
 \label{eq:Hp-Whitney-energy}
\end{equation}
Since $R_J^*\subseteq R_J^{**}$, the same estimate holds with $R_J^*$ in place of $R_J^{**}$.

\subsection{Variation estimates along dyadic paths}\label{subsec:Hp-path-variation}

For $0<p<\infty$ and a scalar family $(x_t)_{t\in I}$, where $I=\mathbb N_0$ or $(0,\infty)$, define its
$p$-variation by
\[
 V_p(x_t:t\in I) =\sup_{\substack{t_0<\cdots<t_M\\t_j\in I}} \left(\sum_{j=0}^{M-1}|x_{t_{j+1}}-x_{t_j}|^p\right)^{1/p},
\]
where the supremum is taken over all finite increasing sequences in $I$. For $p\ge1$, this quantity is bounded
by the strong $p$-variation norm defined in
\cite{LeMerdyXu2012}.

\begin{lemma}\label{lem:Hp-variation} Let $2<p<\infty$ and $f\in H^p$. In either grid, we have
\begin{equation} \int_\T V_p\bigl(f(c_{J_n(\zeta)}):n\ge0\bigr)^p \,dm(\zeta) \lesssim_p\norm{f}_{H^p}^p.
\label{eq:Hp-dyadic-variation}
\end{equation}
\end{lemma}

\begin{proof} Fix $\theta\in\{0,1/3\}$ and put $r_n=1-\kappa2^{-n}$, $t_n=-\log r_n$, $y_n(\zeta)=f(r_n\zeta)$ and $e_n(\zeta)=f(c_{J_n(\zeta)})-y_n(\zeta)$.
Let $f^*$ be the radial boundary function of $f$, set equal to zero wherever the finite radial limit does not exist. Then
$y_n=P_{t_n}f^*$ for the Poisson semigroup $(P_t)_{t\ge0}$ on $\T$, where $P_tg=\mathcal P_{e^{-t}}*g$ for $t>0$ and $P_0=\mathrm{Id}$.
Each $P_t$ is a positive contraction on $L^1(m)$ and $L^\infty(m)$. On $L^2(m)$, the semigroup is strongly continuous and self-adjoint,
with Fourier multipliers $e^{-|k|t}$. For $\Re z>0$, the multipliers
$e^{-|k|z}$ define a holomorphic extension with $\norm{P_z}_{L^2\to L^2}\le1$.
By \cite[Corollary~6.1 and (4.16)]{LeMerdyXu2012}, with variation
exponent $q=p>2$, we have
\[
 \norm{V_p(P_t f^*:t>0)}_p \lesssim_p\norm{f^*}_p=\norm{f}_{H^p}.
\]
Since $t_n$ is decreasing, reversing any finite sequence of these times shows that $V_p(y_n:n\ge0)\le V_p(P_t f^*:t>0)$. Hence
\begin{equation}
 \norm{V_p(y_n:n\ge0)}_p\lesssim_p\norm{f}_{H^p}.
 \label{eq:Hp-radial-variation}
\end{equation}

To estimate the angular error, fix $J\in\mathcal G^\theta$ of length $h=|J|=2^{-n}$ and take $\zeta\in J$. The two points $c_J=r_n\zeta_J$ and $r_n\zeta$ can be joined within
$\Gamma_J^{\mathrm{ang}}=r_nJ$ by a circular arc of length at most $\pi h$. Integrating $f'$ along this arc and applying the submean bound \eqref{eq:Hp-Whitney-submean}, we obtain
\begin{equation}
\begin{aligned} |f(c_J)-f(r_n\zeta)|^p \le(\pi h)^p \sup_{\xi\in\Gamma_J^{\mathrm{ang}}} |f'(\xi)|^p
\lesssim_p h^{p-2} \int_{R_J^{**}}|f'(u)|^p\,dA(u).
\end{aligned} \label{eq:Hp-angular-error}
\end{equation}
Integrating \eqref{eq:Hp-angular-error} over each $J$ and using
\eqref{eq:Hp-Whitney-energy} in the sum over all generations gives
\begin{equation}
\begin{aligned}
\sum_{n\ge0}\norm{e_n}_p^p &=\sum_{n\ge0} \sum_{\substack{J\in\mathcal G^\theta\\|J|=2^{-n}}}
\int_J|f(c_J)-f(r_n\zeta)|^p\,dm(\zeta)\\ &\lesssim_p \sum_{J\in\mathcal G^\theta}|J|^{p-1}
\int_{R_J^{**}}|f'(u)|^p\,dA(u) \lesssim_p\norm{f}_{H^p}^p.
\end{aligned} \label{eq:Hp-angular-sum}
\end{equation}
For $n_0<\cdots<n_M$, the inequality $|a-b|^p\le2^{p-1}(|a|^p+|b|^p)$ and the fact that each $e_{n_j}(\zeta)$ occurs in at most two increments give
$V_p(e_n(\zeta):n\ge0)^p\le2^p\sum_{n\ge0}|e_n(\zeta)|^p$. Integrating and applying \eqref{eq:Hp-angular-sum}, we obtain
\[
 \norm{V_p(e_n:n\ge0)}_p^p\le2^p\sum_{n\ge0}\norm{e_n}_p^p  \lesssim_p\norm{f}_{H^p}^p.
\]
Apply the triangle inequality for $p$-variation to $f(c_{J_n(\zeta)})=y_n(\zeta)+e_n(\zeta)$ and use
\eqref{eq:Hp-radial-variation} to obtain
\[
 \norm{V_p(f(c_{J_n(\zeta)}):n\ge0)}_p  \le\norm{V_p(y_n:n\ge0)}_p+\norm{V_p(e_n:n\ge0)}_p \lesssim_p\norm{f}_{H^p}.
\]
\end{proof}

In a fixed grid $\mathcal G$, index each edge by the nonroot arc $K$ that it joins to its parent. The path from $J$ to a strict
ancestor $I$ then uses precisely the edges indexed by $K$ with $J\subseteq K\subsetneq I$.

Let $0\le a_j\le b_j$ be integers for $1\le j\le N$ such that the intervals $[a_j,b_j]$ have disjoint interiors. Then
\begin{equation}
\sum_{j=1}^N|x_{b_j}-x_{a_j}|^p \le V_p(x_n:n\ge0)^p. \label{eq:Hp-disjoint-interval-variation}
\end{equation}
The intervals with $a_j=b_j$ contribute zero. If any intervals remain after discarding them, relabel them so that
\[
a_1<b_1\le a_2<b_2\le\cdots\le a_M<b_M.
\]
The ordered list of distinct endpoints yields a variation sum containing each increment $|x_{b_j}-x_{a_j}|^p$, which proves \eqref{eq:Hp-disjoint-interval-variation}.

\begin{lemma} \label{lem:dyadic-paths} Fix one of the grids $\mathcal G$ and let $A\ge0$. For $I,J\in\mathcal G$ with $J\subsetneq I$, take weights $\alpha_{I,J}\ge0$ subject to
\begin{equation}
\sum_{\substack{I,J\in\mathcal G\\ J\subseteq K\subsetneq I}} \alpha_{I,J} \le A|K| \qquad \text{for every
}K=J_{n,k}\in\mathcal G \text{ with }n\ge1. \label{eq:Hp-abstract-path-capacity}
\end{equation}
Then, for any $0<p<\infty$ and any complex family $(x_J)_{J\in\mathcal G}$, the weighted path estimate is
\begin{equation}
\sum_{\substack{I,J\in\mathcal G\\J\subsetneq I}} \alpha_{I,J}|x_J-x_I|^p \le A\int_\T
V_p\bigl(x_{J_n(\zeta)}:n\ge0\bigr)^p \,dm(\zeta). \label{eq:Hp-path-allocation}
\end{equation}
We interpret the right side as zero when $A=0$, even if the variation integral diverges.
\end{lemma}

\begin{proof} If $A=0$, taking $K=J$ in \eqref{eq:Hp-abstract-path-capacity} gives $\alpha_{I,J}=0$ for every $J\subsetneq I$. Assume $A>0$,
fix $N\ge1$, and set
\[
 \mathcal P_N=\{(I,J)\in\mathcal G^2:J\subsetneq I,\ |J|\ge2^{-N}\}.
\]
Each arc at generation $n\le N$ has $n$ strict ancestors, so $\mathcal P_N$ is finite. Equip $\T\times(0,A)$ with $d\Pi=dm ds$.
For each $(I,J)\in\mathcal P_N$, we construct a measurable set
$F_{I,J}\subseteq J\times(0,A)$ with $\Pi(F_{I,J})=\alpha_{I,J}$.
For distinct $(I,J)$ and $(I',J')$, require $F_{I,J}\cap F_{I',J'}=\varnothing$ whenever the paths share an
edge, that is, when $J\subseteq K\subsetneq I$ and $J'\subseteq K\subsetneq I'$ for some $K$.

Choose the sets in decreasing order of the generation of $J$. The sets already chosen for paths that use the edge indexed by $J$
have union
\[
 B_J=\bigcup_{\substack{(I,L)\in\mathcal P_N\\L\subsetneq J\subsetneq I}}      F_{I,L}\subseteq J\times(0,A).
\]
The sets in this union are pairwise disjoint, since all the corresponding paths contain the edge indexed by $J$. Thus
$E_J=(J\times(0,A))\setminus B_J$ satisfies
\[
 \Pi(E_J)=A|J|-\Pi(B_J)  \ge\sum_{I\supsetneq J}\alpha_{I,J}
\]
by \eqref{eq:Hp-abstract-path-capacity} with $K=J$. Enumerate the strict ancestors of $J$ as $I_1,\ldots,I_n$.
The function $H_J(t)=\Pi(E_J\cap(\T\times(0,t]))$, $0\le t\le A$,
is continuous and nondecreasing, since $0\le H_J(t')-H_J(t)\le |J|(t'-t)$ for $t\le t'$.
As $H_J(0)=0$ and $H_J(A)\ge\sum_{i=1}^n\alpha_{I_i,J}$, we can choose $0=t_0\le t_1\le\cdots\le t_n\le A$ with
$H_J(t_r)=\sum_{i=1}^r\alpha_{I_i,J}$. Set
\[
 F_{I_r,J}=E_J\cap(\T\times(t_{r-1},t_r]),\qquad 1\le r\le n.
\]
These sets are disjoint and $\Pi(F_{I_r,J})=\alpha_{I_r,J}$.

Suppose $(I',L)$ was assigned at a greater generation than $(I,J)$
and $J\subseteq K\subsetneq I$, $L\subseteq K\subsetneq I'$ for some $K$.
If $J\cap L=\varnothing$, the assigned sets are disjoint. Otherwise $L\subsetneq J\subseteq K\subsetneq I'$, so
$F_{I',L}\subseteq B_J$ and $F_{I,J}\subseteq E_J$. For paths assigned at the same generation, distinct lower arcs
are disjoint, and paths with the same lower arc have disjoint slices. This verifies the condition at every generation.

Fix $(\zeta,s)\in\T\times(0,A)$. If $(\zeta,s)\in F_{I,J}$, then $\zeta\in J$, so $I=J_a(\zeta)$ and $J=J_b(\zeta)$ for some
$0\le a<b\le N$. This path uses the edges $J_k(\zeta)$, $a<k\le b$.
If two generation intervals have intersecting interiors, they
contain a common edge, contrary to the disjointness of their
assigned sets at $(\zeta,s)$. Applying
\eqref{eq:Hp-disjoint-interval-variation} to $(x_{J_n(\zeta)})_{n\ge0}$ gives
\[
 \sum_{\substack{(I,J)\in\mathcal P_N\\(\zeta,s)\in F_{I,J}}}  |x_J-x_I|^p \le V_p\bigl(x_{J_n(\zeta)}:n\ge0\bigr)^p.
\]
Integrating with respect to $\Pi$ gives
\[
 \sum_{(I,J)\in\mathcal P_N}\alpha_{I,J}|x_J-x_I|^p \le A\int_\T V_p\bigl(x_{J_n(\zeta)}:n\ge0\bigr)^pdm(\zeta).
\]
Since $\mathcal P_N\uparrow\{(I,J)\in\mathcal G^2:J\subsetneq I\}$ and the right side is independent of $N$, monotone convergence gives
\eqref{eq:Hp-path-allocation}.
\end{proof}

For the essential norm estimate, we need only the edges with $|K|<2^{-m}$.

\begin{corollary}\label{lem:Hp-truncated-paths} Fix a grid $\mathcal G$, an integer $m\ge1$ and $A\ge0$.
Let $\alpha_{I,J}\ge0$ for $J\subsetneq I$ in $\mathcal G$ and assume
\begin{equation}
 \sum_{\substack{I,J\in\mathcal G\\J\subseteq K\subsetneq I}} \alpha_{I,J}\le A|K|,\qquad |K|<2^{-m}. \label{eq:Hp-truncated-capacity}
\end{equation}
For $J\subsetneq I$ with $|J|<2^{-m}$, set
\[
 U_{I,J}=\begin{cases} I,& |I|\le2^{-m},\\
 \text{the ancestor of $J$ at generation $m$},& |I|>2^{-m}.
 \end{cases}
\]
Then for $0<p<\infty$ and any complex family $(x_J)_{J\in\mathcal G}$,
\begin{equation}
 \sum_{\substack{I,J\in\mathcal G\\J\subsetneq I,\ |J|<2^{-m}}} \alpha_{I,J}|x_J-x_{U_{I,J}}|^p
 \le A\int_\T V_p(x_{J_n(\zeta)}:n\ge0)^p\,dm(\zeta).   \label{eq:Hp-truncated-path-allocation}
\end{equation}
As in Lemma~\ref{lem:dyadic-paths}, the right side is understood as zero if $A=0$.
\end{corollary}

\begin{proof} For $J\subsetneq U$ put $\widetilde\alpha_{U,J}=\sum_{I\supsetneq J,\ |J|<2^{-m},\ U_{I,J}=U}\alpha_{I,J}$,
with an empty sum equal to zero. Grouping the paths according to their truncated upper endpoints, we rewrite the left side of
\eqref{eq:Hp-truncated-path-allocation} as
$\sum_{J\subsetneq U}\widetilde\alpha_{U,J}|x_J-x_U|^p$,
where the arcs belong to $\mathcal G$.  For $|K|<2^{-m}$, an original path with $|J|<2^{-m}$ satisfies
$J\subseteq K\subsetneq U_{I,J}$ if and only if $J\subseteq K\subsetneq I$. Indeed, if $U_{I,J}\ne I$, then
$|U_{I,J}|=2^{-m}$ and the arcs containing $J$ are nested.  Also, $J\subseteq K$ implies $|J|<2^{-m}$.
Consequently,
\[
 \sum_{\substack{U,J\in\mathcal G\\J\subseteq K\subsetneq U}}  \widetilde\alpha_{U,J}
 =\sum_{\substack{I,J\in\mathcal G\\J\subseteq K\subsetneq I}} \alpha_{I,J}\le A|K|.
\]
If $|K|\ge2^{-m}$, the sum on the left is zero because every truncated upper endpoint has length at most $2^{-m}$.
Lemma~\ref{lem:dyadic-paths} applied to the regrouped weights proves \eqref{eq:Hp-truncated-path-allocation} with the same $A$.
\end{proof}

\subsection{Dyadic decomposition of point pairs}\label{subsec:Hp-pair-decomposition}

For $0<p<\infty$, fix a finite positive Borel measure $\mu$ on $\overline\D^2$. Write $M=\mu(\overline\D^2)$ and set
\[
 \ell_J=\frac{\lambda_{p,5}^{\mu}(c_J)}{1-|c_J|}, \qquad J\in\mathcal G^\theta,\quad\theta\in\{0,1/3\}.
\]
Define
\[
\begin{aligned}
 \mathcal N&=\{(z,w)\in\overline\D^2: 0<|z-w|\le\tfrac14\min\{\delta(z),\delta(w)\}\},\\
 \mathcal S&=\{(z,w)\in\overline\D^2: |z-w|>\tfrac14\min\{\delta(z),\delta(w)\}\},\\
 \mathcal S_N&=\{(z,w)\in\mathcal S: |z-w|\ge2^{-N}\},\qquad N\ge1.
\end{aligned}
\]
The sets $\mathcal N$ and $\mathcal S$ partition the complement of the diagonal. Moreover, $\mathcal S_N\subseteq\mathcal S_{N+1}$
and $\mathcal S=\bigcup_{N\ge1}\mathcal S_N$.

For every $(z,w)\in\mathcal N$, both $z$ and $w$ belong to $\D$. For $J\in\mathcal G^0$, put
$\mathcal N_J=\{(z,w)\in\mathcal N:z\in R_J\}$. By \eqref{eq:Hp-Whitney-partition}, the sets $\mathcal N_J$
form a Borel partition of $\mathcal N$. For $(z,w)\in\mathcal N_J$, write $h=|J|$.
By \eqref{eq:Hp-pair-center-bound}, we have $z\in Q_5(c_J)$ and $|z-c_J|\le C_0h$. Since $|z-w|\le\delta(z)/4\le h/4$,
\[
 |1-\overline{c_J}w| \le1-|c_J|^2+|c_J-z|+|z-w| \le(2\kappa+C_0+1/4)h.
\]
Restricting the first integral in \eqref{eq:Hp-general-pair-lambda} to $\mathcal N_J$, we obtain
\begin{equation}
 \int_{\mathcal N_J}|z-w|^p\,d\mu(z,w)  \lesssim_p h^p\lambda_{p,5}^{\mu}(c_J) =\kappa\ell_Jh^{p+1}.
 \label{eq:Hp-local-pair-mass}
\end{equation}
Let $f$ be analytic on $\D$. Since $[z,w]\subseteq\Gamma_J^{\mathrm{near}}$, integration of $f'$
along $[z,w]$ and \eqref{eq:Hp-Whitney-submean} give
\[
 |f(z)-f(w)|^p  \lesssim_p |z-w|^ph^{-2} \int_{R_J^{**}}|f'(u)|^p\,dA(u).
\]
Integrating over $\mathcal N_J$ and applying \eqref{eq:Hp-local-pair-mass}, we obtain
\begin{equation}
 \int_{\mathcal N_J}|f(z)-f(w)|^p\,d\mu(z,w)  \lesssim_p\ell_J|J|^{p-1} \int_{R_J^{**}}|f'(u)|^p\,dA(u). \label{eq:Hp-near-local}
\end{equation}

We next assign dyadic arcs to the pairs in $\mathcal S_N$.

\begin{lemma}\label{lem:Hp-pair-assignment} Let $N\ge1$.

\textup{(i)} The pairs in $\mathcal S_N$ admit a Borel arc assignment $(z,w)\mapsto I(z,w)$ with values in $\mathcal G^0\cup
(\mathcal G^{1/3}\setminus\{J_{0,0}^{1/3}\})$ such that \[ \begin{gathered} \zeta_z,\zeta_w\in I(z,w),\qquad
\max\{\delta(z),\delta(w)\}\le|I(z,w)|,\\ 2^{-N}\le|I(z,w)|\le36|z-w|. \end{gathered} \] The corresponding grid pieces are \[
\begin{aligned} E_N^{1/3} &=\{(z,w)\in\mathcal S_N: I(z,w)\in\mathcal G^{1/3} \setminus\{J_{0,0}^{1/3}\}\},\\
E_N^0&=\mathcal S_N\setminus E_N^{1/3}.
\end{aligned} \] Both $E_N^0$ and $E_N^{1/3}$ are Borel. In addition, $\mathcal
S_N=E_N^0\sqcup E_N^{1/3}$ and, whenever $(z,w)\in E_N^\theta$, $I(z,w)\in\mathcal G^\theta$.

\textup{(ii)} Fix $\theta\in\{0,1/3\}$. Given a pair $(z,w)\in E_N^\theta$ and an endpoint $\xi\in\{z,w\}$, use \[ h_\xi=
\min\{2^{-n}:0\le n\le N,\ \delta(\xi)\le2^{-n}\}, \] and take $J_\xi\in\mathcal G^\theta$ as the unique arc of length $h_\xi$ containing $\zeta_\xi$. The assignments $(z,w)\mapsto J_z$ and $(z,w)\mapsto J_w$ are Borel on $\mathcal S_N$ and satisfy \[ \zeta_\xi\in J_\xi\subseteq I(z,w), \qquad \delta(\xi)\le|J_\xi|\le|I(z,w)|. \] If $\delta(\xi)\ge2^{-N}$, then $\xi\in R_{J_\xi}$. In the other case $|J_\xi|=2^{-N}$.

\textup{(iii)} In the grid $\mathcal G^\theta$, define the path weights $\alpha_{I,J}$ for $J\subsetneq I$ in $\mathcal G^\theta$ and the endpoint masses $\beta_J$ for $J\in\mathcal G^\theta$ as follows.
\begin{equation}
\begin{aligned} \alpha_{I,J} &=\sum_{\xi=z,w} \mu\{(z,w)\in E_N^\theta: I(z,w)=I,\
J_\xi=J\},\\ \beta_J &=\sum_{\xi=z,w} \mu\{(z,w)\in E_N^\theta:J_\xi=J\}.
\end{aligned}
\label{eq:Hp-path-weights}
\end{equation}
For any arc $K\in\mathcal G^\theta$, the resulting mass bounds are
\begin{equation}
\sum_{\substack{I,J\in\mathcal G^\theta\\ J\subseteq K\subsetneq I}} \alpha_{I,J} \lesssim_p\ell_K|K|, \qquad
\beta_K\lesssim_p\ell_K|K|. \label{eq:Hp-path-capacity}
\end{equation}
\end{lemma}

\begin{proof}
For \textup{(i)}, fix $(z,w)\in\mathcal S_N$ and put $d=|z-w|$.
Since $\min\{\delta(z),\delta(w)\}<4d$ and
$|\delta(z)-\delta(w)|\le d$, we have
$\max\{\delta(z),\delta(w)\}\le5d$. The triangle inequality gives
$|\zeta_z-\zeta_w|\le\delta(z)+d+\delta(w)\le11d$.
If $d<1/12$, let $t\in[0,1/2]$ be the normalized circular
distance between $\zeta_z$ and $\zeta_w$. Since
$4t\le2\sin(\pi t)=|\zeta_z-\zeta_w|$, we have $t\le11d/4$.
Choose an arc $H$ of length $6d$ containing both points in
its interior. By Lemma~\ref{lem:Hp-two-grid-covering}, some arc $I$
in one of the grids contains $H$ and satisfies $6d\le|I|\le36d$.
If $d\ge1/12$, take $I=J_{0,0}^0$, for which $|I|=1\le12d$.
In both cases,
\begin{equation}
 \zeta_z,\zeta_w\in I,\qquad \max\{\delta(z),\delta(w)\}\le|I|,\qquad \min\{d,1\}\le|I|\le36d.
 \label{eq:Hp-common-ancestor}
\end{equation}
List the arcs of generations $0,\ldots,N$ in the two grids as
$I_1,\ldots,I_m$, keeping only $J_{0,0}^0$ at generation zero.
For each $j$, let $B_j$ consist of the pairs in $\mathcal S_N$
for which $I_j$ satisfies \eqref{eq:Hp-common-ancestor}.
Each $B_j$ is Borel because the radial projection is Borel and
the depths and distance are continuous. The sets $B_j$ cover
$\mathcal S_N$, since $\min\{d,1\}\ge2^{-N}$ there and both roots
represent $\T$. Set $I(z,w)=I_j$ on
$B_j\setminus\bigcup_{k<j}B_k$. This defines a Borel map, and
$E_N^0$ and $E_N^{1/3}$ are unions of its Borel fibers.

For \textup{(ii)}, work on $E_N^\theta$ and fix an endpoint
$\xi\in\{z,w\}$. The function $h_\xi$ takes the value $2^{-n}$
when $2^{-n-1}<\delta(\xi)\le2^{-n}$ for $n<N$, and the value
$2^{-N}$ when $\delta(\xi)\le2^{-N}$. For an arc $J$ in the grid,
$J_\xi=J$ holds exactly when $h_\xi=|J|$ and $\zeta_\xi\in J$.
This gives Borel measurability on each $E_N^\theta$.
By \textup{(i)}, $|I(z,w)|$ is a dyadic length at least
$2^{-N}$ and at least $\delta(\xi)$, so
$\delta(\xi)\le h_\xi\le|I(z,w)|$. Since $J_\xi$ and $I(z,w)$
belong to the same grid and contain $\zeta_\xi$, we have
$J_\xi\subseteq I(z,w)$. If $\delta(\xi)\ge2^{-N}$, then
$h_\xi/2<\delta(\xi)\le h_\xi$, including the case
$\delta(\xi)=h_\xi=2^{-N}$. Thus $\xi\in R_{J_\xi}$. If
$\delta(\xi)<2^{-N}$, then $|J_\xi|=2^{-N}$.

For \textup{(iii)}, fix $K\in\mathcal G^\theta$ and write $h=|K|$.
For $\xi=z,w$, let $A_\xi$ be the set of pairs in $E_N^\theta$ with
$\zeta_\xi\in K$ and $\delta(\xi)\le h\le|I(z,w)|$.
On $A_\xi$, write $v$ for the other endpoint and $d=|z-w|$.
By \eqref{eq:Hp-pair-center-bound}, $\xi\in Q_5(c_K)$ and
$|\xi-c_K|\le C_0h$. As $1-|c_K|=\kappa h$ and
$h\le|I(z,w)|\le36d$, we get
\[
 |1-\overline{c_K}v| \le 1-|c_K|^2+|c_K-\xi|+d \le (2\kappa+C_0)h+d\le C_1d, \qquad C_1=36(2\kappa+C_0)+1.
\]
It follows that
$\mathbf1_{Q_5(c_K)}(\xi)| (z-w)/(1-\overline{c_K}v)|^p\ge C_1^{-p}$
on $A_\xi$. Integrating for $\xi=z$ and $\xi=w$, and using
\eqref{eq:Hp-general-pair-lambda}, gives
\[
 \sum_{\xi=z,w}\mu(A_\xi) \le C_1^p\lambda_{p,5}^{\mu}(c_K) =\kappa C_1^p\ell_K|K|.
\]
By \textup{(ii)}, on $E_N^\theta$ each of the conditions
$J_\xi\subseteq K\subsetneq I(z,w)$ and $J_\xi=K$ implies
$(z,w)\in A_\xi$. From \eqref{eq:Hp-path-weights},
\[
 \sum_{\substack{I,J\in\mathcal G^\theta\\ J\subseteq K\subsetneq I}} \alpha_{I,J}
 =\sum_{\xi=z,w}\mu\{(z,w)\in E_N^\theta: J_\xi\subseteq K\subsetneq I(z,w)\}.
\]
This sum and $\beta_K$ are each bounded by
$\sum_{\xi=z,w}\mu(A_\xi)$, proving \eqref{eq:Hp-path-capacity}.
\end{proof}

For each $N$ and each grid use the weights in
\eqref{eq:Hp-path-weights}. The numbers $\ell_J$ are the same
for all $N$.

\begin{lemma}\label{lem:Hp-weighted-reduction}
For $0<p<\infty$ and $N\ge1$, take the assignments and weights from
Lemma~\ref{lem:Hp-pair-assignment}. Then every analytic polynomial $f$
satisfies
\begin{equation}
\begin{aligned}
 &\int_{\mathcal N\cup\mathcal S_N}|f(z)-f(w)|^p\,d\mu(z,w)\\
 \lesssim_p&\sum_{\theta\in\{0,1/3\}}\sum_{J\in\mathcal G^\theta}
 \ell_J|J|^{p-1}\int_{R_J^{**}}|f'(u)|^p\,dA(u)\\
 &\qquad+\sum_{\theta\in\{0,1/3\}} \sum_{\substack{I,J\in\mathcal G^\theta\\J\subsetneq I}}
 \alpha_{I,J}|f(c_J)-f(c_I)|^p +2^{-Np}\norm{f'}_\infty^p M.
\end{aligned}
 \label{eq:Hp-weighted-reduction}
\end{equation}
Here $\norm{f'}_\infty=\sup_{\overline\D}|f'|$.
In addition to \eqref{eq:Hp-path-capacity}, the weights satisfy
\begin{equation}
 \sum_{\theta\in\{0,1/3\}} \sum_{\substack{I,J\in\mathcal G^\theta\\J\subsetneq I}}\alpha_{I,J} \le 2M.
 \label{eq:Hp-total-path-weight}
\end{equation}
\end{lemma}

\begin{proof}
Summing \eqref{eq:Hp-near-local} over $J\in\mathcal G^0$
controls the integral on $\mathcal N$ by the first sum in
\eqref{eq:Hp-weighted-reduction}. For $(z,w)\in E_N^\theta$,
write $I=I(z,w)$. Since $J_z,J_w\subseteq I$, inserting
$f(c_{J_z}), f(c_I)$ and $f(c_{J_w})$ gives
\begin{equation}
 |f(z)-f(w)|^p\lesssim_p\sum_{\xi=z,w} \bigl(|f(\xi)-f(c_{J_\xi})|^p+|f(c_{J_\xi})-f(c_I)|^p\bigr).
 \label{eq:Hp-four-difference-bound}
\end{equation}
If $\delta(\xi)\ge2^{-N}$ and $J_\xi=J$, then $\xi\in R_J$ by
Lemma~\ref{lem:Hp-pair-assignment}(ii). Integrating $f'$ on
$[\xi,c_J]\subseteq\Gamma_J^*$, whose length is at most $C_0|J|$ by
\eqref{eq:Hp-pair-center-bound}, and using \eqref{eq:Hp-Whitney-submean}, we get
\begin{equation}
 |f(\xi)-f(c_J)|^p\lesssim_p |J|^{p-2} \int_{R_J^*}|f'(u)|^p\,dA(u).
 \label{eq:Hp-endpoint-local}
\end{equation}
Using the endpoint masses $\beta_J$ in \eqref{eq:Hp-path-weights}
and their bounds in \eqref{eq:Hp-path-capacity}, we get
\[
\begin{aligned}
 &\int_{E_N^\theta}\sum_{\substack{\xi=z,w\\\delta(\xi)\ge2^{-N}}} |f(\xi)-f(c_{J_\xi})|^p\,d\mu(z,w)\\
  \lesssim_p&\sum_{J\in\mathcal G^\theta} \beta_J |J|^{p-2}\int_{R_J^*}|f'(u)|^p\,dA(u) \lesssim_p\sum_{J\in\mathcal G^\theta}
 \ell_J|J|^{p-1}\int_{R_J^{**}}|f'(u)|^p\,dA(u).
\end{aligned}
\]
If $\delta(\xi)<2^{-N}$, the arc $J_\xi$ has length $2^{-N}$.
Since $|\xi-c_{J_\xi}|\le C_0 2^{-N}$ by
\eqref{eq:Hp-pair-center-bound}, integration on $[\xi,c_{J_\xi}]$ gives
\begin{equation}
 |f(\xi)-f(c_{J_\xi})|\le C_0 2^{-N}\norm{f'}_\infty.
 \label{eq:Hp-endpoint-truncation}
\end{equation}
This holds also for $\xi\in\T$, since $f$ is a polynomial.
Summing over the two endpoints and the disjoint sets $E_N^\theta$
bounds their contribution by $2C_0^p2^{-Np}\norm{f'}_\infty^p M$.

The center increments with $J_\xi=I$ vanish.
The definition of the path weights gives the identity
\begin{equation}
\begin{aligned}
 &\int_{E_N^\theta}\sum_{\xi=z,w} |f(c_{J_\xi})-f(c_{I(z,w)})|^p\,d\mu(z,w)\\
 &\qquad=\sum_{\substack{I,J\in\mathcal G^\theta\\J\subsetneq I}} \alpha_{I,J}|f(c_J)-f(c_I)|^p.
\end{aligned}
 \label{eq:Hp-center-increment-identity}
\end{equation}
Moreover, in each grid,
\[
 \sum_{\substack{I,J\in\mathcal G^\theta\\J\subsetneq I}}\alpha_{I,J}
 =\int_{E_N^\theta}\sum_{\xi=z,w} \mathbf1_{\{J_\xi\subsetneq I(z,w)\}}d\mu(z,w) \le2\mu(E_N^\theta).
\]
Summing over the two grids gives \eqref{eq:Hp-total-path-weight}.
Integrating \eqref{eq:Hp-four-difference-bound}, using
\eqref{eq:Hp-endpoint-local}, \eqref{eq:Hp-endpoint-truncation}
and \eqref{eq:Hp-center-increment-identity}, and adding the bound
from \eqref{eq:Hp-near-local} gives \eqref{eq:Hp-weighted-reduction}.
\end{proof}

\subsection{Proof of the local integral criteria}\label{subsec:Hp-local-criteria-proof}

\begin{proof}[Proof of Proposition~\ref{prop:Hp-pair-embedding}]
Let $p>2$, $L<\infty$, and let $f$ be an analytic polynomial.
Fix $N\ge1$ and take the weights from
Lemma~\ref{lem:Hp-weighted-reduction}.
By Lemma~\ref{lem:Hp-window-comparison} and
$Q_0(a)\subseteq Q_{s_0}(a)$, we have $\ell_J\lesssim_p L$.
By \eqref{eq:Hp-Whitney-energy}, the derivative sum in
\eqref{eq:Hp-weighted-reduction} is at most $C_pL\norm{f}_{H^p}^p$.
For the path sum,
\eqref{eq:Hp-path-capacity} gives
$\sum_{J\subseteq K\subsetneq I}\alpha_{I,J}\le C_pL|K|$
at each nonroot arc $K$ in either grid.
Applying Lemmas~\ref{lem:dyadic-paths} and \ref{lem:Hp-variation},
we obtain, for $\theta\in\{0,1/3\}$,
\[
\begin{aligned}
 \sum_{\substack{I,J\in\mathcal G^\theta\\J\subsetneq I}} \alpha_{I,J}|f(c_J)-f(c_I)|^p &\lesssim_p L\int_\T
 V_p(f(c_{J_n(\zeta)}):n\ge0)^p\,dm(\zeta)\\
 &\lesssim_p L\norm{f}_{H^p}^p.
\end{aligned}
\]
Substituting the derivative and path bounds into
\eqref{eq:Hp-weighted-reduction} gives
\[
 \int_{\mathcal N\cup\mathcal S_N}|f(z)-f(w)|^pd\mu \lesssim_p L\norm{f}_{H^p}^p +2^{-Np}\norm{f'}_\infty^p M.
\]
With $f$ fixed, the term $2^{-Np}\norm{f'}_\infty^p M$ tends to zero as
$N\to\infty$. Since $\mathcal S_N\uparrow\mathcal S$ and
$f(z)-f(w)$ vanishes on the diagonal, monotone convergence
gives \eqref{eq:Hp-pair-global}.

For the essential norm estimate, split the arc lengths at $2^{-m}$.
For $m\ge1$, put
\[
 L_m=\sup_{|a|>1-2^{-m}} \frac{\lambda_{p,5}^{\mu}(a)}{1-|a|}, \qquad \rho_m=1-(\kappa-c)2^{-m}.
\]
By Lemma~\ref{lem:Hp-window-comparison} and
$Q_0(a)\subseteq Q_{s_0}(a)$, we have $L_m\lesssim_p L$
and $\lim_{m\to\infty}L_m\lesssim_p L_\partial$.
Since $1-|c_J|=\kappa|J|$, we have $\ell_J\le L_m$
for $|J|<2^{-m}$. For $|J|\ge2^{-m}$,
\eqref{eq:Hp-Whitney-scale} gives
\begin{equation}
 R_J^{**}\subseteq\{|u|\le\rho_m\},\qquad |c_J|\le\rho_m<1.
 \label{eq:Hp-interior-regions}
\end{equation}
We claim that
\begin{equation}
 \int_{\overline\D^2}|f(z)-f(w)|^p\,d\mu(z,w) \le C_pL_m\norm{f}_{H^p}^p +C_{p,m}M\sup_{|u|\le\rho_m}|f'(u)|^p.
 \label{eq:Hp-localized-estimate}
\end{equation}
Take $N>m$ in \eqref{eq:Hp-weighted-reduction} and put
$B_m(f)=\sup_{|u|\le\rho_m}|f'(u)|$.
Since $\ell_J\le L_m$ for $|J|<2^{-m}$,
\eqref{eq:Hp-Whitney-energy} bounds the corresponding terms
in the first sum by $C_pL_m\norm{f}_{H^p}^p$.
For $|J|\ge2^{-m}$, the definition of $\ell_J$ gives
$\ell_J\le2^{p+1}M/(\kappa|J|)^{p+1}$.
By \eqref{eq:Hp-Whitney-scale} and
\eqref{eq:Hp-interior-regions}, we obtain
\[
 \ell_J|J|^{p-1}\int_{R_J^{**}}|f'(u)|^pdA(u) \lesssim_p M B_m(f)^p.
\]
Since there are $2(2^{m+1}-1)$ such arcs in the two grids,
their total contribution is at most $C_{p,m}M B_m(f)^p$.

For the path sum in \eqref{eq:Hp-weighted-reduction},
if $|J|\ge2^{-m}$, then $|c_J|,|c_I|\le\rho_m$ and
$|f(c_J)-f(c_I)|\le2B_m(f)$.
For $|J|<2^{-m}$, take $U_{I,J}$ as in
Corollary~\ref{lem:Hp-truncated-paths} and write
\[
 f(c_J)-f(c_I)=f(c_J)-f(c_{U_{I,J}}) +f(c_{U_{I,J}})-f(c_I).
\]
If $U_{I,J}\ne I$, then $|I|>|U_{I,J}|=2^{-m}$, so
$|c_I|,|c_{U_{I,J}}|\le\rho_m$. Thus
$|f(c_{U_{I,J}})-f(c_I)|\le2B_m(f)$ in either case.
Using $|a+b|^p\le2^{p-1}(|a|^p+|b|^p)$ in the split and
$\sum_{\theta,I,J}\alpha_{I,J}\le2M$ from
\eqref{eq:Hp-total-path-weight}, we bound the contribution
of the increments between centers in $\{|u|\le\rho_m\}$
by $C_pM B_m(f)^p$.
For each $K$ with $|K|<2^{-m}$, \eqref{eq:Hp-path-capacity}
gives
\[
 \sum_{\substack{I,J\in\mathcal G^\theta\\J\subseteq K\subsetneq I}} \alpha_{I,J}\le C_p\ell_K|K|\le C_pL_m|K|.
\]
Applying Corollary~\ref{lem:Hp-truncated-paths} and
Lemma~\ref{lem:Hp-variation}, we obtain
\[
 \sum_{\substack{I,J\in\mathcal G^\theta\\
 J\subsetneq I,\ |J|<2^{-m}}} \alpha_{I,J}|f(c_J)-f(c_{U_{I,J}})|^p \lesssim_p L_m\norm{f}_{H^p}^p
\]
for $\theta\in\{0,1/3\}$.
Substituting these estimates into
\eqref{eq:Hp-weighted-reduction}, we get
\[
\begin{aligned}
 &\int_{\mathcal N\cup\mathcal S_N}|f(z)-f(w)|^p\,d\mu\\
 &\quad\le C_pL_m\norm{f}_{H^p}^p+C_{p,m}M B_m(f)^p +C_p2^{-Np}M\norm{f'}_\infty^p.
\end{aligned}
\]
With $f$ and $m$ fixed, let $N\to\infty$. The truncation term tends to zero,
and monotone convergence gives \eqref{eq:Hp-localized-estimate}.

Let $g=f-f_r$, where $0<r<1$. Since dilation is contractive on
$H^p$, $\norm{g}_{H^p}\le2\norm{f}_{H^p}$. The Hardy space point
evaluation estimate on $|u|\le(1+\rho_m)/2$ and Cauchy's estimates give
$\sup_{|u|\le\rho_m}(|f'(u)|+|f''(u)|)\le C_{p,m}\norm{f}_{H^p}$.
The identity
\[
 g'(u)=\int_r^1\bigl(f'(tu)+tu f''(tu)\bigr)\,dt
\]
yields $B_m(g)\le C_{p,m}(1-r)\norm{f}_{H^p}$.
Applying \eqref{eq:Hp-localized-estimate} to $g$ and taking the
supremum over polynomials with $\norm{f}_{H^p}\le1$, we get
\begin{equation}
\begin{aligned}
 &\sup_{\substack{f\text{ polynomial}\\\norm{f}_{H^p}\le1}}  \int_{\overline\D^2}|(f-f_r)(z)-(f-f_r)(w)|^p\,d\mu(z,w)\\
 &\qquad\le C_p L_m+C_{p,m}(1-r)^p M.
\end{aligned}
 \label{eq:Hp-boundary-master}
\end{equation}
Taking the limit superior as $r\to1^-$ in \eqref{eq:Hp-boundary-master}
for fixed $m$ gives the bound $C_pL_m$. Now let $m\to\infty$ and use
$\lim_{m\to\infty}L_m\lesssim_p L_\partial$ to obtain
\eqref{eq:Hp-pair-boundary}.
\end{proof}

\begin{proof}[Proof of Theorem~\ref{thm:pair-embedding}]
\noindent\emph{Boundedness.}

If $L<\infty$, \eqref{eq:Hp-pair-global}, polynomial density in
$H^p$, and completeness of $L^p(\mu)$ give a unique bounded extension
of $\Delta_\mu$ with $\norm{\Delta_\mu}^p\le C_pL$.
Suppose the extension is bounded. By Lemma~\ref{lem:loc-boundary-marginal}
applied to the restriction of $\mu$ off the diagonal, the two
boundary marginals of this restriction are absolutely continuous
with respect to $m$. If polynomials $f_n$ converge to $f$ in $H^p$,
then $f_n\to f$ locally uniformly in $\D$ and
$\norm{f_n|_{\T}-f^*}_{L^p(m)}=\norm{f_n-f}_{H^p}\to0$.
Pass to a subsequence converging to $f^*$ $m$-almost everywhere
on $\T$. The boundary marginals are absolutely continuous, so
this subsequence converges at the boundary endpoints of
$\mu$-almost every off-diagonal pair. At interior endpoints we
have local uniform convergence. Along a further subsequence,
$\Delta_\mu f_n\to\Delta_\mu f$ $\mu$-almost everywhere by the
$L^p(\mu)$ convergence. The polynomial differences are zero on
the diagonal. Thus
$\Delta_\mu f(z,w)=f^*(z)-f^*(w)$ $\mu$-almost everywhere, where
$f^*=f$ in $\D$ and the difference is taken as zero on the diagonal.

For the reverse norm estimate, assume that $\Delta_\mu$ is bounded
and take $f_a(z)=h^{1-1/p}/(1-\overline az)$, where $h=1-|a|$.
Since $f_a$ is analytic on a neighborhood of $\overline\D$,
its pointwise difference agrees with the extension.
For $p>1$, the estimate
\[
\int_\T|1-\overline a\zeta|^{-p}\,dm(\zeta) \lesssim_p h^{1-p}
\]
yields
\[
M_p:=\sup_{a\in\D}\norm{f_a}_{H^p}<\infty.
\]
Write $B=2+2^{s_0+1}$. For $z\in Q_{s_0}(a)$, $|1-\overline az|\le1-|a|^2+|a||a-z|\le Bh$. Since
\[
 f_a(z)-f_a(w)=\frac{h^{1-1/p}\overline a(z-w)} {(1-\overline az)(1-\overline aw)},
\]
for $|a|\ge1/2$ we have
\[
 \frac{\mathbf1_{Q_{s_0}(a)}(z)}h \left|\frac{z-w}{1-\overline aw}\right|^p \le(2B)^p|f_a(z)-f_a(w)|^p.
\]
Adding the estimate with $z$ and $w$ interchanged and integrating, we get
\begin{equation}
 \frac{\lambda_{p,s_0}^{\mu}(a)}{1-|a|} \le2(2B)^p\norm{\Delta_\mu f_a}_{L^p(\mu)}^p,\qquad |a|\ge1/2.
 \label{eq:Hp-pair-single-kernel-lower}
\end{equation}
By \eqref{eq:Hp-pair-single-kernel-lower} and
$\norm{f_a}_{H^p}\le M_p$, the quotient is at most
$2(2B)^pM_p^p\norm{\Delta_\mu}^p$ for $|a|\ge1/2$.
For $|a|\le1/2$, the three quantities
$|1-\overline az|$, $|1-\overline aw|$, and $1-|a|$ are at least
$1/2$, so
\[
 \frac{\lambda_{p,s_0}^{\mu}(a)}{1-|a|}\le2^{p+2}J_p(\mu) \le2^{p+2}\norm{\Delta_\mu}^p,
\]
where the last inequality follows by testing on $f(z)=z$.
Thus $L\le C_{p,s_0}\norm{\Delta_\mu}^p$, which completes the proof of
\eqref{eq:Hp-pair-operator-norm}.

\medskip
\noindent\emph{Essential norm.}
Since the functions $f_a$ are bounded in $H^p$ and converge
to zero uniformly on compact subsets of $\D$ as $|a|\to1^-$.
Hence, for every compact operator $K:H^p\to L^p(\mu)$,
we have $\norm{Kf_a}_{L^p(\mu)}\to0$ as $|a|\to1^-$.
By \eqref{eq:Hp-pair-single-kernel-lower},
\[
 L_\partial \le2(2B)^p\limsup_{|a|\to1^-} \norm{\Delta_\mu f_a}_{L^p(\mu)}^p \le2(2B)^pM_p^p\norm{\Delta_\mu-K}^p.
\]
Taking the infimum over all compact operators $K$ gives
$L_\partial\le C_{p,s_0}\norm{\Delta_\mu}_e^p$.

For the upper estimate, let $D_rf(z)=f(rz)$, $0<r<1$.
Since $D_r$ is compact on $H^p$, so is $\Delta_\mu D_r$.
By polynomial density and \eqref{eq:Hp-pair-boundary},
we obtain
\begin{equation}
 \norm{\Delta_\mu}_e^p \le \limsup_{r\to1^-}\norm{\Delta_\mu(I-D_r)}^p \le C_pL_\partial.
 \label{eq:Hp-pair-dilation-bound}
\end{equation}
\medskip
\noindent\emph{Compactness.}
If $L_\partial=0$, the quotient
$\lambda_{p,s_0}^{\mu}(a)/(1-|a|)$ is bounded near $\T$.
Since $|1-\overline a\xi|\ge1-|a|$ for $\xi\in\overline\D$,
the quotient is at most $2J_p(\mu)/(1-|a|)^{p+1}$ and hence
is bounded on compact subsets of $\D$. Thus $L<\infty$.
The boundedness criterion and \eqref{eq:Hp-pair-essential-norm}
give a compact extension. The converse follows from the same formula.
\end{proof}

We use the normalized kernels $k_{a,p}$ defined in Section~\ref{sec:intro}.

\begin{corollary}\label{cor:Hp-normalized-kernel-tests}
Let $2<p<\infty$ and let $\mu$ be a finite positive Borel measure
on $\overline\D^2$. The map $\Delta_\mu$ extends boundedly from $H^p$
to $L^p(\mu)$ if and only if $\sup_{a\in\D}\norm{\Delta_\mu k_{a,p}}_{L^p(\mu)}<\infty$.
For the bounded extension,
\begin{equation}
\begin{aligned} \norm{\Delta_\mu}^p &\asymp_p\sup_{a\in\D} \int_{\overline\D^2}
|k_{a,p}(z)-k_{a,p}(w)|^p\,d\mu,\\ \norm{\Delta_\mu}_e^p &\asymp_p\limsup_{|a|\to1^-} \int_{\overline\D^2}
|k_{a,p}(z)-k_{a,p}(w)|^p\,d\mu.
\end{aligned} \label{eq:Hp-normalized-kernel-norms}
\end{equation}
Moreover, $\Delta_\mu$ admits a compact extension if and only if
$\norm{\Delta_\mu k_{a,p}}_{L^p(\mu)}\to0$ as $|a|\to1^-$.
\end{corollary}

\begin{proof}
Set $\tau=2/p\in(0,1)$ and write
\(
K_p=\sup_{a\in\D} \norm{\Delta_\mu k_{a,p}}_{L^p(\mu)}^p.
\)
We first establish the elementary inequality
\begin{equation}
|u^{-\tau}-v^{-\tau}| \gtrsim_p \frac{|u-v|}{|u|^\tau|v|} \label{eq:Hp-power-kernel-difference}
\end{equation}
for $\operatorname{Re}u,\operatorname{Re}v>0$ with $|u/v|\le4$. For $0\le r\le4$ and
$-\pi\le t\le\pi$, the quotient
\(
 \frac{1-r^\tau e^{i\tau t}}{1-re^{it}}
\)
extends continuously to $(r,t)=(1,0)$ with value $\tau>0$.
Since $0<\tau<1$ and $|\tau t|<\pi$, the numerator has
no other zero on the rectangle.
Thus its modulus has a positive minimum on the rectangle, giving
$|1-\xi^\tau|\gtrsim_p|1-\xi|$ for $|\xi|\le4$ and
$-\pi<\arg\xi<\pi$. For $\xi=u/v$, the arguments of $u$ and $v$
lie in $(-\pi/2,\pi/2)$, so
$u^{-\tau}-v^{-\tau}=u^{-\tau}(1-(u/v)^\tau)$.
This proves \eqref{eq:Hp-power-kernel-difference}.

For $|a|\ge1/2$, put $h=1-|a|$. If $z\in Q_0(a)$, then
$|1-\overline az|\le4h$ and $|1-\overline aw|\ge h$.
Applying \eqref{eq:Hp-power-kernel-difference} with $u=1-\overline az$
and $v=1-\overline aw$, we get
\[
 |k_{a,p}(z)-k_{a,p}(w)|\gtrsim_p \frac{(1-|a|^2)^{1/p}|a||z-w|}{|1-\overline az|^{2/p}|1-\overline aw|}
 \gtrsim_p h^{-1/p}\left|\frac{z-w}{1-\overline aw}\right|.
\]
Integrating over $Q_0(a)\times\overline\D$ and applying the
same estimate with $z$ and $w$ interchanged over
$\overline\D\times Q_0(a)$, we obtain
\begin{equation}
 \frac{\lambda_{p,0}^{\mu}(a)}{1-|a|} \lesssim_p\norm{\Delta_\mu k_{a,p}}_{L^p(\mu)}^p \le K_p,\qquad |a|\ge1/2.
 \label{eq:Hp-kernel-window-lower}
\end{equation}
For $|a|\le1/2$, the definition of $\lambda_{p,0}^{\mu}(a)$
gives $\lambda_{p,0}^{\mu}(a)/(1-|a|)\le2^{p+2}J_p(\mu)$.
Take $a_0=1/2$. Since $1/2\le|1-z/2|,|1-w/2|\le3/2$,
applying \eqref{eq:Hp-power-kernel-difference} with
$u=1-z/2$ and $v=1-w/2$ gives
$|k_{a_0,p}(z)-k_{a_0,p}(w)|\gtrsim_p|z-w|$.
Hence
\[
 J_p(\mu)\lesssim_p  \norm{\Delta_\mu k_{a_0,p}}_{L^p(\mu)}^p\le K_p.
\]
Thus $L\lesssim_p K_p$ with $s_0=0$.
If $K_p<\infty$, Theorem~\ref{thm:pair-embedding} gives
a bounded extension with $\norm{\Delta_\mu}^p\lesssim_p K_p$.
Since $\norm{k_{a,p}}_{H^p}=1$, we also have
$K_p\le\norm{\Delta_\mu}^p$.
Consequently,
\[
 \norm{\Delta_\mu}^p\asymp_p K_p.
\]

We next estimate the essential norm of $\Delta_\mu$. Since $k_{a,p}\rightharpoonup0$ in $H^p$ as $|a|\to1^-$,
for every compact operator $A:H^p\to L^p(\mu)$ we have
\[
 \limsup_{|a|\to1^-}\norm{\Delta_\mu k_{a,p}}_{L^p(\mu)}^p \le\norm{\Delta_\mu-A}^p.
\]
Taking the infimum over all such $A$ gives
\[
 \limsup_{|a|\to1^-}\norm{\Delta_\mu k_{a,p}}_{L^p(\mu)}^p \le\norm{\Delta_\mu}_e^p.
\]
On the other hand, by \eqref{eq:Hp-kernel-window-lower}
and \eqref{eq:Hp-pair-essential-norm} with $s_0=0$,
\[
 \norm{\Delta_\mu}_e^p \lesssim_p L_\partial \lesssim_p\limsup_{|a|\to1^-} \norm{\Delta_\mu k_{a,p}}_{L^p(\mu)}^p.
\]
Thus
\[
 \norm{\Delta_\mu}_e^p \asymp_p\limsup_{|a|\to1^-} \norm{\Delta_\mu k_{a,p}}_{L^p(\mu)}^p.
\]
If $\norm{\Delta_\mu k_{a,p}}_{L^p(\mu)}\to0$ as $|a|\to1^-$,
then $K_p<\infty$, since $\mu$ is finite and the kernels
$k_{a,p}$ are uniformly bounded on $\overline\D$ for
$|a|\le\eta<1$.
The compactness criterion follows from the essential
norm estimates.\end{proof}

\begin{remark}
Let $p>2$ and $1/p<\gamma\le1$. The conclusions of
Corollary~\ref{cor:Hp-normalized-kernel-tests} remain valid with
$k_{a,p}$ replaced by
$g_{a,p}^{(\gamma)}=h_{a,\gamma}/\norm{h_{a,\gamma}}_{H^p}$,
where $h_{a,\gamma}(z)=(1-\overline az)^{-\gamma}$,
and with $\asymp_{p,\gamma}$ in \eqref{eq:Hp-normalized-kernel-norms}.
Indeed, with $h=1-|a|$, we have
$\norm{h_{a,\gamma}}_{H^p}\asymp_{p,\gamma}h^{1/p-\gamma}$.
The inequality $|1-\xi^\gamma|\gtrsim_\gamma|1-\xi|$ for
$|\xi|\le4$ and $-\pi<\arg\xi<\pi$ gives
\eqref{eq:Hp-power-kernel-difference} with $\tau$ replaced by $\gamma$.
For $|a|\ge1/2$ and $z\in Q_0(a)$, it follows that
\[
 |g_{a,p}^{(\gamma)}(z)-g_{a,p}^{(\gamma)}(w)| \gtrsim_{p,\gamma} h^{-1/p} \left|\frac{z-w}{1-\overline aw}\right|.
\]
At $a=1/2$, the power difference estimate gives
$|g_{1/2,p}^{(\gamma)}(z)-g_{1/2,p}^{(\gamma)}(w)|
\gtrsim_{p,\gamma}|z-w|$. Integrating the $p$th power bounds
$J_p(\mu)$ by the test at $a=1/2$.
Finally, $\norm{h_{a,\gamma}}_{H^p}^{-1}\asymp_{p,\gamma}
h^{\gamma-1/p}\to0$ as $|a|\to1^-$. Thus $g_{a,p}^{(\gamma)}$
tends to zero uniformly on compact subsets of $\D$ and,
by reflexivity and continuity of point evaluations, weakly in $H^p$.
These estimates give the norm comparisons and the compactness
criterion as in Corollary~\ref{cor:Hp-normalized-kernel-tests}.
The cases $\gamma=1$ and $\gamma=2/p$ give the normalized
Cauchy kernels and $k_{a,p}$, respectively.
\end{remark}

The upper estimate of the normalized kernel tests by the local
integrals holds for every $p>0$.

\begin{lemma}\label{lem:Hp-kernel-window-upper}
Let $0<p<\infty$ and let $\mu$ be a finite positive Borel measure on $\overline\D^2$. Then
\[
\begin{aligned}
 \sup_{a\in\D}\norm{\Delta_\mu k_{a,p}}_{L^p(\mu)}^p &\lesssim_p\sup_{b\in\D}\frac{\lambda_{p,0}^\mu(b)}{1-|b|},\\
 \limsup_{|a|\to1^-}\norm{\Delta_\mu k_{a,p}}_{L^p(\mu)}^p &\lesssim_p\limsup_{|b|\to1^-}\frac{\lambda_{p,0}^\mu(b)}{1-|b|}.
\end{aligned}
\]
\end{lemma}

\begin{proof}
Put $\gamma=2/p$. For $\operatorname{Re}u,\operatorname{Re}v>0$
with $|u|\le|v|$, we have
$u^{-\gamma}-v^{-\gamma}=u^{-\gamma}(1-(u/v)^\gamma)$,
since $\arg u-\arg v\in(-\pi,\pi)$.
For $|\xi|\le1$ and $-\pi<\arg\xi<\pi$, we have
$|1-\xi^\gamma|\lesssim_\gamma|1-\xi|$.
For $|\xi-1|<1/2$, integrate the bounded derivative of
$\xi^\gamma$ along the segment from $1$ to $\xi$. For
$|\xi-1|\ge1/2$, use $|1-\xi^\gamma|\le2\le4|1-\xi|$.
Thus
\[
 |u^{-\gamma}-v^{-\gamma}|\lesssim_p \frac{|u-v|}{|u|^\gamma|v|}.
\]

Fix $a\in\D\setminus\{0\}$ and put $h=1-|a|$ and
$H_j=2^jh$ for $j\ge0$. Let
\[
 E_j=\{(z,w)\in\overline\D^2: H_j\le|1-\overline az|<2H_j,\ 
 |1-\overline az|\le|1-\overline aw|\}.
\]
For $(z,w)\in E_j$, we have
\[
 |k_{a,p}(z)-k_{a,p}(w)|^p \lesssim_p\frac{h}{H_j^2} \left|\frac{z-w}{1-\overline aw}\right|^p.
\]
If $2H_j<1$, take $b_j=(1-2H_j)a/|a|$. Then
$1-|b_j|=2H_j$ and $|a-b_j|=2H_j-h$.
Since $|z-a|\le|1-\overline az|<2H_j$, we have
$|z-b_j|<4H_j=2(1-|b_j|)$, so that $z\in Q_0(b_j)$.
Moreover, since $|1-\overline aw|\ge H_j$,
\[
 |1-\overline{b_j}w| \le|1-\overline aw|+2H_j \le3|1-\overline aw|.
\]
If $2H_j\ge1$, take $b_j=0$. Then
$Q_0(b_j)=\overline\D$ and
$|1-\overline{b_j}w|=1\le2|1-\overline aw|$.
Thus $E_j\subseteq Q_0(b_j)\times\overline\D$ and
$|1-\overline{b_j}w|\le3|1-\overline aw|$ on $E_j$.
Integrating over $E_j$ and the corresponding sets with
$z$ and $w$ interchanged, and using $1-|b_j|\le2H_j$,
we obtain
\begin{equation}
\begin{aligned}
 \norm{\Delta_\mu k_{a,p}}_{L^p(\mu)}^p &\lesssim_p\sum_{j\ge0}\frac{h}{H_j^2} \lambda_{p,0}^\mu(b_j)\\
 &\lesssim_p\sum_{j\ge0}2^{-j} \frac{\lambda_{p,0}^\mu(b_j)}{1-|b_j|}.
\end{aligned}
\label{eq:Hp-kernel-layer-sum}
\end{equation}
Since $\sum_{j\ge0}2^{-j}=2$ and $\Delta_\mu k_{0,p}=0$,
the first estimate follows.

Put $L_0^*=\sup_{b\in\D}\lambda_{p,0}^\mu(b)/(1-|b|)$ and
$L_{0,\partial}=\limsup_{|b|\to1^-}\lambda_{p,0}^\mu(b)/(1-|b|)$.
To prove the second estimate, we may assume that
$L_{0,\partial}<\infty$. Since $\mu$ is finite,
$\lambda_{p,0}^\mu(b)/(1-|b|)$ is bounded on compact
subsets of $\D$, and hence $L_0^*<\infty$.
Fix an integer $m\ge0$. The first $m+1$ centers $b_j$ approach $\T$ as
$|a|\to1^-$, since $1-|b_j|=2^{j+1}(1-|a|)$ for $0\le j\le m$
when $|a|$ is close enough to $1$. The remaining weights sum to
$2^{-m}$, so \eqref{eq:Hp-kernel-layer-sum} gives
\[
 \limsup_{|a|\to1^-}\norm{\Delta_\mu k_{a,p}}_{L^p(\mu)}^p \lesssim_p L_{0,\partial}+2^{-m}L_0^*.
\]
Letting $m\to\infty$ gives the second estimate.
\end{proof}

\section{Counterexamples and proofs of main results} \label{sec:low-pair-measures}

For $0<p<2$, we construct finite blocks of point pairs at
successive dyadic scales. For a block of $N$ generations
with weight one, the $p$th power of the embedding norm is
at least $c_pN^{1-p/2}$, while the local integral tests are
bounded independently of $N$.
At $p=2$, we use radial blocks to construct the unbounded
example in Theorem~\ref{thm:pair-test-failure} and the
bounded but noncompact example in
Theorem~\ref{thm:pair-H2-kernel-failure}.
Throughout this section, we write
$\Delta_\mu f(z,w)=f(z)-f(w)$ for the test functions under
consideration, even when $\Delta_\mu$ has no bounded extension.

\subsection{Dyadic blocks for \texorpdfstring{$0<p<2$}{0 < p < 2}} \label{sec:subcritical-blocks}

Fix one of the dyadic grids $\mathcal G$ from
Section~\ref{sec:super-Hilbert}. For $I\in\mathcal G$, write
$h_I=|I|$, let $\operatorname{gen}(I)$ be its generation, and retain
the notation $\zeta_I,c_I,R_I$ with $\kappa=1/8$. Put
\begin{equation}
 z_I=\left(1-\frac{3h_I}{4}\right)\zeta_I,\qquad w_I=\left(1-\frac{13h_I}{16}\right)\zeta_I.
 \label{eq:subcritical-block-points}
\end{equation}
Since $\delta(z_I)=3h_I/4$ and $\delta(w_I)=13h_I/16$, both points lie in $R_I$.
Moreover,
\begin{equation}
 |z_I-w_I|=\frac{h_I}{16}\le\frac{\delta(z_I)}4.
 \label{eq:subcritical-block-near}
\end{equation}

Given $a>0$, $J\in\mathcal G$, and an integer $N\ge1$,
set
\[
 \mathcal T(J,N)= \{I\in\mathcal G:I\subseteq J,\  0\le\operatorname{gen}(I)-\operatorname{gen}(J)<N\}
\]
and
\[
 \mu_{a,J,N} =a\sum_{I\in\mathcal T(J,N)} h_I\delta_{(z_I,w_I)}.
\]
Since the arcs at each of the $N$ generations of
$\mathcal T(J,N)$ partition $J$, we have
\begin{equation}
 \mu_{a,J,N}(\D^2)=aN|J|.
 \label{eq:subcritical-block-mass}
\end{equation}

\begin{lemma}
\label{lem:subcritical-block-norm}
Let $a>0$, $J\in\mathcal G$, and $N\ge1$ be an integer.
The difference embedding
$\Delta_{\mu_{a,J,N}}:H^p\to L^p(\mu_{a,J,N})$
is bounded for every $0<p<\infty$, and
\[
 \begin{aligned}
 \norm{\Delta_{\mu_{a,J,N}}}^p &\gtrsim_p aN^{1-p/2},&&0<p<2,\\
 \norm{\Delta_{\mu_{a,J,N}}}^p &\lesssim_p a,&&2\le p<\infty.
 \end{aligned}
\]
\end{lemma}

\begin{proof}
The measure $\mu_{a,J,N}$ has finite support in $\D^2$, so boundedness
follows from boundedness of point evaluations on $H^p$ for $p>0$.
Write $\mathcal T=\mathcal T(J,N)$.

For the lower bound, fix $0<p<2$ and choose an
integer $t>1/p$ depending only on $p$. Let
$(\varepsilon_I)_{I\in\mathcal T}$ be independent
Rademacher signs and set
\[
 K_{I,t}(z)=\left(\frac{h_I}{1-\overline{c_I}z}\right)^t, \qquad
 F_\varepsilon=\sum_{I\in\mathcal T}\varepsilon_IK_{I,t}.
\]
By Khintchine's inequality,
\begin{equation}
 \mathbb E\|F_\varepsilon\|_{H^p}^p \lesssim_p\int_\T S(\zeta)^{p/2}\,dm(\zeta),
 \qquad
 S(\zeta)=\sum_{I\in\mathcal T}|K_{I,t}(\zeta)|^2.
 \label{eq:subcritical-Khintchine}
\end{equation}
To bound the square sum $S$, put $h=|J|$ and write
$d(\zeta,J)=\inf_{\eta\in J}d(\zeta,\eta)$, where $d$ is the
normalized circular distance. The bound we need is
\begin{equation}
 S(\zeta)\lesssim_t N\left(\frac{h}{h+d(\zeta,J)}\right)^{2t}, \qquad \zeta\in\T.
 \label{eq:subcritical-square-sum}
\end{equation}
Since $1-|c_I|=h_I/8$ and $|c_I|\ge7/8$, we have
\[
 \begin{aligned}
 |1-\overline{c_I}\zeta|^2 &=(1-|c_I|)^2+|c_I||\zeta-\zeta_I|^2\\
 &\asymp\bigl(h_I+d(\zeta,\zeta_I)\bigr)^2.
 \end{aligned}
\]

First suppose that $d(\zeta,J)\le h$.
For $0\le k<N$, set $h_k=2^{-k}h$. For each integer $\ell\ge0$,
the set $\{\eta\in\T:\ell h_k\le d(\zeta,\eta)<(\ell+1)h_k\}$
is contained in at most two arcs of length $h_k$. Since the midpoints
at this scale are spaced by $h_k$ (and there is only one at the
root scale), at most four satisfy this condition. For each such $I$,
\[
 |K_{I,t}(\zeta)|^2 \lesssim_t \left(\frac{h_k}{h_k+d(\zeta,\zeta_I)}\right)^{2t} \le(1+\ell)^{-2t}.
\]
Since $2t>1$, summing over $\ell$ gives
\[
 \sum_{\substack{I\in\mathcal T\\h_I=h_k}} |K_{I,t}(\zeta)|^2 \lesssim_t\sum_{\ell=0}^\infty(1+\ell)^{-2t}
 \lesssim_t1.
\]
Summing over $0\le k<N$ gives
\[
 S(\zeta)\lesssim_t N \lesssim_t N \left(\frac{h}{h+d(\zeta,J)}\right)^{2t},
\]
since $d(\zeta,J)\le h$.

Now suppose that $d(\zeta,J)>h$.
Since $\zeta_I\in J$ for every $I\in\mathcal T$,
we have $d(\zeta,\zeta_I)\ge d(\zeta,J)$.
There are exactly $2^k$ arcs in $\mathcal T$ of
length $2^{-k}h$ for each $0\le k<N$. Hence
\[
 \begin{aligned}
 S(\zeta)
 &\lesssim_t\sum_{k=0}^{N-1}2^k \left(\frac{2^{-k}h}{d(\zeta,J)}\right)^{2t} =\left(\frac{h}{d(\zeta,J)}\right)^{2t}
 \sum_{k=0}^{N-1}2^{-k(2t-1)}\\
 &\lesssim_t\left(\frac{h}{d(\zeta,J)}\right)^{2t} \lesssim_t N\left(\frac{h}{h+d(\zeta,J)}\right)^{2t}.
 \end{aligned}
\]
This proves \eqref{eq:subcritical-square-sum}.

Since $d(\zeta,J)=0$ on $J$ and the distance to $J$
increases from $0$ to $(1-h)/2$ along each half of
the complementary arc, we have, by $tp>1$,
\[
 \begin{aligned}
 \int_\T\left(\frac{h}{h+d(\zeta,J)}\right)^{tp}dm(\zeta) =h+2\int_0^{(1-h)/2}
 \left(\frac{h}{h+x}\right)^{tp}dx\le\left(1+\frac{2}{tp-1}\right)h.
 \end{aligned}
\]
By \eqref{eq:subcritical-Khintchine},
\eqref{eq:subcritical-square-sum}, and the choice of $t$,
\begin{equation}
 \mathbb E\|F_\varepsilon\|_{H^p}^p \lesssim_p N^{p/2}|J|.
 \label{eq:subcritical-random-kernels}
\end{equation}

We next show that
\begin{equation}
 \mathbb E\|\Delta_{\mu_{a,J,N}}F_\varepsilon\| _{L^p(\mu_{a,J,N})}^p \gtrsim_p aN|J|.
 \label{eq:subcritical-random-differences}
\end{equation}
Fix $I\in\mathcal T$ and put
$U=K_{I,1}(z_I)$ and $V=K_{I,1}(w_I)$.
By \eqref{eq:subcritical-block-points} and the definition
of $c_I$, we have
\[
 U^{-1}=\frac78-\frac{3h_I}{32}, \qquad V^{-1}=\frac{15}{16}-\frac{13h_I}{128}.
\]
Thus $U>V>1$ and
$V^{-1}-U^{-1}=(8-h_I)/128\ge7/128$.
Since $t$ is a positive integer,
\[
 K_{I,t}(z_I)-K_{I,t}(w_I) =U^t-V^t\ge U-V =UV(V^{-1}-U^{-1})\ge\frac7{128}.
\]
By Khintchine's inequality,
\[
 \begin{aligned}
 \mathbb E|F_\varepsilon(z_I)-F_\varepsilon(w_I)|^p
 &\gtrsim_p \left(\sum_{L\in\mathcal T} |K_{L,t}(z_I)-K_{L,t}(w_I)|^2\right)^{p/2}\\
 &\ge|K_{I,t}(z_I)-K_{I,t}(w_I)|^p \gtrsim_p1.
 \end{aligned}
\]
By the definition of $\mu_{a,J,N}$ and
\eqref{eq:subcritical-block-mass},
\[
 \begin{aligned}
 \mathbb E\|\Delta_{\mu_{a,J,N}}F_\varepsilon\|_{L^p(\mu_{a,J,N})}^p
 &=a\sum_{I\in\mathcal T}h_I \mathbb E|F_\varepsilon(z_I)-F_\varepsilon(w_I)|^p\gtrsim_p aN|J|,
 \end{aligned}
\]
which proves \eqref{eq:subcritical-random-differences}.
By \eqref{eq:subcritical-random-kernels} and
\eqref{eq:subcritical-random-differences},
\[
 \begin{aligned}
 aN|J| \lesssim_p \mathbb E\|\Delta_{\mu_{a,J,N}}F_\varepsilon\|
 _{L^p(\mu_{a,J,N})}^p \le \|\Delta_{\mu_{a,J,N}}\|^p
 \mathbb E\|F_\varepsilon\|_{H^p}^p \lesssim_p \|\Delta_{\mu_{a,J,N}}\|^p N^{p/2}|J|.
 \end{aligned}
\]
This gives the lower bound
$\|\Delta_{\mu_{a,J,N}}\|^p\gtrsim_p aN^{1-p/2}$.

For the upper bound, let $2\le p<\infty$ and let
$f$ be an analytic polynomial. Since $z_I\in R_I$ and
$|z_I-w_I|=h_I/16\le\delta(z_I)/4$ by
\eqref{eq:subcritical-block-near}, we have
$[z_I,w_I]\subseteq\Gamma_I^{\mathrm{near}}$.
Integrating $f'$ along this segment and applying
\eqref{eq:Hp-Whitney-submean}, we obtain
\[
 \begin{aligned}
 |f(z_I)-f(w_I)|^p &\le |z_I-w_I|^p\sup_{u\in[z_I,w_I]}|f'(u)|^p\\
 &\lesssim_p h_I^{p-2} \int_{R_I^{**}}|f'(u)|^pdA(u).
 \end{aligned}
\]
By the definition of $\mu_{a,J,N}$ and
\eqref{eq:Hp-Whitney-energy},
\[
 \begin{aligned}
 \|\Delta_{\mu_{a,J,N}}f\|_{L^p(\mu_{a,J,N})}^p &=a\sum_{I\in\mathcal T}h_I|f(z_I)-f(w_I)|^p\\
 &\lesssim_p a\sum_{I\in\mathcal T}h_I^{p-1} \int_{R_I^{**}}|f'(u)|^pdA(u) \lesssim_p a\|f\|_{H^p}^p.
 \end{aligned}
\]
By polynomial density and the boundedness already proved,
$\|\Delta_{\mu_{a,J,N}}\|^p\lesssim_p a$.
\end{proof}

\begin{lemma}\label{lem:subcritical-block-window}
Let $q>0$ and $s\ge0$. For every $a>0$, $J\in\mathcal G$,
and integer $N\ge1$, we have
\begin{equation}
 \sup_{b\in\D} \frac{\lambda_{q,s}^{\mu_{a,J,N}}(b)}{1-|b|} \le C_{q,s}a.
 \label{eq:subcritical-block-window}
\end{equation}
Moreover, for each fixed block $\mu_{a,J,N}$,
\[
 \lim_{|b|\to1^-} \frac{\lambda_{q,s}^{\mu_{a,J,N}}(b)}{1-|b|}=0.
\]
\end{lemma}

\begin{proof} For $b\in\D$, put $h=1-|b|$ and $R=2^{s+1}$. Use the conventions
$\zeta_b=b/|b|$ for $b\ne0$ and $\zeta_0=1$, and let $d$ be the
normalized circular distance. For each dyadic length
$\delta=2^{-n}$, $n\ge0$, put
\[
 \mathcal A_\delta =\{I\in\mathcal T(J,N):h_I=\delta,\
 z_I\in Q_s(b)\ \text{or}\ w_I\in Q_s(b)\}.
\]
With $C_s=4(R+1)/3$, we show that $\mathcal A_\delta=\varnothing$
for $\delta>C_sh$ and that
\begin{equation}
 \sum_{I\in\mathcal A_\delta}h_I\le4(R+1)h.
 \label{eq:subcritical-block-count}
\end{equation}

For $I\in\mathcal A_\delta$, choose
$u\in\{z_I,w_I\}\cap Q_s(b)$. Then
\begin{equation}
 \begin{aligned}
 \frac{3h_I}{4} &\le1-|u|\le h+|u-b|<(R+1)h,\\
 |\zeta_I-\zeta_b| &\le(1-|u|)+|u-b|+h<2(R+1)h.
 \end{aligned}
 \label{eq:subcritical-block-depth}
\end{equation}
In particular, $h_I\le C_sh$ and
\[
 d(\zeta_I,\zeta_b) \le\frac{|\zeta_I-\zeta_b|}{4} <\frac{(R+1)h}{2}.
\]
Thus $\mathcal A_\delta=\varnothing$ for $\delta>C_sh$.
The midpoints lie in a circular interval of length at most
$\min\{1,(R+1)h\}$ and have spacing $\delta$ (except for the single
root midpoint). Hence
\[
 \#\mathcal A_\delta \le2+\frac{(R+1)h}{\delta}.
\]
For $\delta\le C_sh$, we therefore have
\[
 \sum_{I\in\mathcal A_\delta}h_I =\delta\,\#\mathcal A_\delta \le2\delta+(R+1)h\le4(R+1)h,
\]
which proves \eqref{eq:subcritical-block-count}.

For $I\in\mathcal A_\delta$, both denominators in $\lambda_{q,s}^{\mu_{a,J,N}}(b)$ are at least $h$ in modulus
and the numerator has modulus $\delta/16$. Summing at each scale and applying \eqref{eq:subcritical-block-count}, we get
\[
 \begin{aligned}
 \frac{\lambda_{q,s}^{\mu_{a,J,N}}(b)}{h} &\le\frac{2a}{h}
 \sum_{\substack{\delta\text{ dyadic}\\\delta\le C_sh}}
 \left(\frac{\delta}{16h}\right)^q \sum_{I\in\mathcal A_\delta}h_I\\
 &\lesssim_{q,s}a \sum_{\substack{\delta\text{ dyadic}\\\delta\le C_sh}} \left(\frac{\delta}{h}\right)^q,
 \end{aligned}
\]
The dyadic lengths in the last sum are $2^{-j}\delta_0$, $j\ge0$, where $\delta_0$ is the largest dyadic length at most
$\min\{1,C_sh\}$. Since $q>0$,
\[
 \sum_{\substack{\delta\text{ dyadic}\\\delta\le C_sh}}  \left(\frac{\delta}{h}\right)^q
 =\left(\frac{\delta_0}{h}\right)^q \sum_{j=0}^{\infty}2^{-jq} \le\frac{C_s^q}{1-2^{-q}}.
\]
This proves \eqref{eq:subcritical-block-window}.

For a fixed block, every endpoint $u\in\{z_I,w_I\}$, $I\in\mathcal T(J,N)$, satisfies $1-|u|\ge3|J|/(4\cdot2^{N-1})$. By
\eqref{eq:subcritical-block-depth}, the window $Q_s(b)$ contains no endpoint when $1-|b|<3|J|/(4(R+1)2^{N-1})$. Thus
$\lambda_{q,s}^{\mu_{a,J,N}}(b)=0$ for all such $b$.
\end{proof}

For a finite positive Borel measure $\mu$ on $\D^2$ and $q>0$, define the sum of the two pseudohyperbolically
weighted marginals by
\begin{equation}
 \nu_q(E)=\int_{\D^2} \left|\frac{z-w}{1-\overline w z}\right|^q \bigl(\mathbf1_E(z)+\mathbf1_E(w)\bigr)\,d\mu(z,w),
 \qquad E\subseteq\D\text{ Borel}.
 \label{eq:subcritical-joint-marginal}
\end{equation}

\begin{proposition}
\label{prop:subcritical-single-measure} There exists a finite positive Borel measure $\mu$ on
$\D^2$ concentrated on pairs satisfying $|z-w|\le(1-|z|)/4$ with the following properties.
\begin{enumerate}
\item[(i)] For every $q>0$ and $s\ge0$,
\begin{equation}
 \sup_{b\in\D} \frac{\lambda_{q,s}^{\mu}(b)}{1-|b|}<\infty, \qquad
 \lim_{|b|\to1^-} \frac{\lambda_{q,s}^{\mu}(b)}{1-|b|}=0.
 \label{eq:subcritical-single-tests}
\end{equation}

\item[(ii)] For every $q>0$,
\[
 \sup_{a\in\D}\norm{\Delta_\mu k_{a,q}}_{L^q(\mu)} <\infty, \qquad
 \lim_{|a|\to1^-} \norm{\Delta_\mu k_{a,q}}_{L^q(\mu)}=0.
\]

\item[(iii)] For $0<p<\infty$, the difference map on analytic polynomials extends to a bounded linear map
$\Delta_\mu:H^p\to L^p(\mu)$ if and only if $p\ge2$, in which case the extension is compact.

\item[(iv)] For every $q>0$, the measure $\nu_q$ defined by \eqref{eq:subcritical-joint-marginal} is not a
Hardy--Carleson measure.
\end{enumerate}
\end{proposition}

\begin{proof} For $j\ge1$, set $a_j=2^{-j}$ and $N_j=2^{j^2}$, and choose $J_j\in\mathcal G$ with $|J_j|=N_j^{-1}$. Put
$\mu_j=\mu_{a_j,J_j,N_j}$ and $\mu=\sum_{j\ge1}\mu_j$. These choices are independent of $p,q$ and $s$.
By \eqref{eq:subcritical-block-mass},
\[
 \mu(\D^2) =\sum_{j\ge1}a_jN_j|J_j| =\sum_{j\ge1}2^{-j}=1.
\]
Moreover, by \eqref{eq:subcritical-block-points}, each pair $(z_I,w_I)$ in the blocks satisfies
$|z_I-w_I|=(1-|z_I|)/12\le(1-|z_I|)/4$.

For \textup{(i)}, fix $q>0$ and $s\ge0$. The quotients $\lambda_{q,s}^{\mu_j}(b)/(1-|b|)$ sum to
$\lambda_{q,s}^{\mu}(b)/(1-|b|)$. By \eqref{eq:subcritical-block-window}, each term is at most
$C_{q,s}2^{-j}$ uniformly in $b$, so the sum is bounded by $C_{q,s}$.
For $L\ge1$, the same estimate gives
\[
 \frac{\lambda_{q,s}^{\mu}(b)}{1-|b|} \le\sum_{j=1}^{L}\frac{\lambda_{q,s}^{\mu_j}(b)}{1-|b|}
 +C_{q,s}2^{-L}.
\]
By Lemma~\ref{lem:subcritical-block-window}, the finite sum tends
to zero as $|b|\to1^-$. Taking the limit superior as $|b|\to1^-$
and then letting $L\to\infty$ proves \textup{(i)}.

Applying Lemma~\ref{lem:Hp-kernel-window-upper} to
\eqref{eq:subcritical-single-tests} with $s=0$ gives \textup{(ii)}.

For \textup{(iii)}, suppose first that $0<p<2$. Since $\Delta_{\mu_j}$ is bounded on $H^p$ and the
analytic polynomials are dense in $H^p$, its norm can be computed on the polynomial unit ball.
By $\mu\ge\mu_j$ and Lemma~\ref{lem:subcritical-block-norm},
\[
 \begin{aligned}
 &\sup_{\substack{P\text{ polynomial}\\
 \norm{P}_{H^p}\le1}} \int_{\D^2}|P(z)-P(w)|^p\,d\mu(z,w)\\
 &\qquad\ge\norm{\Delta_{\mu_j}}^p \gtrsim_p a_jN_j^{1-p/2} =2^{j^2(1-p/2)-j}.
 \end{aligned}
\]
Since $1-p/2>0$, the right side tends to infinity as $j\to\infty$. Thus $\Delta_\mu$ has no bounded extension from $H^p$ to $L^p(\mu)$.

Now let $2\le p<\infty$. By Lemma~\ref{lem:subcritical-block-norm}, for every
$f\in H^p$,
\[
 \begin{aligned}
 \norm{\Delta_\mu f}_{L^p(\mu)}^p =\sum_{j\ge1}\norm{\Delta_{\mu_j}f}_{L^p(\mu_j)}^p\lesssim_p\sum_{j\ge1}a_j\norm{f}_{H^p}^p
 =\norm{f}_{H^p}^p.
 \end{aligned}
\]
To prove compactness of this bounded embedding, for each integer
$L\ge1$ put
\[
 F_L=\bigcup_{j=1}^{L}\operatorname{supp}\mu_j,  \qquad P_Lv=\mathbf1_{F_L}v,\quad v\in L^p(\mu).
\]
Since $F_L$ is finite, $P_L\Delta_\mu$ has finite rank.
As $\mu_j(F_L^c)=0$ for $1\le j\le L$ (regardless of overlap of the
block supports), we have
\[
 \begin{aligned}
 \norm{(I-P_L)\Delta_\mu f}_{L^p(\mu)}^p  &=\int_{F_L^c}|f(z)-f(w)|^p\,d\mu(z,w)\\
 &\le\sum_{j>L} \norm{\Delta_{\mu_j}f}_{L^p(\mu_j)}^p\lesssim_p2^{-L}\norm{f}_{H^p}^p.
 \end{aligned}
\]
Consequently, $\norm{\Delta_\mu-P_L\Delta_\mu}^p \lesssim_p2^{-L}$, and $\Delta_\mu$ is compact.

Finally, fix $q>0$. By \eqref{eq:subcritical-block-points},
\[
 \rho(z_I,w_I) =\frac{|z_I-w_I|}{|1-\overline{w_I}z_I|} =\frac1{25-39h_I/4}\ge\frac1{25}.
\]
For each $I\in\mathcal T(J_j,N_j)$, we have $\zeta_I\in J_j$ and
\[
 1-|z_I|=\frac{3h_I}{4}\le|J_j|,  \qquad   1-|w_I|=\frac{13h_I}{16}\le|J_j|.
\]
Thus both $z_I$ and $w_I$ belong to $S(J_j)$. Keeping only the
measure $\mu_j$ in \eqref{eq:subcritical-joint-marginal} and using
\eqref{eq:subcritical-block-mass}, we obtain
\[
 \begin{aligned}
 \frac{\nu_q(S(J_j))}{|J_j|} &\ge\frac{2a_j}{|J_j|} \sum_{I\in\mathcal T(J_j,N_j)} h_I\rho(z_I,w_I)^q\\
 &\ge2\cdot25^{-q}a_jN_j =2\cdot25^{-q}2^{j^2-j} \longrightarrow\infty
  \end{aligned}
\]
as $j\to\infty$. Hence $\nu_q$ is not a Hardy--Carleson measure, proving \textup{(iv)}.
\end{proof}

\subsection{Radial blocks on \texorpdfstring{$H^2$}{H2}} \label{subsec:pair-H2-endpoint}

At $p=2$, Lemma~\ref{lem:subcritical-block-norm} gives a uniform upper bound for the dyadic blocks with $a=1$. We construct radial
blocks with arbitrarily large $H^2$ embedding norms but with $\sup_{u\in\D}\norm{\Delta_\nu k_{u,2}}_{L^2(\nu)}^2\le2$, using a
lower bound for the $2$-variation of partial sums of orthonormal systems.

For a finite sequence $x=(x_i)_{i=0}^N$, put
\[
 V_N(x)^2  =\max_{0=i_0<\cdots<i_L=N} \sum_{\ell=1}^L|x_{i_\ell}-x_{i_{\ell-1}}|^2.
\]
Adding either missing endpoint $0$ or $N$ to a partition can only increase the sum, so this agrees with the $2$-variation in
Section~\ref{sec:super-Hilbert}. By Minkowski's inequality,
$V_N(x+y)\le V_N(x)+V_N(y)$. Moreover, since each $x_i$ occurs in at most two successive differences,
\begin{equation}
 V_N(x)^2\le4\sum_{i=0}^N|x_i|^2. \label{eq:radial-variation-bound}
\end{equation}

\begin{lemma}
\label{lem:H2-radial-blocks}
For every $R>0$, there exists an integer $N=N(R)\ge1$ with the following property. Given an arc $E\subseteq\T$
of positive length and $0<\delta<1/2$, there exist positive integers $s_0<\cdots<s_N$ with $2^{-s_0}<\delta$
and a Borel measurable choice of partitions
\[
 0=i_0(\zeta)<\cdots<i_{L(\zeta)}(\zeta)=N, \qquad \zeta\in E.
\]
Set $r_s=1-2^{-s}$ and define a positive Borel measure $\nu$ on $\D^2$ by
\begin{equation}
 \nu(B)=\int_E\sum_{\ell=1}^{L(\zeta)}  \mathbf1_B\bigl( r_{s_{i_{\ell-1}(\zeta)}}\zeta,\,  r_{s_{i_\ell(\zeta)}}\zeta
 \bigr)\,dm(\zeta), \label{eq:H2-radial-block-measure}
\end{equation}
for every Borel set $B\subseteq\D^2$. Then $\nu(\D^2)\le N|E|$,
$\Delta_\nu:H^2\to L^2(\nu)$ is compact, and there exists an analytic polynomial $f$ such that
\begin{equation}
 \norm{f}_{H^2}=1,\qquad \norm{\Delta_\nu f}_{L^2(\nu)}^2>R. \label{eq:H2-radial-block-bounds}
\end{equation}
\end{lemma}

\begin{proof} We first construct an analytic polynomial $f$ with $\norm{f}_{H^2}=1$ and integers $s_0<\cdots<s_N$ with
$2^{-s_0}<\delta$ such that
\begin{equation}
 \int_E V_N\bigl(f(r_{s_i}\zeta):0\le i\le N\bigr)^2 dm(\zeta)>R.
 \label{eq:H2-block-radial-variation}
\end{equation}
We then define $\nu$ by choosing a maximizing partition at each $\zeta\in E$.

For strictly increasing positive integers $d_1<\cdots<d_N$, the functions
$\phi_j(\zeta)=\sqrt2\operatorname{Re}(\zeta^{d_j})$ form a real orthonormal system in $L^2(m)$ with
$\norm{\phi_j}_\infty\le\sqrt2$.
By \cite[Theorem~6]{LewkoLewko2012}, for all sufficiently large $N$,
there are coefficients $c_j$ with $\sum_{j=1}^N|c_j|^2=1$ for which
the squared $L^2(m)$ norm of the $2$-variation of the partial sums of
$\sum_{j=1}^N c_j\phi_j$ is at least $c'\log\log N$.
The coefficients can be taken real: for real sequences $x,y$,
$V_N(x+iy)^2\le V_N(x)^2+V_N(y)^2$. If each nonzero part
of $(c_j)$ failed the lower bound after normalization, their squared
variation integrals would sum to less than
$c'\log\log N\sum_{j=1}^N|c_j|^2$. Thus a real coefficient vector
satisfies the bound. Since $\phi_j=\sqrt2\operatorname{Re}(\zeta^{d_j})$
and $V_N(\operatorname{Re}x)\le V_N(x)$, there are real coefficients
$a_j$ with $\sum_{j=1}^N|a_j|^2=1$ such that
\begin{equation}
 \int_\T V_N\left( \sum_{j=1}^i a_j\zeta^{d_j}:0\le i\le N  \right)^2\,dm(\zeta)\ge c\log\log N,
 \label{eq:H2-deterministic-variation}
\end{equation}
where $c>0$ and the threshold for $N$ depend only on the uniform bound $\sqrt2$ for the functions $\phi_j$.

Put $c_0=4/\pi^2$ and choose $N=N(R)$ above the threshold in
\eqref{eq:H2-deterministic-variation}, with
$(c_0c/2)\log\log N>R+1$. We fix the exponents after choosing $N$. Take $0<\eta<1/2$ with
$16\eta^2(N+1)<1$ and an integer $A>4\log(1/\eta)/\eta$. Set $d_j=A^{j-1}$, $1\le j\le N$, and choose
$a_1,\ldots,a_N$ satisfying \eqref{eq:H2-deterministic-variation}.
Set
\[
 S_i(\zeta)=\sum_{j=1}^i a_j\zeta^{d_j}, \qquad G(\zeta)=V_N(S_i(\zeta):0\le i\le N)^2.
\]
Then $G$ is continuous on $\T$ and $\int_\T G\,dm\ge c\log\log N$.

Write $\zeta_E$ for the midpoint of $E$, with $\zeta_E=1$ if $E=\T$. Set $M=\lceil|E|^{-1}\rceil$
and define
\[
 F(z)=M^{-1/2}\sum_{k=0}^{M-1}  (\overline{\zeta_E}z)^k.
\]
We have
\begin{equation}
 \norm{F}_{H^2}=1,\qquad  \int_E|F|^2 dm\ge c_0.
 \label{eq:H2-block-envelope}
\end{equation}
The norm identity follows from orthogonality of the monomials. On the concentric subarc $E_0$ of length $1/M$
(contained in $E$ up to endpoints), write $\zeta=\zeta_Ee^{it}$ with
$|t|\le\pi/M$. The geometric-sum formula gives
\[
 |F(\zeta)| =\frac{|\sin(Mt/2)|}{\sqrt M|\sin(t/2)|} \ge\frac{2\sqrt M}{\pi},
\]
where the quotient is understood by continuity at
$t=0$. Hence $\int_E|F|^2\,dm\ge4M|E_0|/\pi^2=c_0$.

By continuity of the polynomial $F$ on $\overline\D$, we may choose an integer $s_0\ge1$ such that $2^{-s_0}<\delta$
and
\[
 \sup_{r_{s_0}\le r\le1} \norm{F(r\cdot)-F}_2\le\eta.
\]
Take an integer $K$ large enough that $r_{s_0}^K<\eta$, $K(A-1)\ge M$, and
$\eta/K<2^{-s_0}$. By Tonelli's theorem and rotation invariance of $m$,
\[
 \begin{aligned}
 &\int_\T\int_E|F(\zeta)|^2G(\omega\zeta^K) \,dm(\zeta)dm(\omega)\\
 &\qquad=\int_E|F|^2\,dm\int_\T Gdm \ge c_0c\log\log N.
 \end{aligned}
\]
Consequently, there exists $\omega_0\in\T$ such that
\begin{equation}
 \int_E|F(\zeta)|^2G(\omega_0\zeta^K)dm(\zeta) \ge c_0c\log\log N.
 \label{eq:H2-high-frequency-transfer}
\end{equation}
Put $b_j=a_j\omega_0^{d_j}$ and define
\[
 f(z)=F(z)\sum_{j=1}^N b_jz^{Kd_j}.
\]
Since $\deg F=M-1$ and $K(d_{j+1}-d_j)\ge M$, the polynomials $Fz^{Kd_j}$ have pairwise disjoint Fourier supports.
Thus, by orthogonality,
\[
 \norm{f}_{H^2}^2  =\sum_{j=1}^N|b_j|^2\norm{F}_{H^2}^2=1.
\]
For $0\le i\le N$, put $Y_i(\zeta)=F(\zeta)S_i(\omega_0\zeta^K)$.
Since
\[
 V_N(Y_i(\zeta):0\le i\le N)^2 =|F(\zeta)|^2G(\omega_0\zeta^K),
\]
it follows from \eqref{eq:H2-high-frequency-transfer}
that
\begin{equation}
 \int_E V_N(Y_i:0\le i\le N)^2dm \ge c_0c\log\log N.
 \label{eq:H2-localized-variation}
\end{equation}

To approximate $Y_i$ by $f(r_{s_i}\cdot)$ in $L^2(m)$, for $1\le i\le N$ set
$s_i=\lceil\log_2(Kd_i/\eta)\rceil$. Then
\[
 \frac{\eta}{2Kd_i}<2^{-s_i}  \le\frac{\eta}{Kd_i}.
\]
Since $d_{i+1}=Ad_i$ with $A\ge2$, we have $s_{i+1}\ge s_i+1$. Moreover, $d_1=1$ gives
$2^{-s_1}\le\eta/K<2^{-s_0}$. Thus $s_0<\cdots<s_N$.

We claim that
\begin{equation}
 |r_{s_i}^{Kd_j}-\mathbf1_{\{j\le i\}}| \le\eta,\qquad
 0\le i\le N,\quad 1\le j\le N.
 \label{eq:H2-block-sample-approximation}
\end{equation}
If $1\le j\le i\le N$, Bernoulli's inequality gives
\[
 1-r_{s_i}^{Kd_j} \le Kd_j2^{-s_i}\le\eta.
\]
If $1\le i<j\le N$, then
\[
 Kd_j2^{-s_i} \ge Kd_{i+1}2^{-s_i} >\frac{\eta A}{2}>\log(1/\eta).
\]
Hence $r_{s_i}^{Kd_j}\le e^{-Kd_j2^{-s_i}}<\eta$. For $i=0$, we have
$r_{s_0}^{Kd_j}\le r_{s_0}^K<\eta$. This proves \eqref{eq:H2-block-sample-approximation}.

Set $X_i(\zeta)=f(r_{s_i}\zeta)$ and $e_i=X_i-Y_i$.
We have
\begin{equation}
 \norm{e_i}_2^2\le4\eta^2,\qquad 0\le i\le N.  \label{eq:H2-block-error}
\end{equation}
Indeed,
\[
 \begin{aligned}
 e_i(\zeta)=\sum_{j=1}^N b_j\zeta^{Kd_j} \bigl(r_{s_i}^{Kd_j}F(r_{s_i}\zeta) -\mathbf1_{\{j\le i\}}F(\zeta)\bigr).
 \end{aligned}
\]
Since $r_{s_i}\ge r_{s_0}$ and $\norm{F}_2=1$, the choice of $s_0$ and
\eqref{eq:H2-block-sample-approximation} give
\[
 \begin{aligned}
 &\norm{r_{s_i}^{Kd_j}F(r_{s_i}\cdot)  -\mathbf1_{\{j\le i\}}F}_2 \le r_{s_i}^{Kd_j}
 \norm{F(r_{s_i}\cdot)-F}_2 +|r_{s_i}^{Kd_j}-\mathbf1_{\{j\le i\}}| \le2\eta.
 \end{aligned}
\]
Each term in the expansion of $e_i$ has Fourier support in $[Kd_j,Kd_j+M-1]\cap\mathbb Z$. These sets are disjoint,
so $\sum_{j=1}^N|b_j|^2=1$ gives $\norm{e_i}_2^2\le4\eta^2$, proving
\eqref{eq:H2-block-error}.

Write $X=(X_i)_{i=0}^N$, $Y=(Y_i)_{i=0}^N$, and $e=(e_i)_{i=0}^N$. The triangle inequality
$V_N(Y)\le V_N(X)+V_N(e)$ gives $V_N(X)^2\ge\frac12V_N(Y)^2-V_N(e)^2$.
By \eqref{eq:radial-variation-bound}, \eqref{eq:H2-localized-variation}, and
\eqref{eq:H2-block-error},
\[
 \begin{aligned}
 \int_E V_N(X)^2dm &\ge\frac12\int_E V_N(Y)^2dm -4\sum_{i=0}^N\int_E|e_i|^2dm\\
 &\ge\frac{c_0c}{2}\log\log N-16\eta^2(N+1) >R.
 \end{aligned}
\]
This proves \eqref{eq:H2-block-radial-variation}.

List the $Q=2^{N-1}$ partitions in a fixed order $\mathcal P_1,\ldots,\mathcal P_Q$, where
\[
 \mathcal P_k=(0=i_0^{(k)}<\cdots<i_{L_k}^{(k)}=N).
\]
For each $k$, set
\[
 H_k(\zeta)=\sum_{\ell=1}^{L_k} |X_{i_\ell^{(k)}}(\zeta) -X_{i_{\ell-1}^{(k)}}(\zeta)|^2.
\]
Each $H_k$ is continuous on $\T$, and $V_N(X(\zeta))^2=\max_{1\le k\le Q}H_k(\zeta)$.
Choosing the first maximizer at each $\zeta\in E$ gives the sets
\[
 E_k=E\cap\bigcap_{j<k}\{H_k>H_j\} \cap\bigcap_{j>k}\{H_k\ge H_j\}.
\]
Thus the sets $E_k$ are Borel and partition $E$.

The measure in \eqref{eq:H2-radial-block-measure} is therefore given by
\[
 \nu(B)=\sum_{k=1}^Q\sum_{\ell=1}^{L_k}  \int_{E_k}\mathbf1_B\bigl( r_{s_{i_{\ell-1}^{(k)}}}\zeta,\,
 r_{s_{i_\ell^{(k)}}}\zeta \bigr)dm(\zeta)
\]
for every Borel set $B\subseteq\D^2$. Each term is the pushforward of $m|_{E_k}$ under
a continuous map from $\T$ to $\D^2$. Hence $\nu$ is a positive Borel measure with
$\nu(\D^2)=\int_E L(\zeta)\,dm(\zeta)\le N|E|$. The partition at each $\zeta\in E$ attains $V_N(X(\zeta))$,
so \eqref{eq:H2-block-radial-variation} gives
\[
 \begin{aligned}
 \norm{\Delta_\nu f}_{L^2(\nu)}^2  &=\int_E\sum_{\ell=1}^{L(\zeta)}
 |X_{i_\ell(\zeta)}(\zeta) -X_{i_{\ell-1}(\zeta)}(\zeta)|^2\,dm(\zeta)\\
 &=\int_E V_N(X)^2\,dm>R.
 \end{aligned}
\]
This proves \eqref{eq:H2-radial-block-bounds}.

Put $r_*=r_{s_N}<1$. Since $|z|,|w|\le r_*$ on the support of $\nu$, the point evaluation estimate on $H^2$ gives
$\norm{\Delta_\nu}\le2\nu(\D^2)^{1/2}(1-r_*^2)^{-1/2}$. For the Taylor projections
$P_mf(z)=\sum_{k=0}^m\widehat f(k)z^k$,  Cauchy--Schwarz on the Taylor tail gives
\[
 \sup_{|z|\le r_*}|f(z)-P_mf(z)| \le\frac{r_*^{m+1}}{\sqrt{1-r_*^2}}\norm{f}_{H^2}.
\]
Applying this bound at both endpoints yields
\[
 \norm{\Delta_\nu-\Delta_\nu P_m} \le\frac{2\nu(\D^2)^{1/2}r_*^{m+1}} {\sqrt{1-r_*^2}}\longrightarrow0 \qquad(m\to\infty).
\]
Since each $\Delta_\nu P_m$ has finite rank,
$\Delta_\nu$ is compact.
\end{proof}

\begin{lemma}
\label{lem:H2-radial-kernel-bound} Let $\nu$ be given by \eqref{eq:H2-radial-block-measure}, with
strictly increasing radii and a Borel measurable choice of partitions of $\{0,\ldots,N\}$. Then
\begin{equation}
 \sup_{u\in\D} \norm{\Delta_\nu k_{u,2}}_{L^2(\nu)}^2\le2.
 \label{eq:H2-radial-kernel-bound}
\end{equation}
\end{lemma}

\begin{proof}
Fix $u\in\D$ and write $k_u=k_{u,2}$. By \eqref{eq:H2-radial-block-measure}, we have
\[
 \norm{\Delta_\nu k_u}_{L^2(\nu)}^2  =\int_E\sum_{\ell=1}^{L(\zeta)} |k_u(r_{s_{i_\ell}}\zeta)
 -k_u(r_{s_{i_{\ell-1}}}\zeta)|^2 dm(\zeta),
\]
where $i_\ell=i_\ell(\zeta)$. Since the radial intervals $[r_{s_{i_{\ell-1}}},r_{s_{i_\ell}}]$ have disjoint
interiors, we obtain
\[
 \begin{aligned}
 \sum_{\ell=1}^{L(\zeta)} |k_u(r_{s_{i_\ell}}\zeta) -k_u(r_{s_{i_{\ell-1}}}\zeta)|^2
 &\le \left(\sum_{\ell=1}^{L(\zeta)} \int_{r_{s_{i_{\ell-1}}}}^{r_{s_{i_\ell}}} |\partial_r k_u(r\zeta)|\,dr\right)^2\\
 &\le \left(\int_0^1|\partial_r k_u(r\zeta)|\,dr\right)^2.
 \end{aligned}
\]
Integrating over $E$ and applying Minkowski's integral
inequality in $L^2(m)$, we get
\[
 \norm{\Delta_\nu k_u}_{L^2(\nu)} \le\int_0^1\norm{\partial_r k_u(r\cdot)}_2dr.
\]
Write $t=|u|$. Differentiation gives
\[
 \partial_r k_u(r\zeta)  =\frac{\sqrt{1-t^2}\,\overline u\zeta} {(1-\overline ur\zeta)^2}.
\]
By Parseval's identity and rotation invariance of $m$,
\[
 \begin{aligned}
 \norm{\partial_r k_u(r\cdot)}_2^2  =t^2(1-t^2)\int_\T \frac{dm(\zeta)}{|1-tr\zeta|^4}=\frac{t^2(1-t^2)(1+t^2r^2)}
 {(1-t^2r^2)^3}.
 \end{aligned}
\]
Using $1+t^2r^2\le2$ and the antiderivative $r/\sqrt{1-t^2r^2}$ of $(1-t^2r^2)^{-3/2}$, we obtain
\[
 \begin{aligned}
 \norm{\Delta_\nu k_u}_{L^2(\nu)} \le\sqrt2\,t\sqrt{1-t^2} \int_0^1(1-t^2r^2)^{-3/2}\,dr=\sqrt2\,t\le\sqrt2.
 \end{aligned}
\]
Taking the supremum over $u\in\D$ proves \eqref{eq:H2-radial-kernel-bound}.
\end{proof}

\begin{proof}[Proof of Theorem~\ref{thm:pair-test-failure}] Proposition~\ref{prop:subcritical-single-measure}
covers the range $0<p<2$. It remains to consider $p=2$.

We first construct a finite positive measure $\mu$ for which $\Delta_\mu$ has no bounded extension from $H^2$ to $L^2(\mu)$.
For each integer $j\ge1$, set $N_j=N(4^j)$ and choose an arc $E_j\subseteq\T$ of positive length such that
$N_j|E_j|\le2^{-j}$. By
Lemma~\ref{lem:H2-radial-blocks} with $R=4^j$ and $\delta=1/4$, there exist a measure $\nu_j$ and an
analytic polynomial $f_j$ satisfying
\[
 \nu_j(\D^2)\le2^{-j},\qquad \norm{f_j}_{H^2}=1,\qquad \norm{\Delta_{\nu_j}f_j}_{L^2(\nu_j)}^2>4^j.
\]
Put
\begin{equation}
 \mu=\sum_{j\ge1}2^{-j}\nu_j. \label{eq:H2-unbounded-measure}
\end{equation}
Then $\mu(\D^2)\le\sum_{j\ge1}4^{-j}<\infty$. Since $\mu\ge2^{-j}\nu_j$, we have
\[
 \int_{\D^2}|f_j(z)-f_j(w)|^2 d\mu(z,w)  \ge2^{-j}\norm{\Delta_{\nu_j}f_j}_{L^2(\nu_j)}^2
 >2^j.
\]
Since $\norm{f_j}_{H^2}=1$, it follows that $\Delta_\mu$ has no bounded extension from $H^2$ to $L^2(\mu)$.

We next show that the normalized kernel tests satisfy
\begin{equation}
 \sup_{a\in\D}\norm{\Delta_\mu k_a}_{L^2(\mu)}^2\le2, \qquad \lim_{|a|\to1^-}\norm{\Delta_\mu k_a}_{L^2(\mu)}=0,
 \label{eq:H2-unbounded-kernel-tests}
\end{equation}
where $k_a=k_{a,2}$.
By \eqref{eq:H2-unbounded-measure} and \eqref{eq:H2-radial-kernel-bound},
\[
 \norm{\Delta_\mu k_a}_{L^2(\mu)}^2  =\sum_{j\ge1}2^{-j} \norm{\Delta_{\nu_j}k_a}_{L^2(\nu_j)}^2
 \le2,\qquad a\in\D.
\]
To prove the limit in \eqref{eq:H2-unbounded-kernel-tests}, for each integer $L\ge1$, put
$\mu_L=\sum_{j=1}^L2^{-j}\nu_j$. Since $\mu_L$ has compact support in $\D^2$ and,
for every $0<R_0<1$,
\begin{equation}
 \sup_{|z|\le R_0}|k_a(z)|  \le\frac{\sqrt{1-|a|^2}}{1-R_0} \to0\qquad(|a|\to1^-),
 \label{eq:H2-kernel-local-null}
\end{equation}
we have $\norm{\Delta_{\mu_L}k_a}_{L^2(\mu_L)}\to0$
as $|a|\to1^-$. By \eqref{eq:H2-radial-kernel-bound},
\[
 \norm{\Delta_\mu k_a}_{L^2(\mu)}^2 \le\norm{\Delta_{\mu_L}k_a}_{L^2(\mu_L)}^2+2^{1-L}.
\]
Taking the limit superior as $|a|\to1^-$ and then letting $L\to\infty$, we obtain
\eqref{eq:H2-unbounded-kernel-tests}.

We now show that, for each $s\ge0$,
\begin{equation}
 \sup_{a\in\D}  \frac{\lambda_{2,s}^{\mu}(a)}{1-|a|}<\infty, \qquad
 \lim_{|a|\to1^-} \frac{\lambda_{2,s}^{\mu}(a)}{1-|a|}=0.
 \label{eq:H2-unbounded-window-tests}
\end{equation}
Fix $s\ge0$ and write $h=1-|a|$ and $R_s=2^{s+1}$. For $z\in Q_s(a)$, we have
\[
 |1-\overline az| \le1-|a|^2+|a||z-a|\le(2+R_s)h.
\]
The identity
\[
 k_a(z)-k_a(w) =\frac{\sqrt{1-|a|^2}\,\overline a(z-w)} {(1-\overline az)(1-\overline aw)}
\]
therefore gives, for $|a|\ge1/2$ and $z\in Q_s(a)$,
\[
 \frac1h\left|\frac{z-w}{1-\overline aw}\right|^2 \le4(2+R_s)^2|k_a(z)-k_a(w)|^2.
\]
Interchanging $z$ and $w$ and integrating, we obtain
\begin{equation}
 \frac{\lambda_{2,s}^{\mu}(a)}{1-|a|} \le C_s\norm{\Delta_\mu k_a}_{L^2(\mu)}^2, \qquad |a|\ge1/2.
 \label{eq:H2-window-from-kernel}
\end{equation}
Since $\mu$ is finite, the quotient $\lambda_{2,s}^{\mu}(a)/(1-|a|)$ is bounded for $|a|\le1/2$.
Thus \eqref{eq:H2-unbounded-window-tests} follows from \eqref{eq:H2-window-from-kernel} and
\eqref{eq:H2-unbounded-kernel-tests}.

Finally, we show that $\Delta_\mu$ admits a compact extension from $H^q$ to $L^q(\mu)$ for every $q>2$.
Since $|a-w|\le|1-\overline aw|$ and $h\le|1-\overline aw|$, for $z\in Q_s(a)$ we have
\[
 |z-w|\le|z-a|+|a-w| \le(1+R_s)|1-\overline aw|.
\]
Interchanging $z$ and $w$ for the second window term,
we obtain
\begin{equation}
 \lambda_{q,s}^{\mu}(a) \le(1+R_s)^{q-2}\lambda_{2,s}^{\mu}(a), \qquad a\in\D. \label{eq:H2-higher-exponent-window}
\end{equation}
By \eqref{eq:H2-higher-exponent-window} and \eqref{eq:H2-unbounded-window-tests},
\[
 \lim_{|a|\to1^-} \frac{\lambda_{q,s}^{\mu}(a)}{1-|a|}=0  \qquad(q>2).
\]
Theorem~\ref{thm:pair-embedding} gives the desired compactness.
\end{proof}

\begin{proof}[Proof of Theorem~\ref{thm:pair-H2-kernel-failure}] We first construct radial blocks $\nu_j$ over pairwise disjoint
arcs $I_j$ satisfying
\begin{equation}
 \norm{\Delta_{\nu_j}}>2^j \label{eq:H2-block-norm-lower}
\end{equation}
and
\begin{equation}
 \norm{T_jM_{I_j^c}}^2\le\varepsilon^24^{-j},
 \label{eq:H2-off-arc-bound}
\end{equation}
where $T_j=\Delta_{\nu_j}P_+$, $P_+:L^2(m)\to H^2$ is the Riesz projection, and $M_Ig=\mathbf1_Ig$.
Choose a closed arc $J\subset\operatorname{int}J_0$ of length $|J_0|/2$ and pairwise disjoint arcs $I_j\subset J$ with
$0<h_j=|I_j|<1/2$. Let $\zeta_j$ be the midpoint of $I_j$. Put $N_j=N(4^j)$ as in Lemma~\ref{lem:H2-radial-blocks} and choose
$E_j\subset\{\zeta_je^{it}:|t|<\pi h_j/2\}$ with $0<|E_j|\le2^{-j}/N_j$.

To ensure \eqref{eq:H2-off-arc-bound}, we estimate the Cauchy kernel on $I_j^c$ before choosing the depth of the $j$th block.
For $g\in L^2(m)$ and $z,w\in\D$,
\[
 (P_+g)(z)-(P_+g)(w)=\int_\T g(\xi)K_{z,w}(\xi)\,dm(\xi),  \qquad
 K_{z,w}(\xi)=\frac{(z-w)\overline\xi} {(1-z\overline\xi)(1-w\overline\xi)}.
\]
If $\zeta\in E_j$ and $\xi\in I_j^c$, their normalized circular distance is at least $h_j/4$, so $|\zeta-\xi|\ge h_j$.
For $z=r\zeta$ and $w=t\zeta$ with $r,t>1/2$, we have
\[
 |1-\rho\zeta\overline\xi|^2  =(1-\rho)^2+\rho|\zeta-\xi|^2 \ge h_j^2/2,\qquad \rho=r,t.
\]
Thus $|K_{z,w}(\xi)|^2\le C|z-w|^2h_j^{-4}$ on $I_j^c$.

Choose $0<\delta_j<\min\{2^{-j},|J_0|/2,1/2\}$ such that $C\delta_j^2h_j^{-4}N_j|E_j|\le\varepsilon^24^{-j}$.
Applying Lemma~\ref{lem:H2-radial-blocks} with $R=4^j$, $E=E_j$, and $\delta=\delta_j$, we obtain a measure $\nu_j$
satisfying \eqref{eq:H2-block-norm-lower} and $\nu_j(\D^2)\le N_j|E_j|$.

We now verify \eqref{eq:H2-off-arc-bound}. For $\nu_j$-almost every pair $(z,w)$, both endpoints have the
same direction in $E_j$ and depths less than $\delta_j$. In particular, $|z-w|<\delta_j$. For such pairs, the
Cauchy--Schwarz inequality gives
\[
 |T_jM_{I_j^c}g(z,w)|^2  \le\norm{g}_2^2\int_{I_j^c}|K_{z,w}(\xi)|^2dm(\xi) \le C\delta_j^2h_j^{-4}\norm{g}_2^2.
\]
Integrating against $\nu_j$ and taking the supremum over $\norm{g}_2\le1$, we obtain
\[
 \norm{T_jM_{I_j^c}}^2  \le C\delta_j^2h_j^{-4}N_j|E_j| \le\varepsilon^24^{-j}.
\]
This proves \eqref{eq:H2-off-arc-bound}.

We now normalize the radial blocks and construct the measure $\mu$. Since $P_+$ is contractive and fixes $H^2$,
$\norm{T_j}=\norm{\Delta_{\nu_j}}$. By \eqref{eq:H2-block-norm-lower}, we may set
\begin{equation}
 b_j=\norm{\Delta_{\nu_j}}^{-2}<4^{-j}, \qquad \mu=\sum_{j\ge1}b_j\nu_j.
 \label{eq:H2-block-normalization}
\end{equation}
Then $b_j\norm{T_j}^2=1$ and
\[
 \mu(\D^2)\le\sum_{j\ge1}4^{-j}N_j|E_j| \le\sum_{j\ge1}8^{-j}<\infty.
\]
The sets $A_j=\{(z,w)\in\D^2:z\ne0,\ z/|z|\in E_j\}$ carry the respective measures $\nu_j$ and are pairwise disjoint.
Since $E_j\subset J$ and $\delta_j<|J|$, we have $\operatorname{supp}\mu\subset S(J)\times S(J)
\subset S(J_0)\times S(J_0)$.

We next show that $\Delta_\mu$ extends to a bounded operator with $\norm{\Delta_\mu}\le1+\varepsilon$.
Since the sets $A_j$ are disjoint and $\mu|_{A_j}=b_j\nu_j$, the map $Uv=(\sqrt{b_j}\,v)_{j\ge1}$ is an isometric
isomorphism from $L^2(\mu)$ onto $\mathcal H=\bigoplus_{j\ge1}L^2(\nu_j)$, with inverse
given by $U^{-1}(v_j)=b_j^{-1/2}v_j$ on $A_j$. For $g\in L^2(m)$, put
\begin{equation}
 Sg=(\sqrt{b_j}T_jM_{I_j}g)_{j\ge1}, \qquad Rg=(\sqrt{b_j}T_jM_{I_j^c}g)_{j\ge1}.
 \label{eq:H2-operator-decomposition}
\end{equation}
Since $b_j\norm{T_j}^2=1$ and the arcs $I_j$ are pairwise disjoint, we have
\[
 \norm{Sg}_{\mathcal H}^2  \le\sum_{j\ge1}\norm{M_{I_j}g}_2^2 \le\norm{g}_2^2.
\]
By \eqref{eq:H2-off-arc-bound},
\[
 \norm{Rg}_{\mathcal H}^2 \le\varepsilon^2\norm{g}_2^2\sum_{j\ge1}b_j4^{-j} \le\varepsilon^2\norm{g}_2^2.
\]
Thus $S,R:L^2(m)\to\mathcal H$ are bounded with $\norm{S}\le1$ and $\norm{R}\le\varepsilon$.
Since $P_+f=f$ for every analytic polynomial $f$, we have $U\Delta_\mu f=(S+R)f$.
By polynomial density, $\Delta_\mu$ extends boundedly from $H^2$ to $L^2(\mu)$ and
\[
 \norm{\Delta_\mu}\le\norm{S}+\norm{R}\le1+\varepsilon.
\]

To prove that $\norm{\Delta_\mu}_e\le1$, we show that the operator $R$ defined in \eqref{eq:H2-operator-decomposition}
is compact. Let $R^{(L)}$ be the truncation of $R$ to its first $L$ coordinates. By Lemma~\ref{lem:H2-radial-blocks},
each $\Delta_{\nu_j}$ is compact, and hence so is $R^{(L)}$. By \eqref{eq:H2-off-arc-bound},
\[
 \norm{R-R^{(L)}}^2 \le\varepsilon^2\sum_{j>L}b_j4^{-j}\to0 \qquad(L\to\infty).
\]
Thus $R$ is compact. Since $\Delta_\mu-U^{-1}R|_{H^2}=U^{-1}S|_{H^2}$, we have
\[
 \norm{\Delta_\mu}_e  \le\norm{S|_{H^2}}\le1.
\]

To prove the reverse inequality, let $\pi_j:\mathcal H\to L^2(\nu_j)$ be the $j$th coordinate
projection. By \eqref{eq:H2-block-normalization},
\begin{equation}
 \norm{\pi_jU\Delta_\mu} =\sqrt{b_j}\norm{\Delta_{\nu_j}}=1.
 \label{eq:H2-coordinate-norm}
\end{equation}
Since $\pi_jv\to0$ for every $v\in\mathcal H$ and $\norm{\pi_j}\le1$, for every compact operator
$C:H^2\to L^2(\mu)$ we have $\norm{\pi_jUC}\to0$. It follows from \eqref{eq:H2-coordinate-norm} that
\[
 \norm{\Delta_\mu-C} \ge\norm{\pi_jU(\Delta_\mu-C)} \ge1-\norm{\pi_jUC}.
\]
Letting $j\to\infty$ and taking the infimum over all compact operators $C$, we obtain $\norm{\Delta_\mu}_e\ge1$.
Consequently,
\[
 \norm{\Delta_\mu}_e=1.
\]

We next prove \eqref{eq:H2-single-kernel-vanishing}. Write $k_u=k_{u,2}$. Fix $L\ge1$ and choose $\rho_L<1$ so that
$\nu_1,\ldots,\nu_L$ are carried by $|z|,|w|\le\rho_L$. By \eqref{eq:H2-block-normalization},
\[
 \norm{\Delta_\mu k_u}_{L^2(\mu)}^2 =\sum_{j\ge1}b_j\norm{\Delta_{\nu_j}k_u}_{L^2(\nu_j)}^2.
\]
Applying \eqref{eq:H2-kernel-local-null} to the terms with $j\le L$ and \eqref{eq:H2-radial-kernel-bound} to those with
$j>L$, we obtain
\[
 \sup_{|u|>r}\norm{\Delta_\mu k_u}_{L^2(\mu)}^2 \le\frac{4(1-r^2)}{(1-\rho_L)^2}     \sum_{j\le L}b_j\nu_j(\D^2)+2\sum_{j>L}b_j
\]
for $0<r<1$. Letting $r\to1^-$ and then $L\to\infty$ proves \eqref{eq:H2-single-kernel-vanishing}.

Finally, we show that $\Delta_\mu$ is compact on $H^q$ for every $q>2$. By \eqref{eq:H2-window-from-kernel}
and \eqref{eq:H2-single-kernel-vanishing},
\[
 \lim_{|a|\to1^-}\frac{\lambda_{2,s}^{\mu}(a)}{1-|a|}=0 \qquad(s\ge0).
\]
By \eqref{eq:H2-higher-exponent-window}, the same limit holds with $2$ replaced by any $q>2$.
Theorem~\ref{thm:pair-embedding} then gives the desired compactness.
\end{proof}

\noindent\textbf{Use of Generative-AI tools declaration.} The authors used artificial intelligence tools for language editing, LATEX formatting, and limited assistance with individual mathematical arguments. The overall proof strategy and mathematical development are the authors’ own. All mathematical content was independently reviewed and verified by the authors, who take full responsibility for the final manuscript.

\noindent\textbf{Data Availability.} Data sharing is not applicable to this article, as no datasets were generated or analyzed during the current study.

\bigskip

\noindent\textbf{Conflict of interest.} The authors declare no competing interests.

 \end{document}